\documentclass[11pt,a4paper,reqno,oneside,noamsfonts]{amsart}
\usepackage{iftex}
\ifPDFTeX
\usepackage[T1]{fontenc}
\usepackage{lmodern,amssymb}
\else
\usepackage{fontspec,unicode-math}
\fi 

\usepackage[showonlyrefs]{mathtools}  
\mathtoolsset{showonlyrefs=true}

\usepackage{graphicx}
\usepackage[a4paper,textwidth=156mm,textheight=240mm,headsep=8mm,headheight=15pt,centering]{geometry}
\usepackage{booktabs}
\usepackage{xcolor}
\definecolor{linkblue}{RGB}{18,66,96}
\usepackage[unicode,colorlinks=true,linkcolor=linkblue,citecolor=linkblue,urlcolor=linkblue,bookmarksnumbered=true]{hyperref}
\newtheorem{theorem}{Theorem}[section]
\newtheorem{proposition}[theorem]{Proposition}
\newtheorem{lemma}[theorem]{Lemma}
\newtheorem{corollary}[theorem]{Corollary}
\theoremstyle{remark}
\newtheorem{remark}[theorem]{Remark}
\numberwithin{equation}{section}
\newcommand{\R}{\mathbb{R}}

\newcommand{\dd}{\mathrm{d}}

\newcommand{\arxiv}[1]{\href{https://arxiv.org/abs/#1}{\texttt{arXiv:#1}}}
\allowdisplaybreaks[2]
\title[Bound states with inverse-square potential]{Uniqueness and qualitative properties   of  bound states for the nonlinear Schr\"odinger equation with  inverse-square potential}

\author[T. Liu]{Tianhao Liu}
\address{School of Mathematics, Statistics and Mechanics, Beijing University of Technology, Beijing 100124, China}
\email{liuthmath@gmail.com}

\author[X. Sun]{Xin Sun}
\address{Department of Mathematical Sciences, Tsinghua University, Beijing 100084, China}
\email{Sun\_Xin2001@outlook.com}

\author[W. Zou]{Wenming Zou}
\address{Department of Mathematical Sciences, Tsinghua University, Beijing 100084, China}
\email{zou-wm@mail.tsinghua.edu.cn}
\date{}
\begin{document}
	\lefthyphenmin=3 \righthyphenmin=3
	\widowpenalty=7000 \clubpenalty=7000
	\let\setminus\smallsetminus
	\begin{abstract}
		We study the existence, uniqueness and qualitative
		properties of   bound states of the nonlinear
		Schr\"odinger equation with   inverse-square potential
		\[
		-\Delta u-\frac{\lambda}{|x|^2}u+u
		=|u|^{p-1}u
		\quad\text{in }\R^n,\qquad
		0\ne u\in H^1_{\mathrm{rad}}(\R^n),
		\]
		where $n\ge3$, $p>1$ and $\lambda\in\R$. We prove that bound states exist if and only if\[
		1<p< (n+2)/(n-2),
		\qquad
		\lambda<  {(n-2)^2}/{4}.
		\]   
		Throughout this range, for every integer $k\ge0$,
		there exists, up to sign, a unique bound state $u_{k,\lambda}$
		with exactly $k$ nodes.  This extends the uniqueness results
		of Kwong \cite{Kwong} and Tang \cite{Tang} in the free case  $\lambda=0$ to both attractive and repulsive
		inverse-square potentials.
		We further establish radial nondegeneracy, determine
		the radial Morse indices and give a complete
		classification of the shooting solutions.
		Finally, we derive the precise asymptotic growth
		of the shooting coefficients as the number of nodes
		tends to infinity.  In the free case $\lambda=0$, we also
		treat dimension two. For every $n\ge2$ and every
		Sobolev-subcritical exponent $p>1$, we prove that    
		\[
		\|u_{k,0}\|_{L^\infty(\R^n)}
		\sim C_{n,p}\,
		k^{\frac{2(n-1)}{n+2-(n-2)p}}
		\qquad\text{as }k\to\infty, 
		\]
		for some constant $C_{n,p}>0$, confirming the growth
		exponent conjectured by Di Menza.
	\end{abstract}
	\maketitle
	
	\section{Introduction}\label{SectionIntroduction}
	In this paper, we study the existence, uniqueness and
	qualitative properties of   radial solutions of the
	nonlinear Schr\"odinger equation with an inverse-square
	potential
	\begin{equation}\label{eq:main}
		-\Delta u-\frac{\lambda}{|x|^2}u+u
		=|u|^{p-1}u
		\quad\text{in }\R^n,
		\qquad
		0\ne u\in H:=H^1_{\mathrm{rad}}(\R^n),
	\end{equation}
	where $n\ge3$, $p>1$ and $\lambda\in\R$.
	Throughout this paper, a {\it bound state} of \eqref{eq:main} is a nontrivial real-valued radial weak solution in \(H\).        We write $u(x)=u(r)$ with $r=|x|$.
	A {\it node} of $u$ is a simple zero of its
	radial profile $u(r)$ in $(0,\infty)$. 
	\medbreak
	
	Equation \eqref{eq:main} arises naturally in the study
	of standing waves 
	for the focusing nonlinear Schr\"odinger equation
	\[
	i\partial_t\psi
	=-\Delta\psi-\frac{\lambda}{|x|^2}\psi
	-|\psi|^{p-1}\psi.
	\]
	In three dimensions, the focusing cubic term ($p=3$)
	describes attractive contact interactions in the
	Gross--Pitaevskii model of a dilute Bose gas
	\cite[Section~III]{DGPS1999}.  The inverse-square potential is attractive for
	$\lambda>0$ and repulsive for $\lambda<0$. 
	In particular, an attractive inverse-square
	potential arises in the interaction of a point
	charge with a permanent electric dipole aligned
	with the local electric field
	\cite[Section~I]{SM2011}. For the stability and instability of standing waves, see
	\cite{BDZ}. For global existence, scattering and blow-up
	results, see \cite{Dinh,KMVZ}.
	\medbreak
	A fundamental question concerning \eqref{eq:main}
	is whether a bound state is uniquely determined,
	up to a change of sign, by its number of nodes. 
	In the free case $\lambda=0$, this question was
	answered affirmatively by Kwong \cite{Kwong}
	for positive bound states and, more recently,
	by Tang \cite{Tang} for sign-changing bound states.
	These uniqueness theorems, together with the
	classical existence results \cite{MTW,CZ,BW},
	provide a complete classification of radial
	bound states according to their number of nodes.
	\medbreak
	The main purpose of this paper is to extend
	this classification to both attractive and
	repulsive inverse-square potentials.
	More precisely, we determine the exact range
	of parameters for which \eqref{eq:main} admits
	a bound state and prove that, throughout this
	range, for every integer $k\ge0$, there exists,
	up to a change of sign, a unique bound state
	with exactly $k$ nodes. We further investigate the qualitative and
	spectral properties of these bound states and
	determine the precise asymptotic growth of their
	shooting coefficients as the number of nodes
	tends to infinity.

	\subsection{Existence and uniqueness of bound states}
	Since the inverse-square potential has the same
	homogeneity as the Laplacian, the sharp constant
	in Hardy's inequality plays a natural role in
	our problem.
	Let $h=(n-2)/2$ and $p_S=(n+2)/(n-2)$. We denote by
	\[
	\lambda_H:=h^2=\frac{(n-2)^2}{4}
	\]
	the optimal constant in Hardy's inequality
	\begin{equation}\label{eq:hardy}
		\lambda_H\int_{\R^n}\frac{|u|^2}{|x|^2}\,\dd x
		\le \int_{\R^n}|\nabla u|^2\,\dd x , \qquad u\in H^1(\R^n).
	\end{equation}
	In particular, for $\lambda<\lambda_H$, the quadratic
	form associated with $-\Delta-\lambda|x|^{-2}+1$
	is coercive on $H$. For such $\lambda$, we set
	\begin{equation}\label{eq:parameters}
		\nu=\sqrt{\lambda_H-\lambda}>0, \qquad
		\sigma=h-\nu=\frac{\lambda}{h+\nu}.
	\end{equation}
	
	We first characterize the range of parameters for which
	\eqref{eq:main} admits a bound state in $H$ and establish
	the existence of bound states with any prescribed number
	of nodes.  
	
	\begin{theorem}\label{thm:existence}
		Let $n\ge3$ and $p>1$. Equation \eqref{eq:main} admits a bound state if and only if   
		\begin{equation}
			1<p<p_S,\qquad -\infty<\lambda<\lambda_H.
		\end{equation} In this range, every bound state $u$ has only finitely many
		zeros in $(0,\infty)$, all of which are simple, and the limit 
		\begin{equation}\label{eq:alpha}
			\alpha_\lambda(u):=
			\lim_{r\downarrow 0 }r^\sigma u(r)
		\end{equation}
		exists and is nonzero.
		Moreover, for every integer $k\ge0$, there exists
		a bound state with exactly $k$ nodes.
	\end{theorem}
	Throughout the paper, we shall be primarily concerned with the parameter range 
	\begin{equation} \label{eq:range}
		n\ge3,\qquad 1<p<p_S,\qquad -\infty<\lambda<\lambda_H.
	\end{equation}
	By \eqref{eq:alpha}, a bound state is positive near the origin
	if and only if $\alpha_\lambda(u)>0$. In view of the symmetry
	$u\mapsto-u$, 	we shall henceforth restrict our attention to bound
	states satisfying $$\alpha_\lambda(u)>0.$$  A natural question is whether such a bound state is uniquely
	determined by its number of nodes. Our main result gives an affirmative answer throughout
	the full existence range \eqref{eq:range}.
	\begin{theorem}\label{thm:main}
		Assume that \eqref{eq:range} holds.
		For every integer $k\ge0$, equation
		\eqref{eq:main} admits a unique bound state
		$u_{k,\lambda}\in H$ with exactly $k$ nodes
		in $(0,\infty)$ and
		$\alpha_\lambda(u_{k,\lambda})>0$.
		In particular, $u_{0,\lambda}$ is the
		unique positive bound state of \eqref{eq:main}.
		
		Consequently, the set of all bound states
		of \eqref{eq:main} is precisely
		\[
		\{\pm u_{k,\lambda}:k=0,1,2,\ldots\}.
		\]
	\end{theorem}
	We briefly review some related results.
	In the free case $\lambda=0$, Berestycki and Lions \cite{BL1,BL} established
	the existence of a ground state and infinitely many radial solutions
	for a general class of nonlinearities. The existence of radial solutions with a prescribed number of nodes
	was established by shooting arguments \cite{MTW} and variational
	methods \cite{CZ,BW}.
	
	The uniqueness question is considerably more
	delicate. For the cubic equation in dimension three  $n=p=3$,
	Coffman \cite{Coffman} proved the uniqueness of the
	positive bound state. Kwong \cite{Kwong}
	subsequently established this result throughout
	the full Sobolev-subcritical range. 
	In the sign-changing case, Ao, Wei and Yao \cite{AWY}
	proved that, for each fixed $n\ge3$ and $k\ge1$,
	the bound state with exactly $k$ nodes is unique
	up to a change of sign and nondegenerate modulo
	translations whenever $p$ is sufficiently close
	to $p_S$ from below.
	For the three-dimensional cubic equation $n=p=3$,
	Cohen, Li and Schlag \cite{CLS} gave a
	computer-assisted proof of uniqueness for the
	first twenty sign-changing bound states. 
	Recently, Tang \cite[Theorems~1 and~2]{Tang}
	settled the uniqueness problem for sign-changing bound states in dimensions
	$n\ge3$ throughout the full subcritical range
	$1<p<p_S$. More precisely, he proved that for
	every integer $k\ge1$, there exists, up to a
	change of sign, a unique radial bound state with
	exactly $k$ nodes. He also obtained a complete
	classification of radial solutions of the
	corresponding initial value problem. 
	
	For related uniqueness results concerning
	sign-changing   bound states of more general
	autonomous equations of the form
	$\Delta u+f(u)=0$ in $\R^n$, we refer the reader
	to \cite{Troy2005,CGY2009,CGY2011} for earlier
	results, to \cite{ChenWangZero,GJL2026,CW}
	for double-power nonlinearities,  to 
	\cite{LSZlog} for the logarithmic nonlinearity, and to \cite{ZZ2026} for a sublinear problem.
	More recently, Jing and Liu \cite{JL} established
	a general uniqueness criterion for   bound
	states with a prescribed number of nodes.  However,  much less is known about the uniqueness of
	sign-changing   bound states in the presence
	of a nonconstant potential.  We refer to Chen and Wang
	\cite{ChenWang} for a recent uniqueness result
	in the case of a harmonic potential.

	\medbreak
	For the inverse-square potential $\lambda\ne0$,   most of the existing uniqueness
	results concern positive solutions.
	For $0<\lambda<\lambda_H$, Mukherjee, Nam and Nguyen
	\cite[Theorem~1 and Section~6]{MNN} and Yang, Zeng and Zhang
	\cite{YZZ} established the uniqueness of the positive radial
	solution. 	For $\lambda<0$, Baker, Campos, Murphy and Scarpelli
	\cite[Theorem~3.2]{BCMS} obtained the corresponding result  for $n=p=3$, by applying the uniqueness
	criterion of Shioji and Watanabe
	\cite[Theorem~1]{ShiojiWatanabe2013}.
	
	On the other hand, the existence of infinitely many radial
	solutions was established by Zhou \cite[Theorem~1.1]{Zhou}
	for $0<\lambda<\lambda_H$ and by Badiale and Rolando
	\cite[Theorem~11]{BR} for $\lambda<0$.
	These multiplicity results, however, do not imply
	the existence of a bound state with a prescribed number of
	nodes, nor do they imply its uniqueness up to a change of
	sign.  
	
	Theorems~\ref{thm:existence} and~\ref{thm:main}
	show that the classification of   bound
	states by their number of nodes, established
	by Kwong \cite{Kwong} and Tang \cite{Tang}
	in the free case, persists under both attractive
	and repulsive inverse-square potentials throughout
	the entire existence range \eqref{eq:range}.
	
	\medbreak

	The proof of Theorem~\ref{thm:main} also gives  a uniqueness  result
	for the Dirichlet problem on balls  $B_R=\{x\in\R^n:|x|<R\}$.

	\begin{theorem}\label{thm:dirichlet}
		Assume that \eqref{eq:range} holds.
		For every $R>0$ and every integer $k\ge0$,
		the Dirichlet problem
		\begin{equation}\label{eq:dirichlet}
			\begin{cases}
				-\Delta u-\dfrac{\lambda}{|x|^2}u+u
				=|u|^{p-1}u & \text{in }B_R,\\
				u=0 & \text{on }\partial B_R,
			\end{cases}
		\end{equation}
		admits exactly one
		nontrivial radial solution in $H^1_0(B_R)$
		with precisely $k$ interior nodes, up to a change of sign.
	\end{theorem}
	Both uniqueness results in Theorems~\ref{thm:main}
	and~\ref{thm:dirichlet} rely on the analysis of the radial
	shooting problem,
	which we present in the next subsection.
	
	\subsection{Classification and qualitative properties
		of shooting solutions}
	
	We now consider the radial shooting problem
	associated with \eqref{eq:main}.
	Writing $u=u(r)$, where $r=|x|$, we obtain
	the radial equation
	\begin{equation}\label{eq:radial}
		u_{rr}+\frac{n-1}{r}u_r
		+\frac{\lambda}{r^2}u-u+|u|^{p-1}u=0,
		\qquad r>0.
	\end{equation}
	In view of Theorem~\ref{thm:existence}, we use the
	asymptotic coefficient at the origin as the shooting parameter.
	For each $\alpha>0$, let $u(r,\alpha)$ denote
	the solution of \eqref{eq:radial} satisfying
	\begin{equation}\label{eq:ivp}
		\lim_{r\downarrow 0 }r^\sigma u(r,\alpha)=\alpha.
	\end{equation}
	While every bound state satisfies
	\begin{equation}\label{eq:asymptotic}
		\lim_{r\to\infty}(u(r),u_r(r))=(0,0),
	\end{equation}
	the asymptotic behavior of a general shooting
	solution depends on the choice of $\alpha$.
	The following theorem gives a complete classification
	of the solutions of
	\eqref{eq:radial}--\eqref{eq:ivp}.
	
	\begin{theorem}\label{thm:shooting}
		Assume that \eqref{eq:range} holds.
		For every $\alpha>0$, problem
		\eqref{eq:radial}--\eqref{eq:ivp}
		admits a unique global solution $u(r,\alpha)$.
		There exists a strictly increasing sequence
		\begin{equation}\label{eq:order}
			0<\alpha_0<\alpha_1<\cdots<\alpha_k<\cdots,
			\qquad
			\lim_{k\to\infty}\alpha_k=\infty,
		\end{equation}
		such that the following statements hold.
		
		\begin{enumerate}
			\item[(i)]
			The solution $u(r,\alpha_0)$ is the unique
			positive bound state of \eqref{eq:main}.
			
			\item[(ii)]
			For each integer $k\ge1$, the solution
			$u(r,\alpha_k)$ is the unique sign-changing bound state
			of \eqref{eq:main} with exactly $k$ nodes that is positive near the origin.
			
			\item[(iii)]
			If $0<\alpha<\alpha_0$, then
			$u(r,\alpha)>0$ for all $r>0$ and
			\[
			\lim_{r\to\infty}
			(u(r,\alpha),u_r(r,\alpha))=(1,0).
			\]
			
			\item[(iv)]
			If $\alpha_k<\alpha<\alpha_{k+1}$ for some
			integer $k\ge0$, then $u(r,\alpha)$ has
			precisely $k+1$ nodes in $(0,\infty)$
			and
			\[
			\lim_{r\to\infty}
			(u(r,\alpha),u_r(r,\alpha))
			=((-1)^{k+1},0).
			\]
		\end{enumerate}
		
	\end{theorem}
	
	For subsequent use, we set
	\begin{equation}\label{eq:intervals}
		I_0=(0,\alpha_0),\qquad
		I_j=(\alpha_{j-1},\alpha_j),\quad j\ge1.
	\end{equation}
	In the free case $\lambda=0$, Tang
	\cite[Theorem 2(iii)--(iv)]{Tang}
	showed that every nonconstant shooting solution
	with $\alpha\in I_j$ oscillates about its limiting
	value $(-1)^j$.
	When $\lambda\ne0$, however, the constants $\pm1$
	are no longer solutions of \eqref{eq:radial}.
	The following theorem gives a unified asymptotic
	description of the intermediate shooting solutions
	throughout the range \eqref{eq:range}.

	\begin{theorem}\label{thm:oscillations}
		Assume that \eqref{eq:range} holds.
		There exists a positive solution $\mathcal U_\lambda$
		of \eqref{eq:radial}, defined for all sufficiently
		large $r$ and independent of  
		$\alpha$,   which satisfies \begin{equation}\label{eq:background}
			\mathcal U_\lambda(r)=1-\frac{\lambda}{(p-1)r^2}+O(r^{-4}),\qquad
			(	\mathcal U_\lambda )_r(r)=\frac{2\lambda}{(p-1)r^3}+O(r^{-5}), \quad \text{ as } r\to\infty.
		\end{equation} 
		For $j\ge0$ and $\alpha\in I_j$, set
		$U(r):=(-1)^j u(r,\alpha)$ and $\omega:=\sqrt{p-1}$.
		Then either $U=\mathcal U_\lambda$ for all sufficiently
		large $r$, or there exist constants $B_\alpha>0$
		and $\phi_\alpha\in\R$ such that, as $r\to\infty$,
		\begin{equation}\label{eq:oscillations}
			\begin{aligned}
				U-\mathcal U_\lambda
				&=r^{-(n-1)/2}
				\big(B_\alpha\sin(\omega r+\phi_\alpha)
				+o(1)\big),\\
				U_r-(\mathcal U_\lambda)_r
				&=r^{-(n-1)/2}
				\big(\omega B_\alpha\cos(\omega r+\phi_\alpha)
				+o(1)\big).
			\end{aligned}
		\end{equation}
		Moreover, there exists at most one
		$\alpha\in\bigcup_{j\ge0}I_j$ for which
		$U(r)=\mathcal U_\lambda(r)$ for all
		sufficiently large $r$.    
	\end{theorem}
	\begin{remark}
		{\rm When $\lambda=0$, the constant function $u\equiv 1$
			solves \eqref{eq:radial}, so we may take
			$\mathcal U_0\equiv1$.
			Thus, Theorem~\ref{thm:oscillations} recovers
			the oscillation result of Tang
			\cite[Theorem 2(iii)--(iv)]{Tang}
			and further gives a precise asymptotic
			description of the oscillations, including
			their decay rate, amplitude and phase.
			
			When $\lambda\ne0$, the solution
			$	\mathcal U_\lambda$ approaches $1$ at the rate $r^{-2}$,
			while the oscillatory term decays at the rate
			$r^{-(n-1)/2}$.
			In dimensions $n=3,4$, the oscillatory term decays more slowly,
			and hence every nonexceptional solution oscillates
			about its limiting value.
			For $n\ge6$, the oscillatory term decays faster,
			and consequently
			\[
			U(r)-1
			\sim-\frac{\lambda}{(p-1)r^2},
			\qquad r\to\infty,
			\]
			for every $\alpha\in I_j$. In particular, $U$ approaches $1$ from below if $\lambda>0$ and
			from above if $\lambda<0$. 
			In dimension $n=5$, the two terms decay at the same rate.
			For a nonexceptional solution, the oscillation criterion
			depends on $B_\alpha$. By \eqref{eq:oscillations},    $U$
			oscillates about $1$ if $B_\alpha>|\lambda|/(p-1)$ and
			approaches $1$ from one side if $B_\alpha<|\lambda|/(p-1)$.
			When $B_\alpha=|\lambda|/(p-1)$, the above expansion alone does
			not determine whether $U$ oscillates about $1$.
			
		}
	\end{remark}
	
	\vskip0.1in
	Although a shooting solution need not oscillate
	about its limiting value, any two distinct shooting
	solutions with the same nonzero limiting value
	intersect infinitely many times.
	
	\begin{corollary}\label{cor:intersection}
		Assume that \eqref{eq:range} holds.
		Let $\alpha,\beta>0$ be distinct shooting
		parameters such that
		\begin{equation}\label{io1}
			\lim_{r\to\infty}u(r,\alpha)
			=\lim_{r\to\infty}u(r,\beta)
			\in\{-1,1\}.
		\end{equation} 
		Then $u(r,\alpha)$ and $u(r,\beta)$ intersect
		infinitely many times.
		Moreover, if $s_1<s_2<\cdots$ are the successive zeros of
		$u(r,\alpha)-u(r,\beta)$ in $(0,\infty)$, then
		\begin{equation}\label{eq:spacing}
			\lim_{i\to\infty}(s_{i+1}-s_i)
			=\frac{\pi}{\sqrt{p-1}}.
		\end{equation}
	\end{corollary}
	\vskip0.1in
	We next study the dependence of the nodal radii
	of $u(\cdot,\alpha)$ on the shooting parameter
	$\alpha$. For each integer $i\ge1$, let
	$r_i(\alpha)$ denote the $i$th positive zero
	of $u(\cdot,\alpha)$, whenever it exists.
	
	\begin{corollary}
		\label{cor:node-map}
		Assume that \eqref{eq:range} holds.
		For each integer $i\ge1$, the map
		\[
		r_i\colon(\alpha_{i-1},\infty)
		\longrightarrow(0,\infty)
		\]
		is a $C^1$ diffeomorphism satisfying
		$\partial_\alpha r_i<0$.
		Moreover,
		\begin{equation}\label{eq:node-asym-intro}
			r_i(\alpha)
			=\frac12\log\frac1{\alpha-\alpha_{i-1}}
			+O(1)
			\quad\text{as }\alpha\to\alpha_{i-1}^+.
		\end{equation}
	\end{corollary}
	\subsection{Asymptotic growth of the shooting coefficients}
	We now turn to the asymptotic behavior of  the shooting coefficients
	\begin{equation}\label{eq:levels}
		\alpha_k=\alpha_k(\lambda)
		=\alpha_\lambda(u_{k,\lambda}),
		\qquad k\ge0.
	\end{equation}
	By Theorem~\ref{thm:shooting}, the sequence
	$\{\alpha_k\}_{k\ge0}$ is strictly increasing
	and tends to infinity.
	The following theorem determines its precise
	asymptotic growth as $k\to\infty$.
	
	\begin{theorem}
		\label{thm:shoot-asymptotic}
		Assume that \eqref{eq:range} holds.
		There exists a constant $C_{n,p,\lambda}>0$
		such that
		\begin{equation}\label{eq:shoot-law}
			\alpha_k(\lambda)
			\sim C_{n,p,\lambda}k^{\gamma_\lambda}
			\quad\text{as }k\to\infty,
		\end{equation}
		where
		\begin{equation} \label{defiofgamma}
			\gamma_\lambda
			=\frac{(n-1)(2-(p-1)\sigma)}
			{n+2-(n-2)p}.
		\end{equation}
		The constant $C_{n,p,\lambda}$ is given by \eqref{defiCnp}.
	\end{theorem}
	
	For fixed $n$ and $p$, the exponent $\gamma_\lambda$
	is strictly decreasing in $\lambda$, with\[
	\lim_{\lambda\uparrow\lambda_H}\gamma_\lambda
	=\frac{n-1}{2}.
	\] 
	Thus, compared with the free case, the shooting
	coefficients grow more slowly in the presence of
	an attractive potential $\lambda>0$ and more rapidly in the
	presence of a repulsive potential $\lambda<0$. For instance, in the three-dimensional cubic
	problem ($n=p=3$), we have
	\[
	\alpha_k(\lambda)
	\sim C_\lambda k^{1+\sqrt{1-4\lambda}}
	\qquad\text{as }k\to\infty,
	\]
	which gives quadratic growth when $\lambda=0$.
	
	\medbreak
	
	The free case $\lambda=0$ is of particular interest in connection
	with a conjecture of Di Menza
	\cite[Eq.~(2.3)]{DiMenza2009}.
	Indeed, in this case, we have
	\begin{equation}\label{id1}
		\alpha_k(0)=u_{k,0}(0)
		=\|u_{k,0}\|_{L^\infty(\R^n)}, 
	\end{equation}
	see, for instance, \cite[Theorem~2 and Proposition~2.1(iii)]{Tang}. On the basis of numerical experiments, Di Menza
	conjectured that the $L^\infty$ norm of the $k$th
	radial excited state grows like $k^{\gamma_0}$
	as $k\to\infty$, where 
	\[
	\gamma_0=\frac{2(n-1)}{n+2-(n-2)p}.
	\]
	In particular, in dimension two, the conjectured
	growth exponent is $1/2$, independently of $p$.
	For the two-dimensional cubic equation ($n=2$, $p=3$), this prediction is also supported by the numerical
	results of Besse, Duboscq and Le Coz
	\cite[Section~6, Figure~7]{BDL}.

	The following corollary confirms the conjectured
	growth exponent in every dimension $n\ge2$
	throughout the full Sobolev-subcritical range
	and gives the precise asymptotic behavior of
	the $L^\infty$ norm.
	
	\begin{corollary}\label{cor:free-growth}
		Let $n\ge2$, $\lambda=0$ and $1<p<p_S$, with
		the convention that $p_S=\infty$ when $n=2$.
		For each integer $k\ge1$, let $u_k$ be the unique
		radial bound state of \eqref{eq:main} with exactly
		$k$ nodes and $u_k(0)>0$.
		Then there exists a constant $C_{n,p}>0$ such that
		\begin{equation}\label{eq:free-growth}
			\|u_k\|_{L^\infty(\R^n)}
			=u_k(0)
			\sim C_{n,p}
			k^{\frac{2(n-1)}{n+2-(n-2)p}}
			\qquad\text{as }k\to\infty.
		\end{equation}
	\end{corollary}
	\begin{remark}
		{\rm
			In dimension two,  for each integer $k\ge1$, the existence and uniqueness
			of  $u_k$ with $u_k(0)>0$   follow from the results of Cort\'azar,
			Garc\'ia-Huidobro and Yarur
			\cite[Theorem~1.1]{CGY2013} and
			\cite[Theorem~1.1 and p.~601]{CGY2011},
			respectively.
		}
	\end{remark}

	\subsection{Nondegeneracy and variational properties of bound states} 
	For a bound state $u$, let
	\begin{equation}\label{eq:lin}
		\mathcal L_{\lambda,u}
		:=-\Delta-\frac{\lambda}{|x|^2}
		+1-p|u|^{p-1}
		\colon H\longrightarrow H^*
	\end{equation}
	be the linearized operator at $u$, where $H^*$ denotes
	the dual space of $H$.
	We say that $u$ is {\it radially nondegenerate} if
	\[
	\ker\mathcal L_{\lambda,u}=\{0\}.
	\]
	The radial Morse index of $u$, denoted by
	$\operatorname{ind}_{\mathrm{rad}}(u)$, is the maximal
	dimension of a subspace of $H$ on which the quadratic
	form associated with $\mathcal L_{\lambda,u}$ is
	negative definite.
	\vskip 0.1in
	Our first result establishes the radial nondegeneracy
	of all bound states and determines their radial
	Morse indices in terms of the number of nodes.
	\begin{theorem}\label{thm:lin}
		Assume that \eqref{eq:range} holds.
		Every bound state $u$ of \eqref{eq:main} is
		radially nondegenerate.
		More precisely, the operator
		\[
		\mathcal L_{\lambda,u}\colon H\longrightarrow H^*
		\]
		is an isomorphism, and the radial Morse index
		of $u$ satisfies
		\begin{equation}\label{eq:morse}
			\operatorname{ind}_{\mathrm{rad}}(u)
			=\mathcal N(u)+1,
		\end{equation}
		where $\mathcal N(u)$ denotes the number of nodes
		of $u$.
		
	\end{theorem}
	In particular, for every integer $k\ge0$,
	\[
	\operatorname{ind}_{\mathrm{rad}}(u_{k,\lambda})
	=k+1.
	\]Thus the radial Morse index increases by exactly one
	with each additional node, and the bound states of
	\eqref{eq:main} are uniquely determined, up to sign,
	by their radial Morse indices.
	\vskip 0.1in
	We next consider the variational characterization
	of bound states. Let
	\begin{equation}\label{eq:action}
		S_\lambda(u)
		:=\frac12\int_{\R^n}
		\left(
		|\nabla u|^2
		-\frac{\lambda}{|x|^2}u^2+u^2
		\right)\dd x
		-\frac1{p+1}\int_{\R^n}|u|^{p+1}\,\dd x
	\end{equation}
	be the action functional associated with
	\eqref{eq:main}. A bound state is called a {\it radial ground state}
	if it minimizes $S_\lambda$ among all radial bound
	states of \eqref{eq:main}.

	\begin{theorem}\label{cor:action}
		Assume that \eqref{eq:range} holds.
		For every integer $k\ge0$, we have
		\begin{equation}\label{eq:actiongap}
			S_\lambda(u_{k+1,\lambda})
			-S_\lambda(u_{k,\lambda})
			\ge S_\lambda(u_{0,\lambda})>0.
		\end{equation}
		In particular,
		\begin{equation}\label{eq:actionlower}
			S_\lambda(u_{k,\lambda})
			\ge (k+1)S_\lambda(u_{0,\lambda}),
			\qquad k\ge0.
		\end{equation}
		Consequently, $u_{0,\lambda}$ is the unique
		radial ground state of \eqref{eq:main}, up to sign.
	\end{theorem}
	
	By Theorems~\ref{thm:lin} and~\ref{cor:action}, a bound state is a
	radial ground state exactly when its radial Morse index is one. 	Moreover, both the radial Morse index and the action
	of a bound state increase strictly with the number
	of its nodes.
	
	\vskip 0.1in
	Finally, we investigate the dependence of the bound
	states on the parameter $\lambda$.
	It follows from \eqref{eq:parameters} and
	\eqref{eq:alpha} that, for every integer $k\ge0$,
	\[
	\lim_{r\downarrow0}u_{k,\lambda}(r)
	=
	\begin{cases}
		0, & \lambda<0,\\[1mm]
		u_{k,0}(0)>0, & \lambda=0,\\[1mm]
		+\infty, & 0<\lambda<\lambda_H.
	\end{cases}
	\]
	Despite this change in the behavior at the origin,
	the bound states with a prescribed number of nodes
	form a global $C^1$ branch in $H$.
	
	\begin{theorem}\label{thm:branch}
		Let $n\ge3$ and $1<p<p_S$. Fix an integer $k\ge0$. Then the map
		\[
		(-\infty,\lambda_H)\longrightarrow H,
		\qquad
		\lambda\longmapsto u_{k,\lambda},
		\]
		is of class $C^1$.
		Moreover, the action $S_\lambda(u_{k,\lambda})$
		is strictly decreasing in $\lambda$, with
		\begin{equation}\label{eq:actiond}
			\frac{\dd}{\dd\lambda}
			S_\lambda(u_{k,\lambda})
			=-\frac12\int_{\R^n}
			\frac{u_{k,\lambda}^2}{|x|^2}\,\dd x
			<0.
		\end{equation}
	\end{theorem}
	
	\begin{remark}
		{\rm  For $n\ge3$, the natural energy space at the Hardy
			threshold $\lambda=\lambda_H$ strictly contains
			$H^1(\R^n)$, see \cite[Section~1.1]{KMVZZ} and \cite{MNN}.  For multiplicity results
			in this larger space, see \cite{BS}.  
			The study of bound states in this larger space
			is beyond the scope of the present paper.
			The case $n=2$ with $\lambda\ne0$ also requires
			separate treatment, since the optimal Hardy
			constant is zero and the inverse-square term
			is no longer controlled by the standard $H^1$ norm.  }
	\end{remark}
	\subsection{Main ideas of the proof}
	
	The existence of bound states with a prescribed
	number of nodes is established by adapting the
	variational approach of Cao and Zhu \cite{CZ}
	and Bartsch and Willem \cite{BW}.
	
	The main difficulty lies in the proof of uniqueness. Our approach is based on the shooting method,
	as in the works of McLeod \cite{McLeod1993}
	and Tang \cite{Tang}. However, the presence of
	the inverse-square potential introduces several
	new difficulties. First, when $\lambda\ne0$, every
	bound state either vanishes or becomes singular at
	the origin. We therefore replace the initial value
	$u(0)$ by the shooting parameter
	\[
	\alpha=\lim_{r\downarrow0}r^\sigma u(r).
	\]
	where $\sigma$ is defined in \eqref{eq:parameters}.
	Let $u=u(r,\alpha)$ denote the corresponding
	shooting solution and set  
	\[
	\eta(r,\alpha):=\frac{\partial u(r,\alpha)}
	{\partial\alpha}.
	\]
	A more substantial difficulty lies in determining
	the relative positions of the zeros of $u$ and $\eta$.
	In the free case,  Tang \cite[Eqs.~(2.15)--(2.17)]{Tang}
	makes essential use of the fixed zeros of
	$f(u)=-u+|u|^{p-1}u$ and its primitive to divide each phase into intervals on which their signs are fixed.
	For $\lambda\ne0$, however, the nonzero roots of
	\[
	f(r,u)=\left(\frac{\lambda}{r^2}-1
	+|u|^{p-1}\right)u
	\]
	when they exist, depend on $r$. Thus, the sign analysis in \cite{Tang} does not
	carry over directly to our problem.

	To overcome this difficulty, we develop a Wronskian
	comparison principle in Section \ref{sec:comparison}.  Let
	\[
	\mathcal W(r):=r^{n-1}(u_r\eta-u\eta_r).
	\]
	In view of the identity 
	\[
	\left(\frac{\eta}{u}\right)_r
	=-\frac{\mathcal W}{r^{n-1}u^2}, \qquad\text{ whenever  } u\neq 0,
	\]
	our aim is to establish the positivity of $\mathcal W$.
	Since 
	\[
	\mathcal W_r=(p-1)r^{n-1}|u|^{p-1}u\eta
	\] has no definite sign, we
	consider the variation of the energy together
	with the Wronskian. More precisely, under the change of variables
	\eqref{eq:comparison-transform}--\eqref{eq:invariance},
	we introduce the auxiliary function
	\[
	Q:=J-TW,
	\]
	where $W$ and $J$ are defined in \eqref{eq:WJ}.
	We choose $T$ so that the system \eqref{eq:cooperative}
	has nonnegative off-diagonal coefficients, thereby
	preserving the positivity of $W$ and $Q$ across
	the nodes.
	For this argument to work, we need to ensure that
	\[
	A:=-\left(\frac{y_s}{y}\right)_s>0
	\qquad\text{whenever }y\ne0.
	\]
	For $\lambda>0$, this can be achieved by the
	Emden--Fowler transformation \eqref{ssoo}. For $\lambda<0$,
	however, the same transformation gives $A<0$
	near the origin,   as shown in \eqref{eq:A-sign}. For $\lambda\leq 0$, we therefore employ a generalized
	Liouville transformation \eqref{eq:rep-transform}, which allows us to
	treat the repulsive and free cases simultaneously.

	In this way, we establish the positivity of
	$\mathcal W$ up to any prescribed zero of a
	shooting solution. Moreover, whenever $u$ is a
	bound state with $\alpha>0$, we prove that
	\begin{equation}\label{eq:key}
		\mathcal W(r)>0\quad\text{for all }r>0,
		\qquad
		\liminf_{r\to\infty}\mathcal W(r)>0.
	\end{equation}
	It follows that $\eta$ has exactly one zero on
	each nodal interval of $u$ and grows exponentially
	at infinity. These two properties also yield
	radial nondegeneracy and determine the radial
	Morse index of $u$.
	
	Finally, we explain the role of the positivity
	of $\mathcal W$ in establishing uniqueness.  Differentiating
	$u(r_i(\alpha),\alpha)=0$ with respect to $\alpha$,
	we obtain
	\[
	r_i'(\alpha)
	=-\frac{\eta(r_i)}{u_r(r_i)}
	=-\frac{\mathcal W(r_i)}
	{r_i^{n-1}u_r(r_i)^2}<0.
	\]
	Each nodal radius is therefore strictly decreasing on
	each component of its domain. A continuation argument
	shows that each such domain is a half-line, so the number
	of nodes is nondecreasing in $\alpha$. On the other hand, using the asymptotic
	behavior of $\eta$ at infinity, we show that any
	sufficiently small increase in the shooting parameter
	of a bound state produces at least one additional
	node.  
	Combining these two observations,    
	we conclude
	that every bound state with exactly $k$ nodes and
	positive shooting parameter must correspond to
	\[
	\alpha_k=\inf\{\alpha>0:
	\mathcal N(u(\cdot,\alpha))\ge k+1\},
	\]
	which proves uniqueness.

	\subsection{Notation} 
	Subscripts such as $r$ in $u_r$ and $tt$ in $y_{tt}$ denote differentiation.
	We use $\partial_\alpha$ and $\partial_\lambda$ for parameter
	derivatives and usually omit $|\mathbb S^{n-1}|$ in radial
	integrals. We write $(a)_+=\max\{a,0\}$ and $f\sim g$ if
	$f/g\to1$. The letter $C$ denotes a positive constant that may
	change from line to line.
	
	\subsection{Organization of the paper}  The remainder of the paper is organized as follows.
	In Section~\ref{sec:existence}, we determine the range of
	existence and construct bound states with prescribed nodes.
	The proof of Theorem~\ref{thm:existence} is completed in
	Section~\ref{sec:endpoints}, where we also study the
	shooting problem and its linearization. 
	In Section~\ref{sec:comparison}, we establish a Wronskian
	comparison principle. We then apply this principle in
	Section~\ref{sec:global-shooting} to prove
	Theorems~\ref{thm:main}, 
	\ref{thm:dirichlet} and~ \ref{thm:shooting}. 
	Section~\ref{sec:oscillation} is concerned with the
	qualitative and asymptotic properties of shooting solutions.
	In this section, we prove Theorems~\ref{thm:oscillations}
	and~\ref{thm:shoot-asymptotic} and
	Corollaries~\ref{cor:intersection}, \ref{cor:node-map},  \ref{cor:free-growth}. In Section~\ref{sec:spectral}, we prove   Theorems~\ref{thm:lin}, \ref{cor:action}
	and~\ref{thm:branch}. 
	Finally, some technical computations are deferred to
	Appendix~\ref{app:identities}.   
	
	\section{Existence and nonexistence of bound states}
	\label{sec:existence}
	
	Throughout this section, we assume that $n\ge3$
	and allow $p>0$, with the convention that
	$|u|^{p-1}u=0$ at $u=0$. For $\lambda\in\R$, define the quadratic form
	\begin{equation}\label{defiofquaratic}
		\mathfrak a_\lambda[u]
		:=\int_{\R^n}
		\left(
		|\nabla u|^2
		-\frac{\lambda}{|x|^2}u^2+u^2
		\right)\dd x,
		\qquad u\in H.
	\end{equation} 
	We write $\mathfrak a_\lambda(u,\varphi)$ for the associated
	symmetric bilinear form.	By Hardy's inequality, $\mathfrak a_\lambda$ is
	well defined on $H$ for every $\lambda\in\R$.
	Moreover, for $\lambda<\lambda_H$,
	$\mathfrak a_\lambda^{1/2}$ defines a norm
	equivalent to the usual $H^1$ norm on $H$ (cf.~\cite[Section~1.1]{KMVZZ}).
	We also set
	\[
	\mathcal C
	:=C^\infty_{c,\mathrm{rad}}(\R^n\setminus\{0\}),
	\]
	which is dense in $H$.
	
	\begin{theorem}\label{thm:ranges}
		Let $n\ge3$, $p>0$ and $\lambda\in\R$.
		Equation \eqref{eq:main} admits a bound state
		if and only if \eqref{eq:range} holds.
		In this range, for every integer $k\ge0$,
		there exists a bound state with exactly $k$ nodes.
		For $k=0$, the solution can be chosen positive.
		
		The existence and nonexistence results are
		summarized in Table~\ref{tab:ranges}.
		
	\end{theorem}
	
	\begin{table}[!ht]
		\caption{Existence and nonexistence of bound
			states in $H$ for $n\ge3$.}
		\label{tab:ranges}
		\centering
		\small
		\renewcommand{\arraystretch}{1.16}
		\begin{tabular*}{\linewidth}
			{@{\extracolsep{\fill}}lcccc@{}}
			\toprule
			Coupling & $0<p\le1$ & $1<p<p_S$
			& $p\geq p_S$ \\
			\midrule
			$\lambda<\lambda_H$
			& none & $k$-node solutions & none  \\
			$\lambda\ge\lambda_H$
			& none & none & none  \\
			\bottomrule
		\end{tabular*}
	\end{table}
	
	The proof is divided into two parts.
	We first establish the nonexistence results
	and then construct solutions with a prescribed
	number of nodes. In both parts, we use the Emden--Fowler transformation
	(cf.~\cite[Section~3]{FF2014})
	\begin{equation}\label{eq:logchange}
		t=\log r,\qquad y(t)=r^hu(r).
	\end{equation} 
	We also set
	\begin{equation}\label{eq:EFparameters}
		a=h^2-\lambda,\qquad
		\delta=h(p_S-p)=2-h(p-1),\qquad
		w(t)=e^{\delta t}.
	\end{equation}
	Under \eqref{eq:logchange}, the radial equation
	\eqref{eq:radial} becomes
	\begin{equation}\label{eq:allEF}
		-y_{tt}+(a+e^{2t})y
		=w(t)|y|^{p-1}y,\qquad t\in\R.
	\end{equation}
	Let
	\[
	N_p(t):=w(t)|y(t)|^{p+1},
	\]
	and
	define the energy function
	associated with \eqref{eq:allEF} by
	\begin{equation}\label{eq:energyexclude}
		E_0(t)
		:=\frac{y_t^2}{2}
		-\frac{a+e^{2t}}{2}y^2
		+\frac{N_p}{p+1}.
	\end{equation}
	Differentiating $E_0$ and using \eqref{eq:allEF},
	we obtain
	\begin{equation}\label{eq:energyexclude-derivative}
		(E_0)_t
		=-e^{2t}y^2+\frac{\delta}{p+1}N_p.
	\end{equation}
	We first establish the integrability of $E_0$
	for solutions in the energy space $H$.
	\begin{lemma}\label{lem:energy-integrability}
		Let $p>0$ and let $u$ be a bound state of
		\eqref{eq:main}. Then	\[
		y\in H^1(\R),\qquad e^ty\in L^2(\R).
		\] 
		Moreover,
		\[
		N_p\in L^1(\R),\qquad
		E_0\in W^{1,1}(\R).
		\]
		In particular,
		\begin{equation}\label{eq:energyexclude-ends}
			\lim_{t\to\pm\infty}E_0(t)=0.
		\end{equation}
	\end{lemma}
	
	\begin{proof}
		For $u\in\mathcal C$, a change of variables
		and integration by parts give
		\[
		\int_{\R}y^2\,\dd t
		=\frac{1}{|\mathbb S^{n-1}|}
		\int_{\R^n}\frac{u^2}{|x|^2}\,\dd x
		\]
		and
		\begin{equation}\label{s1}
			\int_{\R}(y_t^2+e^{2t}y^2)\,\dd t
			=\frac{\mathfrak a_{\lambda_H}[u]}
			{|\mathbb S^{n-1}|}.
		\end{equation}
		By Hardy's inequality and the density of
		$\mathcal C$ in $H$, we obtain
		\[
		y\in H^1(\R),\qquad e^ty\in L^2(\R).
		\]
		Let $\chi\in C_c^\infty(\R)$ be a cutoff
		function  such that
		\begin{equation}\label{cutoff}
			0\le\chi\le1, \qquad \text{ with }\quad \chi=1 ~ \text{ on } [-1,1], \quad \chi=0 ~ \text{ outside } [-2,2].
		\end{equation}
		For $R>1$, set $\chi_R(t)=\chi(t/R)$.
		Testing \eqref{eq:allEF} with $\chi_R^2y$,
		we obtain
		\begin{equation}\label{s2}
			\begin{aligned}
				\int_{\R}\chi_R^2N_p\,\dd t
				={}&\int_{\R}\chi_R^2
				\left(y_t^2+(a+e^{2t})y^2\right)\dd t+2\int_{\R}\chi_R(\chi_R)_t yy_t\,\dd t.
			\end{aligned}
		\end{equation}
		Since $y\in H^1(\R)$, we have
		\[
		\left|\int_{\R}
		\chi_R(\chi_R)_t yy_t\,\dd t\right|
		\le\frac{C}{R}
		\|y\|_{L^2(\R)}\|y_t\|_{L^2(\R)}
		\to0
		\]
		as $R\to\infty$.
		Thus the right-hand side of \eqref{s2}
		is uniformly bounded in $R$.
		By Fatou's lemma, we obtain $N_p\in L^1(\R)$. Then it follows from \eqref{eq:energyexclude} and
		\eqref{eq:energyexclude-derivative} that
		\[
		E_0,\ (E_0)_t\in L^1(\R).
		\]
		Hence $E_0\in W^{1,1}(\R)$, which implies
		\eqref{eq:energyexclude-ends} by \cite[Corollary~8.9]{Brezis}.
	\end{proof}
	
	\subsection{Nonexistence results}
	
	\begin{proof}[Proof of the nonexistence results
		of Theorem~\ref{thm:ranges}]
		Suppose that $u$ is a bound state of
		\eqref{eq:main}. We distinguish four cases.
		\vskip 0.1in
		{Case 1. $p\ge p_S$.}
		In this case, $\delta\le0$, and we see from
		\eqref{eq:energyexclude-derivative} that
		\[
		(E_0)_t\le-e^{2t}y^2\le0.
		\]
		By Lemma~\ref{lem:energy-integrability},
		$E_0(t)\to0$ as $t\to\pm\infty$.
		Since $E_0$ is nonincreasing, we have $E_0\equiv0$. Hence, $y\equiv0$.
		\vskip 0.1in
		{Case 2. $p=1$.}
		In this case, equation \eqref{eq:allEF} reduces to
		$
		y_{tt}=ay.$
		The general solution is given by
		\[
		y(t)=
		\begin{cases}
			c_1e^{\sqrt a\,t}+c_2e^{-\sqrt a\,t},
			& a>0,\\
			c_1+c_2t, & a=0,\\
			c_1\cos(\sqrt{-a}\,t)+c_2\sin(\sqrt{-a}\,t),
			& a<0.
		\end{cases}
		\]
		In all three cases, the conditions
		$y_t,e^ty\in L^2(\R)$ imply that $c_1=c_2=0$.
		Thus $y\equiv0$.
		\vskip 0.1in
		{Case 3. $0<p<1$.}
		In this case, $\delta>0$.
		Since $y_t,e^ty\in L^2(\R)$, we have
		$y\in H^1(0,\infty)$ and consequently
		\[
		\lim_{t\to\infty}y(t)=0.
		\]
		In particular, $u(r)\to0$ as $r\to\infty$. By \eqref{eq:logchange} and \eqref{eq:EFparameters},
		we have
		\[
		N_p(t)=e^{nt}|u(e^t)|^{p+1},
		\qquad
		e^{2t}y^2=e^{nt}|u(e^t)|^2.
		\]
		Consequently,
		\[
		e^{2t}y^2=|u(e^t)|^{1-p}N_p.
		\]
		Using this identity, we rewrite
		\eqref{eq:energyexclude} and
		\eqref{eq:energyexclude-derivative} as
		\begin{equation}\label{i1}
			E_0=\frac{y_t^2}{2}
			+\left(
			\frac1{p+1}
			-\frac{1+ae^{-2t}}2|u(e^t)|^{1-p}
			\right)N_p
		\end{equation}
		and \begin{equation}\label{i2}
			(E_0)_t
			=\left(
			\frac{\delta}{p+1}
			-|u(e^t)|^{1-p}
			\right)N_p.
		\end{equation}
		Since $u(r)\to0$ as $r\to\infty$, there exist
		$T>0$ and $c>0$ such that
		\[
		E_0\ge c(y_t^2+N_p),\qquad
		(E_0)_t\ge0
		\quad\text{for }t\ge T.
		\]
		Together with $\lim_{t\to\infty}E_0(t)=0$,
		these inequalities imply that $E_0\equiv0$
		on $[T,\infty)$, and hence $y\equiv0$ on $[T,\infty)$.
		
		Since $0<p<1$, the nonlinearity is not locally
		Lipschitz at zero, and the standard uniqueness
		theorem for the initial value problem does not
		apply.
		To show that $y\equiv0$ on $\R$, let $t_0\in\R$ be any point
		such that $y(t_0)=y_t(t_0)=0$. By continuity, we deduce from \eqref{i1} and \eqref{i2} that there exist some constants
		$c,C>0$ and $\varepsilon>0$ such that
		\[
		E_0\ge c(y_t^2+N_p),\qquad
		|(E_0)_t|\le CE_0
		\]
		for $|t-t_0|<\varepsilon$.
		Since $E_0(t_0)=0$, Gronwall's inequality yields
		\[
		0\le E_0(t)\le E_0(t_0)e^{C|t-t_0|}=0
		\qquad\text{for }|t-t_0|<\varepsilon.
		\]
		Consequently, $y=y_t=0$ in a neighborhood of $t_0$.
		Thus the nonempty set
		\[
		\{t\in\R:y(t)=y_t(t)=0\}
		\]
		is both open and closed in $\R$.
		It follows that $y\equiv0$ on $\R$.
		\vskip 0.1in
		{Case 4. $\lambda\ge\lambda_H$ and
			$1<p<p_S$.} In this case, $a\le0$ and $\delta>0$.
		Since $u\in H$, we have $y\in H^1(\R)$.
		In particular, $y$ is bounded and
		$y(t)\to0$ as $t\to-\infty$. For $T<0$, set
		\[
		M_T:=\sup_{t\le T}|y(t)|.
		\]
		By \eqref{eq:energyexclude-ends} and \eqref{eq:energyexclude-derivative}, we have
		\[
		\begin{aligned}
			E_0(t)
			&\le\frac{\delta}{p+1}
			\int_{-\infty}^t e^{\delta s}|y(s)|^{p+1}\,\dd s \le\frac{M_T^{p+1}}{p+1}e^{\delta t}
			\le C_0M_T^2e^{\delta t}
		\end{aligned}
		\]
		for $t\le T$, where
		\[
		C_0=\frac{\|y\|_{L^\infty(\mathbb R)}^{p-1}}{p+1}>0,
		\]
		is independent of $T$. Then it follows from $a\le0$ and
		\eqref{eq:energyexclude} that
		\[
		y_t^2
		\le 2E_0+e^{2t}y^2\le M_T^2(2C_0e^{\delta t}+e^{2t})
		\le (2C_0+1)M_T^2e^{\mu_0 t},
		\qquad t\le T,
		\]
		where $\mu_0=\min\{2,\delta\}>0$.
		Using $y(t)\to0$ as $t\to-\infty$, we obtain
		\[
		|y(t)|
		\le\int_{-\infty}^t|y_s(s)|\,\dd s
		\le CM_Te^{\mu_0 t/2},
		\qquad t\le T.
		\]
		Consequently,
		\[
		M_T\le Ce^{\mu_0 T/2}M_T.
		\]
		Taking $T$ sufficiently negative, we obtain $M_T=0$.
		Thus $y\equiv0$ on $(-\infty,T]$, and uniqueness
		for the initial value problem yields $y\equiv0$
		on $\R$.
		\vskip0.1in
		In each of the four cases, we have obtained
		$y\equiv0$, contradicting the nontriviality of $u$.
		This completes the proof of the nonexistence assertions in Theorem \ref{thm:ranges}.
	\end{proof}
	
	\subsection{Existence of solutions with a prescribed number of nodes} \label{sec:exitencenode}
	Throughout this subsection, we assume that
	$1<p<p_S$ and $\lambda<\lambda_H$.
	Set $\nu=\sqrt{\lambda_H-\lambda}>0$ and define
	\[
	A_\nu(y):=\int_{\R}
	(y_t^2+\nu^2y^2+e^{2t}y^2)\,\dd t.
	\]
	Let
	\[
	X_\nu:=\{y\in H^1(\R):e^ty\in L^2(\R)\},
	\qquad
	\|y\|_{X_\nu}:=A_\nu(y)^{1/2}.
	\]
	
	\begin{lemma}\label{lem:formspace}
		The space $X_\nu$ is a Hilbert space, and
		$C_c^\infty(\R)$ is dense in $X_\nu$.
		Moreover,
		\begin{equation}\label{s3}
			X_\nu=\{e^{ht}u(e^t):u\in H\}.
		\end{equation}
		The embedding
		\begin{equation}\label{eq:compact-embedding}
			X_\nu\hookrightarrow
			L^{p+1}(\R,w(t)\,\dd t)
		\end{equation}
		is compact.
	\end{lemma}
	
	\begin{proof}
		Since $\nu>0$, the norm $\|\cdot\|_{X_\nu}$
		is equivalent to
		\[
		\left(\|y\|_{H^1(\R)}^2+
		\|e^ty\|_{L^2(\R)}^2\right)^{1/2}.
		\]
		The completeness follows from that of
		$H^1(\R)$ and $L^2(\R)$, while the density
		of $C_c^\infty(\R)$ follows by cutoff
		and mollification. The change of variables \eqref{eq:logchange}
		maps $\mathcal C$ bijectively onto
		$C_c^\infty(\R)$. For $u\in\mathcal C$,
		integration by parts gives
		\begin{equation}\label{eq:formlog}
			\mathfrak a_\lambda[u]
			=|\mathbb S^{n-1}|A_\nu(y).
		\end{equation}
		Since $\mathfrak a_\lambda^{1/2}$ is equivalent
		to the usual $H^1$ norm, this correspondence
		extends to their completions, which proves
		\eqref{s3}. Finally, we deduce from \eqref{eq:logchange} that
		\begin{equation}\label{eq:nonlinearlog}
			\int_{\R^n}|u|^{p+1}\,\dd x
			=|\mathbb S^{n-1}|
			\int_{\R}w(t)|y|^{p+1}\,\dd t.
		\end{equation}
		By \eqref{eq:formlog}, \eqref{eq:nonlinearlog}
		and the compact radial embedding
		$H^1_{\mathrm{rad}}(\R^n)\hookrightarrow L^{p+1}(\R^n)$, we obtain
		\eqref{eq:compact-embedding}.
	\end{proof}
	\vskip 0.2in
	For $y\in X_\nu$, define
	\[
	B_p(y):=\int_{\R}w(t)|y|^{p+1}\,\dd t,
	\qquad
	J_\nu(y):=\frac12A_\nu(y)-\frac1{p+1}B_p(y).
	\]
	By Lemma~\ref{lem:formspace},
	$J_\nu\in C^1(X_\nu,\R)$. Let $I$ be a nonempty open interval in $\R$,
	possibly unbounded. Set
	\[
	X_\nu(I):=\{y\in X_\nu:
	y=0\text{ a.e. on }\R\setminus I\}
	\]
	and consider the minimization problem
	\begin{equation}\label{eq:interval-minimum}
		d(I):=\inf_{\substack{y\in X_\nu(I)\\B_p(y)=1}}
		A_\nu(y).
	\end{equation}
	
	\begin{lemma}\label{lem:interval-solution}
		The infimum $d(I)$ is positive and is attained
		by a nonnegative function $\varphi_I\in X_\nu(I)$.
		Moreover,
		\[
		f_I:=d(I)^{1/(p-1)}\varphi_I
		\]
		is positive in $I$ and satisfies
		\begin{equation}\label{eq:interval-solution}
			-(f_I)_{tt}+(\nu^2+e^{2t})f_I
			=w(t)f_I^p\qquad\text{in }I.
		\end{equation}
		At every finite endpoint of $I$, $f_I$ vanishes
		and has a nonzero one-sided derivative.
		Furthermore,
		\begin{equation}\label{eq:interval-action}
			c(I):=J_\nu(f_I)
			=\frac{p-1}{2(p+1)}
			d(I)^{\frac{p+1}{p-1}},
		\end{equation}
		and
		\begin{equation}\label{eq:interval-nehari}
			c(I)=
			\inf_{\substack{y\in X_\nu(I)\setminus\{0\}\\
					A_\nu(y)=B_p(y)}}J_\nu(y).
		\end{equation}
	\end{lemma}
	
	\begin{proof}
		By normalizing a nonzero function in
		$C_c^\infty(I)$, we see that $d(I)<\infty$.
		By Lemma~\ref{lem:formspace}, there exists
		a constant $C>0$, independent of $I$, such that
		\[
		B_p(y)^{\frac{2}{p+1}}\le CA_\nu(y),
		\qquad y\in X_\nu.
		\]
		Hence $d(I)\ge C^{-1}>0$.
		
		Let $\{\varphi_j\}$ be a minimizing sequence
		for \eqref{eq:interval-minimum}.
		Passing to a subsequence, we have
		\[
		\varphi_j\rightharpoonup\varphi_I
		\quad\text{in }X_\nu,
		\qquad
		\varphi_j\to\varphi_I
		\quad\text{in }L^{p+1}(\R,w(t)\,\dd t).
		\]
		It follows that $\varphi_I\in X_\nu(I)$,
		$B_p(\varphi_I)=1$ and
		\[
		d(I)\le A_\nu(\varphi_I)
		\le\liminf_{j\to\infty}A_\nu(\varphi_j)
		=d(I).
		\]
		Thus $\varphi_I$ is a minimizer.
		Replacing $\varphi_I$ by $|\varphi_I|$ if necessary,
		we may assume that $\varphi_I\ge0$.
		The Euler--Lagrange equation is
		\[
		-(\varphi_I)_{tt}
		+(\nu^2+e^{2t})\varphi_I
		=d(I)w(t)\varphi_I^p
		\qquad\text{in }I.
		\]
		Hence $f_I=d(I)^{1/(p-1)}\varphi_I$ satisfies
		\eqref{eq:interval-solution}, and
		\[
		A_\nu(f_I)=B_p(f_I)
		=d(I)^{\frac{p+1}{p-1}},
		\]
		which gives \eqref{eq:interval-action}. 	By local regularity, $f_I\in C^2(I)$.
		Since $f_I\ge0$ and $f_I\not\equiv0$,
		uniqueness for the initial value problem implies
		that $f_I>0$ in $I$.
		At every finite endpoint of $I$, $f_I$ vanishes
		by continuity. Since $(f_I)_{tt}$ is bounded
		near such an endpoint, its one-sided derivative
		exists and, by uniqueness, is nonzero.
		
		Finally, for any $y\in X_\nu(I)\setminus\{0\}$
		satisfying $A_\nu(y)=B_p(y)$, we have
		\[
		d(I)\le
		A_\nu\left(\frac{y}{B_p(y)^{1/(p+1)}}\right)
		=B_p(y)^{\frac{p-1}{p+1}}.
		\]
		Consequently,
		\[
		J_\nu(y)=\frac{p-1}{2(p+1)}B_p(y)
		\ge c(I).
		\]
		Since $A_\nu(f_I)=B_p(f_I)$ and $J_\nu(f_I)=c(I)$,
		we obtain \eqref{eq:interval-nehari}.
	\end{proof}
	\vskip0.2in
	We now prove the existence results of
	Theorem~\ref{thm:ranges}.
	
	\begin{proof}[\bf Proof of the existence results of
		Theorem~\ref{thm:ranges}]
		We follow the variational approach of
		Cao and Zhu \cite{CZ} and Bartsch and Willem
		\cite{BW}. Set $c_0=c(\R)$. For $k=0$, we take $I=\R$ in
		Lemma~\ref{lem:interval-solution} and obtain
		a positive solution of \eqref{eq:allEF}
		in $X_\nu$.
		We now consider the case $k\ge1$.
		\vskip0.1in
		For any partition
		\[
		-\infty=t_0<t_1<\cdots<t_k<t_{k+1}=\infty,
		\]
		set $I_i=(t_i,t_{i+1})$, $i=0,\ldots,k$,
		and define
		\begin{equation}\label{eq:partition-minimum}
			c_k:=\inf_{t_1<\cdots<t_k}
			\sum_{i=0}^k c(I_i).
		\end{equation}
		The proof is divided into two steps.
		\vskip0.1in
		\noindent
		{\it Step 1. The infimum $c_k$ is attained.}
		\vskip0.1in
		Let $\{t_i^{(j)}\}_{i=1}^k$ be a minimizing
		sequence of partitions and set
		$I_i^{(j)}=(t_i^{(j)},t_{i+1}^{(j)})$.
		Thus
		\begin{equation}\label{s6}
			\lim_{j\to\infty}
			\sum_{i=0}^k c(I_i^{(j)})=c_k.
		\end{equation}
		By Lemma~\ref{lem:interval-solution}, there exists
		$\varphi_i^{(j)}\in X_\nu(I_i^{(j)})$ such that
		\[
		B_p(\varphi_i^{(j)})=1,\qquad
		A_\nu(\varphi_i^{(j)})=d(I_i^{(j)}).
		\]
		By \eqref{eq:interval-action} and \eqref{s6},
		each sequence $\{\varphi_i^{(j)}\}$ is bounded
		in $X_\nu$. Passing to a subsequence, we may assume that
		\[
		t_i^{(j)}\to\tau_i\in[-\infty,\infty],
		\qquad i=1,\ldots,k,
		\]
		and
		\[
		\varphi_i^{(j)}\rightharpoonup\varphi_i
		\quad\text{in }X_\nu,
		\qquad
		\varphi_i^{(j)}\to\varphi_i
		\quad\text{in }L^{p+1}(\R,w(t)\,\dd t) ~
		\text{ and a.e. in }\R.
		\]
		In particular, $B_p(\varphi_i)=1$.
		Set $\tau_0=-\infty$ and $\tau_{k+1}=\infty$.
		Since $\varphi_i^{(j)}$ vanishes outside
		$(t_i^{(j)},t_{i+1}^{(j)})$, the limit
		$\varphi_i$ vanishes a.e. outside
		$(\tau_i,\tau_{i+1})$.
		Since $\varphi_i\not\equiv0$, we must have
		$\tau_i<\tau_{i+1}$ for every $i=0,\ldots,k$. Thus,
		\[
		-\infty<\tau_1<\cdots<\tau_k<\infty.
		\]
		Moreover,
		\[
		d((\tau_i,\tau_{i+1}))
		\le A_\nu(\varphi_i)
		\le\liminf_{j\to\infty}d(I_i^{(j)}).
		\]
		It follows from \eqref{eq:interval-action} that
		\[
		c_k\le\sum_{i=0}^k c((\tau_i,\tau_{i+1}))
		\le\liminf_{j\to\infty}
		\sum_{i=0}^k c(I_i^{(j)})=c_k.
		\]
		Hence the partition $\{\tau_i\}_{i=1}^k$
		attains $c_k$.
		\vskip0.1in
		\noindent
		{\it Step 2. Construction of a solution with $k$ nodes.}
		\vskip0.1in
		Let $\{t_i\}_{i=1}^k$ be a partition attaining
		$c_k$, and let $f_i=f_{I_i}$ be a positive
		solution on $I_i=(t_i,t_{i+1})$ given by
		Lemma~\ref{lem:interval-solution}.
		Then
		\[
		\sum_{i=0}^k J_\nu(f_i)
		=\sum_{i=0}^k c(I_i)=c_k.
		\]
		We claim that
		\begin{equation}\label{eq:matching}
			(f_{i-1})_t^2(t_i^-)
			=(f_i)_t^2(t_i^+),
			\qquad i=1,\ldots,k.
		\end{equation}
		Let $\eta\in C_c^\infty(\R)$ and set
		\[
		F_\varepsilon(t):=t+\varepsilon\eta(t).
		\]
		For small $|\varepsilon|$, $F_\varepsilon$
		is a strictly increasing diffeomorphism of $\R$.
		Set
		\[
		I_i^\varepsilon:=F_\varepsilon(I_i),
		\qquad
		f_i^\varepsilon:=f_i\circ F_\varepsilon^{-1},
		\]
		and define
		\[
		\theta_i(\varepsilon):=
		\left(
		\frac{A_\nu(f_i^\varepsilon)}
		{B_p(f_i^\varepsilon)}
		\right)^{1/(p-1)}.
		\]
		Then $\theta_i(\varepsilon)f_i^\varepsilon
		\in X_\nu(I_i^\varepsilon)$ and
		\[
		A_\nu(\theta_i(\varepsilon)f_i^\varepsilon)
		=B_p(\theta_i(\varepsilon)f_i^\varepsilon).
		\]
		By \eqref{eq:interval-nehari} and the minimality
		of the partition,
		\[
		\sum_{i=0}^k
		J_\nu(\theta_i(\varepsilon)f_i^\varepsilon)
		\ge\sum_{i=0}^k c(I_i^\varepsilon)
		\ge c_k,
		\]
		with equality at $\varepsilon=0$. By the change of variables $t=F_\varepsilon(s)$,
		both $A_\nu(f_i^\varepsilon)$ and
		$B_p(f_i^\varepsilon)$ are differentiable with
		respect to $\varepsilon$ near zero. Hence $\theta_i(\varepsilon)$ is also differentiable.
		Using
		\[
		J_\nu(\theta_i(\varepsilon)f_i^\varepsilon)
		=\frac{\theta_i(\varepsilon)^2}{2}
		A_\nu(f_i^\varepsilon)
		-\frac{\theta_i(\varepsilon)^{p+1}}{p+1}
		B_p(f_i^\varepsilon),
		\]
		we obtain
		\[
		\begin{aligned}
			0
			&=\left.\frac{\dd}{\dd\varepsilon}
			\sum_{i=0}^k
			J_\nu(\theta_i(\varepsilon)f_i^\varepsilon)
			\right|_{\varepsilon=0} =\sum_{i=0}^k
			\theta_i'(0)(A_\nu(f_i)-B_p(f_i))
			+\left.\frac{\dd}{\dd\varepsilon}
			\sum_{i=0}^k J_\nu(f_i^\varepsilon)
			\right|_{\varepsilon=0}.
		\end{aligned}
		\]
		Since $A_\nu(f_i)=B_p(f_i)$, it follows that
		\begin{equation}\label{eq:partition-variation}
			\left.\frac{\dd}{\dd\varepsilon}
			\sum_{i=0}^k J_\nu(f_i^\varepsilon)
			\right|_{\varepsilon=0}=0.
		\end{equation}
		For $t\in I_i$, define
		\[
		E_i(t):=\frac12(f_i)_t^2
		-\frac{\nu^2+e^{2t}}2f_i^2
		+\frac{w(t)}{p+1}f_i^{p+1}.
		\]
		By \eqref{eq:energyexclude-derivative}, we have
		\[
		(E_i)_t=-e^{2t}f_i^2
		+\frac{\delta}{p+1}w(t)f_i^{p+1}.
		\]
		Changing variables in $J_\nu(f_i^\varepsilon)$,
		we obtain
		\[
		\begin{aligned}
			J_\nu(f_i^\varepsilon)
			=\int_{I_i}\bigg[
			&\frac{(f_i)_t^2}{2(F_\varepsilon)_t}
			+\frac{\nu^2+e^{2F_\varepsilon(t)}}2
			f_i^2(F_\varepsilon)_t-\frac{w(F_\varepsilon(t))}{p+1}
			f_i^{p+1}(F_\varepsilon)_t
			\bigg]\dd t.
		\end{aligned}
		\]
		Since $\eta$ has compact support, differentiating at $\varepsilon=0$, we obtain
		\[
		\begin{aligned}
			\left.\frac{\dd}{\dd\varepsilon}
			J_\nu(f_i^\varepsilon)
			\right|_{\varepsilon=0} &=-\int_{I_i}E_i\eta_t\,\dd t
			+\int_{I_i}
			\left(e^{2t}f_i^2
			-\frac{\delta}{p+1}w(t)f_i^{p+1}\right)
			\eta\,\dd t\\
			& =-\int_{I_i}(E_i\eta)_t\,\dd t,
		\end{aligned}
		\]	where the last equality follows from
		\eqref{eq:energyexclude-derivative}.
		Since $f_i$ vanishes at every finite endpoint
		of $I_i$ and $\eta$ has compact support,
		we deduce from \eqref{eq:partition-variation} that
		\[
		0=\frac12\sum_{i=1}^k
		\left(
		(f_i)_t^2(t_i^+)
		-(f_{i-1})_t^2(t_i^-)
		\right)\eta(t_i).
		\]
		Since $\eta$ is arbitrary, \eqref{eq:matching} holds.
		\vskip0.1in
		By Lemma~\ref{lem:interval-solution},
		\[
		(f_{i-1})_t(t_i^-)<0<
		(f_i)_t(t_i^+).
		\]
		It follows from \eqref{eq:matching} that
		\[
		(f_{i-1})_t(t_i^-)
		=-(f_i)_t(t_i^+),
		\qquad i=1,\ldots,k.
		\]
		Consequently, the function
		\[
		y(t):=\sum_{i=0}^k(-1)^i f_i(t)
		\]
		belongs to $X_\nu\cap C^1(\R)$ and is a weak
		solution of \eqref{eq:allEF} on $\R$.
		It has exactly $k$ zeros, all of which are
		simple. Moreover, by construction,
		\begin{equation}\label{eq:nodal-action-minimum}
			J_\nu(y)=\sum_{i=0}^k J_\nu(f_i)=c_k.
		\end{equation}
		This equality also holds for $k=0$.
		\vskip0.1in
		Finally, for each $k\ge0$, let $y$ be the
		solution constructed above and set
		\[
		u(r)=r^{-h}y(\log r).
		\]
		By \eqref{s3}, we have $u\in H$.
		For $\varphi\in\mathcal C$, put $\psi(t)=e^{ht}\varphi(e^t)$.
		By   \eqref{eq:formlog} and the weak equation \eqref{eq:allEF} for  $y$,
		\[
		\begin{aligned}
			\mathfrak a_\lambda(u,\varphi)
			&=|\mathbb S^{n-1}|\int_{\R}
			\big(y_t\psi_t+(\nu^2+e^{2t})y\psi\big)\,\dd t\\
			&=|\mathbb S^{n-1}|\int_{\R}w(t)|y|^{p-1}y\psi\,\dd t
			=\int_{\R^n}|u|^{p-1}u\varphi\,\dd x .
		\end{aligned}
		\]
		By density, the above identity holds for
		every $\varphi\in H$, and hence for every
		$\varphi\in H^1(\R^n)$ by spherical averaging.
		Thus $u$ is a weak solution of \eqref{eq:main}.   
		Moreover, $u$ has exactly $k$ nodes
		and is positive when $k=0$.
		This completes the proof.
		
	\end{proof}
	
	\section{Asymptotic behavior and the shooting problem}
	\label{sec:endpoints}
	Throughout this section, we   assume
	\eqref{eq:range} and set
	\[
	K:=\frac{2}{p-1}-h>0.
	\]In Subsection~\ref{sec:3.1}, we study the behavior
	of bound states near the origin and establish
	the local existence and uniqueness of solutions
	to the radial shooting problem
	\eqref{eq:radial}--\eqref{eq:ivp}.
	In Subsection~\ref{sec:3.2}, we prove the global
	existence of shooting solutions and determine
	the precise decay rates of bound states at
	infinity, thereby completing the proof of
	Theorem~\ref{thm:existence}.
	Finally, in Subsection~\ref{sec:3.3}, we study
	the linearized equation and derive some estimates
	needed for the comparison argument in
	Section~\ref{sec:comparison}.
	
	\subsection{Behavior near the origin} \label{sec:3.1}
	We first investigate the asymptotic behavior of bound states
	near the origin. The following result can also be deduced
	from the general asymptotic analysis of Felli, Ferrero and
	Terracini \cite[Theorem~1.6]{FFT2011}, since in the radial
	case the corresponding eigenvalue of the angular operator
	is $-\lambda$. For completeness, we give a direct proof
	based on the radial equation.
	
	\begin{lemma}\label{lem:origin}
		For every bound state $u$ of \eqref{eq:main},
		the limit
		\[
		\alpha_\lambda(u)
		=\lim_{r\downarrow0}r^\sigma u(r)
		\]
		exists and is nonzero.
	\end{lemma}
	
	\begin{proof}
		Let $y$ be given by \eqref{eq:logchange}.
		Since $u\in H$, we have $y\in H^1(\R)$.
		Equation \eqref{eq:allEF} can be written as
		\begin{equation}\label{eq:origin-linear}
			y_{tt}=(\nu^2+q(t))y,
		\end{equation}
		where
		\[
		q(t):=e^{2t}-w(t)|y(t)|^{p-1}.
		\]
		Since $y$ is bounded and $0<\delta<2$, we have
		\[
		q(t)=O(e^{\delta t})
		\qquad\text{as }t\to-\infty.
		\]
		We first construct a solution of
		\eqref{eq:origin-linear} of the form
		$
		\widetilde Y(t)=e^{\nu t}\widetilde Z(t).
		$
		Substituting this expression into
		\eqref{eq:origin-linear}, we obtain
		\[
		\widetilde Z_{tt}+2\nu\widetilde Z_t
		=q(t)\widetilde Z.
		\]
		Consider the integral equation
		\begin{equation}\label{eq:origin-integral}
			\widetilde Z(t)
			=1+\frac1{2\nu}\int_{-\infty}^t
			(1-e^{-2\nu(t-s)})q(s)
			\widetilde Z(s)\,\dd s.
		\end{equation}
		For $T<0$, let $C_b((-\infty,T])$ denote the
		Banach space of bounded continuous functions on
		$(-\infty,T]$, equipped with the supremum norm
		\[
		\|\widetilde Z\|_\infty
		:=\sup_{t\le T}|\widetilde Z(t)|.
		\]
		Since
		\[
		\frac1{2\nu}\int_{-\infty}^T
		|q(s)|\,\dd s\to0
		\qquad\text{as }T\to-\infty,
		\]
		the right-hand side of \eqref{eq:origin-integral}
		defines a contraction on $C_b((-\infty,T])$
		for sufficiently negative $T$.
		Hence \eqref{eq:origin-integral} admits a unique
		solution $\widetilde Z\in C_b((-\infty,T])$.
		
		Differentiating \eqref{eq:origin-integral},
		we obtain
		\[
		\widetilde Z_t(t)
		=\int_{-\infty}^t
		e^{-2\nu(t-s)}q(s)\widetilde Z(s)\,\dd s.
		\]
		Since $q(t)=O(e^{\delta t})$ and
		$\widetilde Z$ is bounded, it follows that
		\[
		\widetilde Z(t)=1+O(e^{\delta t}),\qquad
		\widetilde Z_t(t)=O(e^{\delta t})
		\qquad\text{as }t\to-\infty.
		\]
		Thus $\widetilde Y=e^{\nu t}\widetilde Z$
		is a nontrivial solution of
		\eqref{eq:origin-linear} and belongs to
		$H^1(-\infty,T)$.
		
		\medbreak
		
		Since $y$ and $\widetilde Y$ satisfy the same
		linear equation, their Wronskian
		\[
		W_0(t):=y_t(t)\widetilde Y(t)
		-y(t)\widetilde Y_t(t)
		\]
		is constant.
		Moreover, since
		$y,\widetilde Y\in H^1(-\infty,T)$,
		we have $W_0\in L^1(-\infty,T)$.
		Hence $W_0\equiv0$, and there exists a
		constant $\alpha\in\R$ such that
		\[
		y(t)=\alpha\widetilde Y(t)
		=\alpha e^{\nu t}\widetilde Z(t).
		\]
		Since $y$ is nontrivial, uniqueness for
		\eqref{eq:origin-linear} implies that
		$\alpha\ne0$. 	Recalling that $\sigma=h-\nu$ and $t=\log r$,
		we obtain
		\[
		\lim_{r\downarrow0}r^\sigma u(r)
		=\lim_{t\to-\infty}e^{-\nu t}y(t)
		=\alpha\lim_{t\to-\infty}\widetilde Z(t)
		=\alpha\ne0.
		\]
		This completes the proof.   
	\end{proof}
	
	In view of Lemma~\ref{lem:origin}, we use
	$\alpha_\lambda(u)$ as the shooting parameter.
	Following Mukherjee, Nam and Nguyen \cite[Section~6]{MNN},
	we introduce the change of variables
	\begin{equation}\label{eq:weightintro}
		v(r)=r^\sigma u(r).
	\end{equation} 
	Let
	\[
	d:=n-2\sigma=2+2\nu,\qquad
	b:=2-(p-1)\sigma=(p-1)(K+\nu)>0.
	\]
	Then \eqref{eq:radial} becomes
	\begin{equation}\label{eq:weighted-radial}
		v_{rr}+\frac{d-1}{r}v_r-v
		+r^{b-2}|v|^{p-1}v=0,
		\qquad r>0.
	\end{equation}
	We next study the initial value problem for
	\eqref{eq:weighted-radial} with $v(0)=\alpha$.
	In the attractive case $0<\lambda<\lambda_H$,
	Yang, Zeng and Zhang \cite[Lemma~2.4]{YZZ}
	established a local parametrization of radial solutions
	near the origin.
	Here we give a unified treatment of both the attractive
	and repulsive cases by means of an integral equation.
	
	\begin{lemma}\label{lem:local-shooting}
		For each $\alpha\in\R$,
		equation \eqref{eq:weighted-radial} admits
		a unique local solution $v=v(r,\alpha)$ with
		$\lim_{r\downarrow0}v(r,\alpha)=\alpha$.
		The solution depends continuously on
		$(\lambda,\alpha)$ and is continuously
		differentiable in $\alpha$ on compact radial
		intervals on which it exists. Moreover, as $r\downarrow0$,
		\begin{equation}\label{eq:local}
			v=\alpha+O(r^2+r^b),\qquad
			rv_r=O(r^2+r^b),
		\end{equation}
		and
		\begin{equation}\label{eq:local-alpha}
			\partial_\alpha v=1+O(r^2+r^b),\qquad
			r\partial_\alpha v_r=O(r^2+r^b),
		\end{equation}
		uniformly for $(\lambda,\alpha)$ in compact
		subsets of $(-\infty,\lambda_H)\times\R$.
	\end{lemma}
	
	\begin{proof}
		Recall that $d=2+2\nu>2$ and $b>0$.
		Equation \eqref{eq:weighted-radial} can be
		written as
		\begin{equation}\label{a1}
			(r^{d-1}v_r)_r
			=r^{d-1}v-r^{d+b-3}|v|^{p-1}v.
		\end{equation}
		If $v(r)\to\alpha$ as $r\downarrow0$, then
		$v$ is bounded near zero. Since $d>2$ and
		$b>0$, the right-hand side of \eqref{a1} is integrable
		near zero. Thus $r^{d-1}v_r$ has a finite
		limit as $r\downarrow0$.
		This limit must be zero, since otherwise
		$v$ would be unbounded near zero. Then we have
		\begin{equation}\label{eq:local-integral}
			\begin{aligned}
				v(r)=\alpha+\int_0^r s^{1-d}
				\int_0^s \big(
				&\tau^{d-1}v(\tau) -\tau^{d+b-3}|v(\tau)|^{p-1}v(\tau)
				\big)\,\dd\tau\,\dd s.
			\end{aligned}
		\end{equation}
		Conversely, any continuous solution of
		\eqref{eq:local-integral} satisfies
		\eqref{eq:weighted-radial} for $r>0$
		and $v(0)=\alpha$.	By \eqref{eq:local-integral}, we have
		\[
		v(r)-\alpha=O(r^2+r^b).
		\]
		Differentiating \eqref{eq:local-integral}
		with respect to $r$, we obtain
		\[
		rv_r(r)=r^{2-d}\int_0^r
		\left(
		s^{d-1}v(s)-s^{d+b-3}|v(s)|^{p-1}v(s)
		\right)\dd s
		=O(r^2+r^b).
		\]
		This proves \eqref{eq:local}.
		
		Let $\mathcal T$ denote the right-hand side
		of \eqref{eq:local-integral} and consider
		the closed ball
		\[
		\mathcal B_R:=
		\{v\in C([0,R]):\|v-\alpha\|_\infty\le1\}.
		\]
		Since
		\[
		\int_0^r s^{1-d}\int_0^s
		(\tau^{d-1}+\tau^{d+b-3})
		\,\dd\tau\,\dd s
		=\frac{r^2}{2d}
		+\frac{r^b}{b(d+b-2)},
		\]
		we have
		\[
		\|\mathcal T v-\alpha\|_\infty
		\le C(R^2+R^b)
		\]
		for $v\in\mathcal B_R$.
		Moreover, since $p>1$, the function
		$|v|^{p-1}v$ is locally Lipschitz, and hence
		\[
		\|\mathcal T v_1-\mathcal T v_2\|_\infty
		\le C(R^2+R^b)\|v_1-v_2\|_\infty
		\]
		for $v_1,v_2\in\mathcal B_R$.
		Taking $R$ sufficiently small, we see that
		$\mathcal T$ maps $\mathcal B_R$ into itself
		and is a contraction. This proves the local
		existence and uniqueness.
		
		For $(\lambda,\alpha)$ in any compact subset of
		$(-\infty,\lambda_H)\times\R$, we may choose $R>0$
		uniformly so that $\mathcal T$ is a contraction
		with contraction constant at most $1/2$. Writing the fixed point equation in terms of $v-\alpha$
		puts all contractions on the same closed unit ball.
		The map depends continuously on $(\lambda,\alpha)$ by
		dominated convergence, so its fixed point is continuous
		by the uniform contraction principle \cite[Theorem~9.11]{Teschl}. 	Moreover, $\mathcal T$ is of class $C^1$ in
		$(\alpha,v)$ and $\|D_v\mathcal T\|\le1/2$.
		By the implicit function theorem, $v$ is
		continuously differentiable in $\alpha$.

		Let $P=\partial_\alpha v$.
		Differentiating \eqref{eq:local-integral}
		with respect to $\alpha$, we obtain
		\[
		\begin{aligned}
			P(r)=1+\int_0^r s^{1-d}\int_0^s
			\big(
			&\tau^{d-1}P(\tau) -p\tau^{d+b-3}|v(\tau)|^{p-1}P(\tau)
			\big)\,\dd\tau\,\dd s.
		\end{aligned}
		\]
		Since $\|D_v\mathcal T\|\le1/2$, we have
		\[
		\|P\|_\infty\le1+\frac12\|P\|_\infty,
		\]
		and hence $\|P\|_\infty\le2$.
		The same estimates as above yield
		\[
		P(r)=1+O(r^2+r^b),\qquad
		rP_r(r)=O(r^2+r^b),
		\]
		which proves \eqref{eq:local-alpha}.
		All these estimates are uniform for
		$(\lambda,\alpha)$ in compact subsets of
		$(-\infty,\lambda_H)\times\R$. Finally, applying
		\cite[Theorem~2.11]{Teschl} away from $r=0$ extends this
		parameter dependence to every compact radial interval
		on which the solution exists. 
	\end{proof}
	\subsection{Global existence and behavior at infinity}\label{sec:3.2}
	We next establish the global existence of the
	local solution obtained in
	Lemma~\ref{lem:local-shooting}.
	
	\begin{lemma}\label{lem:global-shooting}
		For each $\alpha\in\R$, the local solution
		$v(r,\alpha)$ given by
		Lemma~\ref{lem:local-shooting}
		extends uniquely to $(0,\infty)$.
	\end{lemma}
	
	\begin{proof}
		For simplicity, write $v=v(r,\alpha)$.
		Define
		\[
		\mathcal E(r):=\frac12(v_r^2+v^2)
		+\frac{r^{b-2}}{p+1}|v|^{p+1}.
		\]
		Differentiating $\mathcal E$ and using
		\eqref{eq:weighted-radial}, we obtain
		\[
		\mathcal E_r
		=-\frac{d-1}{r}v_r^2+2vv_r
		+\frac{b-2}{p+1}r^{b-3}|v|^{p+1}.
		\]
		Since $d>2$ and $2vv_r\le v^2+v_r^2$,
		we have
		\[
		\mathcal E_r
		\le\left(2+\frac{|b-2|}{r}\right)\mathcal E.
		\]
		Fix $r_0>0$ in the interval of existence of $v$.
		By Gronwall's inequality,
		\[
		\mathcal E(r)
		\le\mathcal E(r_0)e^{2(r-r_0)}
		\left(\frac{r}{r_0}\right)^{|b-2|}
		\]
		for $r\ge r_0$ in the interval of existence.
		Thus $v$ and $v_r$ cannot blow up at any
		finite positive radius.
		By the continuation theorem for ordinary
		differential equations  \cite[Corollary~2.16]{Teschl}, $v$ extends uniquely
		to $(0,\infty)$.
	\end{proof}
	For each $\alpha\in\R$, we define the shooting
	solution of \eqref{eq:radial} by
	\begin{equation}\label{eq:shooting-solution}
		u(r,\alpha):=r^{-\sigma}v(r,\alpha),
		\qquad r>0.
	\end{equation}
	Combining Lemmas~\ref{lem:origin},
	\ref{lem:local-shooting} and
	\ref{lem:global-shooting}, we obtain the
	following corollary.
	
	\begin{corollary}\label{cor:bound-state-shooting}
		Every bound state $u$ of \eqref{eq:main}
		satisfies
		\begin{equation}\label{eq:bound-state-shooting}
			u(r)=r^{-\sigma}v(r,\alpha_\lambda(u))
			=u(r,\alpha_\lambda(u)),
			\qquad r>0,
		\end{equation}
		where $\alpha_\lambda(u)\ne0$.
	\end{corollary}
	
	Having established the behavior of bound states
	near the origin, we now turn to their asymptotic
	behavior at infinity.
	\begin{lemma}\label{lem:infinity}
		Let $u$ be a nontrivial solution of
		\eqref{eq:radial} satisfying
		\begin{equation}\label{eq:decay-assumption}
			\lim_{r\to\infty}u(r)
			=\lim_{r\to\infty}u_r(r)=0.
		\end{equation}
		Then there exists a constant $\beta\ne0$
		such that, as $r\to\infty$,
		\begin{equation}\label{eq:bound-state-decay}
			\begin{aligned}
				u(r)&=\beta r^{-(n-1)/2}e^{-r}
				(1+O(r^{-1})),\\
				u_r(r)&=-\beta r^{-(n-1)/2}e^{-r}
				(1+O(r^{-1})).
			\end{aligned}
		\end{equation}
		In particular, every bound state of
		\eqref{eq:main} satisfies
		\eqref{eq:bound-state-decay} and has
		only finitely many nodes.
	\end{lemma}
	\begin{proof}
		Set $m=(n-1)/2$ and $z(r)=r^mu(r)$.
		By \eqref{eq:decay-assumption} and the
		argument in the proof of
		\cite[Lemma~2.2]{YZZ}, we have
		\begin{equation}\label{eq:preliminary-decay}
			\lim_{r\to\infty}e^rz(r)=\beta,
			\qquad
			\lim_{r\to\infty}e^rz_r(r)=-\beta
		\end{equation}
		for some $\beta\ne0$.
		Although the authors consider the attractive
		case, their argument at infinity applies
		equally well to $\lambda\le0$, since the
		term $\lambda/r^2$ is of order $O(r^{-2})$
		regardless of the sign of $\lambda$.
		
		\medbreak
		
		We next improve the estimates in
		\eqref{eq:preliminary-decay}.
		By \eqref{eq:radial}, we have
		\begin{equation}\label{eq:infinity-ode}
			z_{rr}=(1+q(r))z,
			\qquad
			q(r):=\frac{\mu_1}{r^2}-|u(r)|^{p-1},
		\end{equation}
		where $\mu_1=\nu^2-1/4$.
		Since $p>1$, it follows from
		\eqref{eq:preliminary-decay} that
		\[
		q(r)=O(r^{-2})
		\qquad\text{as }r\to\infty.
		\]
		Set
		\[
		V(r):=\frac{e^rz(r)}{\beta}.
		\]
		Then
		\[
		V_{rr}-2V_r=q(r)V,
		\qquad
		\lim_{r\to\infty}V(r)=1,
		\qquad
		\lim_{r\to\infty}V_r(r)=0.
		\]
		Then we obtain
		\begin{equation}\label{eq:infinity-Vr}
			V_r(r)
			=-\int_r^\infty
			e^{-2(s-r)}q(s)V(s)\,\dd s,
		\end{equation}
		and 
		\begin{equation}\label{eq:infinity-integral}
			V(r)=1+\frac12\int_r^\infty
			\left(1-e^{-2(s-r)}\right)
			q(s)V(s)\,\dd s.
		\end{equation}
		Since $V$ is bounded near infinity and
		$q(r)=O(r^{-2})$, it follows from
		\eqref{eq:infinity-Vr} and
		\eqref{eq:infinity-integral} that
		\[
		V_r(r)=O(r^{-2}),\qquad
		V(r)=1+O(r^{-1})
		\qquad\text{as }r\to\infty.
		\]
		Recalling that
		\[
		u(r)=\beta r^{-m}e^{-r}V(r),
		\]
		we obtain \eqref{eq:bound-state-decay}.
		
		\medbreak
		Finally, we give a direct proof that every bound state
		of \eqref{eq:main} satisfies \eqref{eq:decay-assumption}.
		For a related argument, see
		\cite[proof of Corollary~2.3]{YZZ}.  Let $u$ be a bound state of
		\eqref{eq:main}.
		Since $u\in H$, we have
		$z\in H^1(1,\infty)$ and hence
		\[
		z(r)\to0
		\qquad\text{as }r\to\infty.
		\]
		In particular, $u(r)\to0$ as $r\to\infty$.
		Thus $q$ is bounded on $[1,\infty)$,
		and \eqref{eq:infinity-ode} implies that
		$z_{rr}\in L^2(1,\infty)$.
		Consequently, $z_r\in H^1(1,\infty)$
		and hence $z_r(r)\to0$ as $r\to\infty$.
		Since
		\[
		u_r=r^{-m}\left(z_r-\frac mr z\right),
		\]
		we conclude that $u$ satisfies
		\eqref{eq:decay-assumption}.
		Therefore \eqref{eq:bound-state-decay} holds. 	Moreover, by  Lemma~\ref{lem:origin} and
		\eqref{eq:bound-state-decay}, $u$ has no
		zeros near zero or infinity.
		Since every positive zero of $u$ is simple
		by uniqueness for the initial value problem
		associated with \eqref{eq:radial}, it follows
		that $u$ has only finitely many nodes.
	\end{proof}
	
	We are now ready to prove Theorem~\ref{thm:existence}.
	
	\begin{proof}[\bf Proof of Theorem~\ref{thm:existence}]
		By Theorem~\ref{thm:ranges},
		equation \eqref{eq:main} admits a bound state
		if and only if \eqref{eq:range} holds.
		Moreover, in this range, for every integer
		$k\ge0$, there exists a bound state with
		exactly $k$ nodes.	
		Let $u$ be any bound state of \eqref{eq:main}.
		By Lemma~\ref{lem:origin}, the limit in
		\eqref{eq:alpha} exists and is nonzero.
		By Lemma~\ref{lem:infinity}, $u$ has only
		finitely many positive zeros, all of which
		are simple by uniqueness for the initial
		value problem associated with
		\eqref{eq:radial}.
		This completes the proof.
	\end{proof}

	\subsection{The linearized equation}\label{sec:3.3}
	
	We next study the derivative of the shooting solution with respect
	to its initial coefficient.  For any $\alpha\in\R$, let
	$u=u(r,\alpha)$ be the corresponding shooting solution
	and set
	\[
	\eta(r):=\partial_\alpha u(r,\alpha).
	\]
	By Lemma~\ref{lem:local-shooting} and continuous differentiability
	of the flow with respect to initial data at any positive radius,
	$\eta$ is defined on $(0,\infty)$. Since the derivative of
	$z\mapsto |z|^{p-1}z$ is $p|z|^{p-1}$, even at $z=0$,
	differentiating \eqref{eq:radial} and using \eqref{eq:local-alpha}, we obtain      
	\begin{equation}\label{eq:variation}
		\eta_{rr}+\frac{n-1}{r}\eta_r
		+\left(\frac{\lambda}{r^2}-1
		+p|u|^{p-1}\right)\eta=0,
		\qquad
		\lim_{r\downarrow0}r^\sigma\eta(r)=1.
	\end{equation}
	
	\begin{lemma}\label{lem:linearized-origin}
		If $u=u(r,\alpha)$ is a bound state, then
		every element of $\ker\mathcal L_{\lambda,u}$
		is a constant multiple of $\eta$.
	\end{lemma}
	
	\begin{proof}
		Let $\xi\in\ker\mathcal L_{\lambda,u}$.
		Set
		\[
		t=\log r,\qquad
		Y_1(t)=r^h\xi(r),\qquad
		Y_2(t)=r^h\eta(r).
		\]
		Then $Y_1$ and $Y_2$ satisfy the same
		linear equation
		\[
		Y_{tt}
		=\left(\nu^2+e^{2t}
		-pe^{2t}|u(e^t)|^{p-1}\right)Y.
		\]
		Since $\xi\in H$, we have
		$Y_1\in H^1(\R)$ by \eqref{s3}.
		On the other hand, it follows from
		\eqref{eq:local-alpha} that
		\[
		Y_2(t)=e^{\nu t}(1+o(1)),\qquad
		(Y_2)_t(t)=e^{\nu t}(\nu+o(1))
		\]
		as $t\to-\infty$.  	Since $\nu>0$, we have
		$Y_2\in H^1(-\infty,0)$. 	The Wronskian
		\[
		W_2(t):=(Y_1)_tY_2-Y_1(Y_2)_t
		\]
		is constant on $\R$.
		Moreover, since
		$Y_1,Y_2\in H^1(-\infty,0)$,
		we have $W_2\in L^1(-\infty,0)$.
		Hence $W_2\equiv0$.
		As $Y_2$ is nontrivial, there exists
		a constant $c\in\R$ such that
		$Y_1=cY_2$ on $\R$.
		Consequently, $\xi=c\eta$ on $(0,\infty)$.
	\end{proof}

	For the comparison argument in the next section,
	we need a more precise estimate of the logarithmic
	derivative at infinity.
	\begin{lemma}\label{lem:tail}
		Let $u$ be a bound state of \eqref{eq:main}.
		Suppose that either $g=u$ or $g$ is a
		nontrivial radial solution of
		\[
		\mathcal L_{\lambda,u}g=0
		\quad\text{in }\R^n \setminus\overline{B_R}
		\]
		with $g\in H^1(\R^n\setminus\overline{B_R})$
		for some $R>0$.
		Set
		\[
		f(r)=r^{(n-1)/2}g(r),\qquad
		\mu_1=\nu^2-\frac14.
		\]
		Then there exists a constant $C\ne0$ such that,
		as $r\to\infty$,
		\begin{equation}\label{eq:tail}
			f(r)=Ce^{-r}(1+O(r^{-1})),\qquad
			\frac{f_r(r)}{f(r)}
			=-1-\frac{\mu_1}{2r^2}+O(r^{-3}).
		\end{equation}
	\end{lemma}
	
	\begin{proof}
		In both cases, $f$ satisfies
		\[
		f_{rr}=(1+q(r))f,
		\]
		where
		\[
		q(r)=\frac{\mu_1}{r^2}
		-a|u(r)|^{p-1},
		\qquad
		a=
		\begin{cases}
			1, & g=u,\\
			p, & \mathcal L_{\lambda,u}g=0.
		\end{cases}
		\]
		By \eqref{eq:bound-state-decay}, we have
		\[
		q(r)=\frac{\mu_1}{r^2}+O(e^{-cr})
		\qquad\text{as }r\to\infty
		\]
		for some $c>0$.  Since $q(r)=O(r^{-2})$ as $r\to\infty$, the integral
		equation \eqref{eq:infinity-integral} with the above
		function $q$ admits a unique bounded continuous solution
		$V$ on $[R_1,\infty)$ for $R_1>R$ sufficiently large,
		by the contraction mapping theorem.
		Arguing as in the proof of Lemma~\ref{lem:infinity},
		we obtain
		\[
		V(r)=1+O(r^{-1}),\qquad V_r(r)=O(r^{-2})
		\]
		as $r\to\infty$.
		Since both $f$ and $e^{-r}V(r)$ belong to
		$H^1(R_1,\infty)$ and satisfy the same linear equation,
		their Wronskian vanishes identically, as in the proof of
		Lemma~\ref{lem:origin}.
		Consequently,
		\[
		f(r)=Ce^{-r}V(r)
		\]
		for some $C\ne0$.
		This proves the first assertion in \eqref{eq:tail}.
		
		Differentiating \eqref{eq:infinity-integral},
		we obtain
		\[
		\begin{aligned}
			V_r(r)
			&=-\int_r^\infty
			e^{-2(s-r)}q(s)V(s)\,\dd s\\
			&=-\mu_1\int_r^\infty
			\frac{e^{-2(s-r)}}{s^2}\,\dd s
			+O(r^{-3})\\
			&=-\frac{\mu_1}{2r^2}+O(r^{-3}),
		\end{aligned}
		\]
		where the last equality follows from
		integration by parts.
		Consequently,
		\[
		\frac{f_r(r)}{f(r)}
		=-1+\frac{V_r(r)}{V(r)}
		=-1-\frac{\mu_1}{2r^2}+O(r^{-3}).
		\]
		This completes the proof.
	\end{proof}
	
	To study the zeros of the shooting variation
	$\eta=\partial_\alpha u$, we shall compare
	$\eta$ with $u$ on each nodal interval.
	The main difficulty is to control the sign
	of their Wronskian across the zeros of $u$.
	We address this issue in the next section.
	\section{A Wronskian comparison principle}
	\label{sec:comparison}
	Throughout this section we assume $n\ge3$, $1<p<p_S$ and $\lambda<\lambda_H$. For $\alpha>0$, let $u=u(r,\alpha)$ be the
	solution of \eqref{eq:radial}--\eqref{eq:ivp}
	and set
	\[
	\eta(r):=\partial_\alpha u(r,\alpha).
	\]  We introduce the Wronskian
	\begin{equation}\label{eq:wronskian}
		\mathcal W(r)
		:=r^{n-1}(u_r\eta-u\eta_r).
	\end{equation} 
	The main purpose of this section is to establish
	the positivity of the Wronskian.
	\begin{proposition}\label{prop:wronskian}
		\begin{enumerate}
			\item[(i)]
			If $u$ is a bound state of \eqref{eq:main},
			then
			\begin{equation}\label{eq:wronskian-positive}
				\mathcal W(r)>0
				\qquad\text{for all }r>0,
			\end{equation}
			and
			\begin{equation}\label{eq:wronskian-infinity}
				\liminf_{r\to\infty}\mathcal W(r)>0.
			\end{equation}
			
			\item[(ii)]
			If $u(R)=0$ for some $R>0$, then
			\begin{equation}\label{eq:wronskian-finite}
				\mathcal W(r)>0
				\qquad\text{for all }0<r\le R.
			\end{equation}
		\end{enumerate}
	\end{proposition}
	
	The importance of Proposition~\ref{prop:wronskian}
	lies in the identity
	\[
	\left(\frac{\eta}{u}\right)_r
	=-\frac{\mathcal W}{r^{n-1}u^2}
	\]
	on every nodal interval of $u$.
	In particular, \eqref{eq:wronskian-positive}
	implies that $\eta/u$ is strictly decreasing
	on each such interval.
	This observation will play a crucial role in
	the proof of uniqueness and nondegeneracy. Differentiating \eqref{eq:wronskian}, we obtain
	\begin{equation}\label{eq:wronskian-derivative}
		\mathcal W_r
		=(p-1)r^{n-1}|u|^{p-1}u\eta.
	\end{equation} 	At every zero $r_i$ of $u$, we have
	\[
	\mathcal W(r_i)
	=r_i^{n-1}u_r(r_i)\eta(r_i).
	\]
	Thus Proposition~\ref{prop:wronskian} also determines
	the sign of $\eta$ at each zero of $u$, see Lemma \ref{cor:interlacing}.
	As we shall see later in Subsection \ref{sec:wronskian-consequences}, this allows us to study
	the dependence of the zeros of $u$ on the shooting
	parameter $\alpha$. 
	
	\medbreak
	We first establish a general comparison principle
	in Subsection~\ref{sec:general-comparison}.
	We then apply it to the attractive case
	$0<\lambda<\lambda_H$ in Subsection~\ref{sec:att}
	and to the repulsive and free cases $\lambda\le0$
	in Subsection~\ref{sec:rep}.  Finally, in Subsection~\ref{sec:wronskian-consequences},
	we derive several consequences of
	Proposition~\ref{prop:wronskian} concerning
	the shooting variation and the motion of the nodes.
	
	\subsection{A general comparison principle}
	\label{sec:general-comparison} 
	In this subsection, we establish a unified comparison principle
	to prove both assertions of
	Proposition~\ref{prop:wronskian}.
	Let $R\in(0,\infty]$ and assume that
	\begin{equation}\label{eq:right-end-condition}
		\begin{cases}
			u(R,\alpha)=0,
			& \text{if }R<\infty,\\[1mm]
			u(\cdot,\alpha)\text{ is a bound state},
			& \text{if }R=\infty.
		\end{cases}
	\end{equation}
	By continuity of $\mathcal W$, it suffices
	in either case to prove
	\begin{equation}\label{eq:W-right-end}
		\mathcal W(r)>0
		\quad\text{for }0<r<R,
		\qquad
		\liminf_{r\uparrow R}\mathcal W(r)>0.
	\end{equation}
	We first introduce a change of variables. Let $s=s(r)$ be a smooth change of variables
	from $(0,R)$ onto $(s_-,s_+)$, with
	\begin{equation}
		-\infty\le s_-<s_+\le+\infty, \quad \text{ and }\quad s_r>0.
	\end{equation}
	Set
	\begin{equation}\label{eq:comparison-transform}
		y(s):=a(r)u(r),\qquad
		\phi(s):=a(r)\eta(r),
	\end{equation}
	where $a(r)>0$, and both $s$ and $a$ are
	independent of $\alpha$.
	We also impose the condition 
	\begin{equation}\label{eq:invariance}
		\frac{a(r)^2}{s_r(r)}=r^{n-1}.
	\end{equation}  Then by a direct calculation, 
	\[
	\mathcal W(r)=\frac{a^2}{s_r}(u_r\eta-u\eta_r)=y_s\phi-y\phi_s.
	\]
	To study the sign of the Wronskian, we set
	\begin{equation}\label{eq:WJ}
		W:=y_s\phi-y\phi_s,\qquad
		J:=y_s\phi_s-y_{ss}\phi,
	\end{equation}
	and introduce the auxiliary function 
	\begin{equation}\label{eq:auxiliaryQ}
		Q:=J-TW,
	\end{equation}
	where $T$ is a locally Lipschitz function on
	$(s_-,s_+)$ to be chosen later. 
	\medbreak
	The following identities will be used
	throughout this section.
	
	\begin{lemma}\label{lem:comparison-identities}
		The functions $y$ and $\phi$ satisfy
		\begin{equation}\label{eq:pair}
			y_{ss}=(V-P)y,\qquad
			\phi_{ss}=(V-pP)\phi	\qquad s\in(s_-,s_+).
		\end{equation}
		Furthermore,
		\begin{equation}\label{eq:WJprime}
			W_s=(p-1)Py\phi,\qquad
			J_s=\big((p-1)k_0P-V_s\big)y\phi	\qquad s\in(s_-,s_+),
		\end{equation}where 
		\begin{equation}\label{eq:comparison-coefficients}
			V:=\frac{a_{ss}}{a}
			+\frac{1}{s_r^2}
			\left(1-\frac{\lambda}{r^2}\right),
			\qquad
			k_0:=\frac{(b_0)_s}{(p-1)b_0}.
			\qquad
			P:=b_0|y|^{p-1}, \quad\text{ with }	b_0:=\frac{a^{1-p}}{s_r^2},
		\end{equation}
		Here $a_{ss}$ denotes the second derivative
		of $a(r(s))$ with respect to $s$. 
	\end{lemma}
	
	\begin{proof}
		The derivations of \eqref{eq:pair} and
		\eqref{eq:WJprime} are given in
		Appendix~\ref{app:transform}.
	\end{proof}

	\vskip 0.12in
	Since the two derivatives in \eqref{eq:WJprime}
	contain the common factor $y\phi$,  we set
	\begin{equation}\label{eq:abstractA}
		Z:=\frac{y_s}{y},\qquad
		A:=-Z_s=Z^2-V+P, \qquad \text{whenever}~~y\ne0.
	\end{equation} 
	For the moment, we assume that
	\begin{equation}\label{assumePositiveA}
		A>0\qquad\text{whenever }y\ne0.
	\end{equation}
	This assumption  \eqref{assumePositiveA} will be verified in
	Subsections~\ref{sec:att} and~\ref{sec:rep}. 
	
	By a direct computation, we have 
	\begin{equation}\label{eq:JZW}
		J+ZW
		=\left(\frac{y_s^2}{y}-y_{ss}\right)\phi
		=Ay\phi.
	\end{equation}
	which implies that   
	\[
	Ay\phi=Q+(Z+T)W.
	\]
	Substituting this identity into
	\eqref{eq:WJprime} and using
	\[
	Q_s=J_s-TW_s-T_sW,
	\]
	we obtain the following first-order linear system
	\begin{equation}\label{eq:cooperative}
		\begin{pmatrix}
			W_s\\[2mm]
			Q_s
		\end{pmatrix}
		=
		\begin{pmatrix}
			B(Z+T) & B\\[2mm]
			\mathcal P(T) & B(k_0-T)-2\rho
		\end{pmatrix}
		\begin{pmatrix}
			W\\[2mm]
			Q
		\end{pmatrix},
	\end{equation}
	where 
	\begin{equation}\label{eq:abstractB}
		B:=\frac{(p-1)P}{A},\qquad
		\rho:=\frac{V_s}{2A},
	\end{equation}  
	and  
	\begin{equation}\label{eq:residual}
		\mathcal P(T)
		:=\big(B(k_0-T)-2\rho\big)(Z+T)-T_s.
	\end{equation}
	Our aim is to choose $T$ so that the positivity
	of $W$ and $Q$ near the left endpoint $s_-$
	is preserved throughout $(s_-,s_+)$.  Since $B>0$ whenever $y\ne0$, it suffices
	to require that  \[
	\mathcal P(T)\ge0
	\] almost
	everywhere on each nodal interval of $y$.  Indeed, under this condition, both off-diagonal
	entries of the coefficient matrix in
	\eqref{eq:cooperative} are nonnegative. 
	
	Although $Z$ is singular at the zeros of $y$,
	the coefficients of \eqref{eq:cooperative}
	remain locally bounded near each such zero.
	This leads to the following comparison principle.
	
	\begin{lemma}\label{lem:compare}
		Assume that \eqref{assumePositiveA} holds.
		Let $T$ be a locally Lipschitz function on
		$(s_-,s_+)$ such that $\mathcal P(T)\ge0$
		almost everywhere on each nodal interval of $y$.
		If $W$ and $Q$ are positive near $s_-$, then
		\begin{equation}\label{eq:comparison-positive}
			W(s)>0,\qquad Q(s)>0
			\qquad\text{for all }s\in(s_-,s_+).
		\end{equation}
		Moreover, if there exists $s_0\in(s_-,s_+)$
		such that $y$ has no zeros in $[s_0,s_+)$ and 
		\begin{equation}\label{eq:integrable}
			\int_{s_0}^{s_+}B|Z+T|\,\dd s<\infty,
		\end{equation}
		then
		\begin{equation}\label{eq:comparison-liminf}
			\liminf_{s\uparrow s_+}W(s)>0.
		\end{equation}
	\end{lemma} 
	\begin{proof} We first show that the coefficients of
		\eqref{eq:cooperative} are locally bounded
		near every zero of $y$. Let $s_*\in(s_-,s_+)$ be a zero of $y$.
		Since   all zeros of $y$
		are simple, we have $y_s(s_*)\ne0$, and therefore
		\[
		y(s)\sim y_s(s_*)(s-s_*),\qquad
		Z(s)\sim\frac1{s-s_*},
		\qquad\text{as }s\to s_*.
		\]
		Since $P=b_0|y|^{p-1}$ and
		$A=Z^2-V+P$, we have
		\[
		P=O(|s-s_*|^{p-1}),\qquad
		A\sim\frac1{(s-s_*)^2},\qquad\text{as }s\to s_*.
		\]
		It follows from \eqref{eq:abstractB} that
		\begin{equation}\label{eq:node-coefficients}
			B=O(|s-s_*|^{p+1}),\qquad
			\rho=O(|s-s_*|^2).
		\end{equation}
		In particular, since $T$ is locally bounded,
		\begin{equation}\label{eq:node-integrability}
			B|Z+T|=O(|s-s_*|^p),\qquad
			\rho Z=O(|s-s_*|).
		\end{equation}
		Since $T$ is locally Lipschitz and $k_0$
		is smooth,  it follows
		from \eqref{eq:residual} that all the coefficients of
		\eqref{eq:cooperative} belong to
		$L^\infty_{\mathrm{loc}}(s_-,s_+)$. Moreover, since $W,J\in C^1(s_-,s_+)$
		and $T$ is locally Lipschitz, both $W$ and
		$Q$ are locally absolutely continuous.
		Since the zeros of $y$ are isolated,
		\eqref{eq:cooperative} holds almost everywhere
		on $(s_-,s_+)$.
		\medbreak
		
		We now prove \eqref{eq:comparison-positive}.
		Since $W$ and $Q$ are positive near $s_-$,
		we may choose $s_1\in(s_-,s_+)$ such that
		\[
		W(s)>0,\qquad Q(s)>0
		\qquad\text{for }s_-<s\le s_1.
		\]
		Suppose, to the contrary, that either $W$
		or $Q$ vanishes  at some point
		in $(s_1,s_+)$.
		Let $s_2>s_1$ be the first such point.
		Then
		\[
		W(s)>0,\qquad Q(s)>0
		\qquad\text{for }s_1\le s<s_2,
		\]
		and
		\[
		W(s_2)Q(s_2)=0.
		\]
		Since $B\ge0$ and $\mathcal P(T)\ge0$
		almost everywhere, we deduce from
		\eqref{eq:cooperative} that
		\[
		\begin{aligned}
			W_s&\ge B(Z+T)W,\\
			Q_s&\ge\big(B(k_0-T)-2\rho\big)Q
		\end{aligned}
		\]
		almost everywhere on $(s_1,s_2)$.
		Integrating these inequalities, we obtain
		\[
		\begin{aligned}
			W(s_2)
			&\ge W(s_1)
			\exp\left(
			\int_{s_1}^{s_2}B(Z+T)\,\dd s
			\right)>0,\\
			Q(s_2)
			&\ge Q(s_1)
			\exp\left(
			\int_{s_1}^{s_2}
			\big(B(k_0-T)-2\rho\big)\,\dd s
			\right)>0,
		\end{aligned}
		\]
		where both integrals are finite by the
		local boundedness of the coefficients.
		This contradicts $W(s_2)Q(s_2)=0$ and
		proves \eqref{eq:comparison-positive}.
		
		\medbreak
		
		Finally, by \eqref{eq:cooperative} and
		\eqref{eq:comparison-positive}, we have
		\[
		W_s\ge-B|Z+T|W
		\qquad\text{a.e. on }(s_0,s_+).
		\]
		Integrating this inequality and using
		\eqref{eq:integrable}, we obtain
		\[
		\liminf_{s\uparrow s_+}W(s)
		\ge W(s_0)
		\exp\left(
		-\int_{s_0}^{s_+}B|Z+T|\,\dd s
		\right)>0.
		\]
		This proves \eqref{eq:comparison-liminf}.  
	\end{proof}
	
	\vskip 0.2in
	
	To apply Lemma~\ref{lem:compare}, we first
	need to verify \eqref{assumePositiveA}.
	For this purpose, we consider the energy
	function associated with the first equation
	in \eqref{eq:pair},
	\begin{equation}\label{eq:generalE}
		E:=\frac{y_s^2}{2}
		-\frac{V}{2}y^2+\frac{P}{p+1}y^2.
	\end{equation}
	Differentiating \eqref{eq:generalE} and using
	\eqref{eq:pair}, we obtain
	\begin{equation}\label{eq:generalE-derivative}
		E_s=\left(
		\frac{p-1}{p+1}k_0P-\frac{V_s}{2}
		\right)y^2.
	\end{equation}
	Moreover, by \eqref{eq:abstractA} and
	\eqref{eq:generalE}, we have
	\begin{equation}\label{eq:energy-A}
		A=\frac{2E}{y^2}+\frac{p-1}{p+1}P
		\qquad\text{whenever }y\ne0.
	\end{equation}
	Thus, if $E>0$, then
	\begin{equation}\label{eq:cA}
		A>\frac{p-1}{p+1}P>0
	\end{equation}
	on each nodal interval of $y$.
	Consequently, by \eqref{eq:abstractB}, we have
	\begin{equation}\label{eq:Bbound}
		A>0,\qquad 0<B<p+1.
	\end{equation}
	
	\begin{remark}
		{\rm The upper bound for $B$ in \eqref{eq:Bbound}
			will be important in the construction of $T$.
			In both Subsections~\ref{sec:att} and~\ref{sec:rep},
			the factor $4-B$ will arise in the expression
			for $\mathcal P(T)$.
			Since
			\[
			4-B>3-p,
			\]
			we have $4-B>0$ for $1<p\le3$.
			For $3<p<p_S$, this estimate alone does
			not determine the sign of $4-B$.
			The latter case occurs only when $n=3$.}
	\end{remark}

	By Lemma~\ref{lem:compare}, it remains to
	establish the positivity of $E$, construct
	a suitable function $T$ and verify the
	endpoint conditions.
	In the following two subsections, we carry out these steps separately for
	the attractive case $0<\lambda<\lambda_H$
	and the repulsive and free cases $\lambda\le0$.

	\subsection{The attractive case}\label{sec:att}
	Throughout this subsection, we assume that
	$0<\lambda<\lambda_H$.
	We use the Emden--Fowler transformation introduced in \eqref{eq:logchange}   and apply the same
	weight to the variation $\eta$. Thus
	\begin{equation}\label{ssoo}
		t=\log r,\qquad
		y(t)=r^hu(r),\qquad
		\phi(t)=r^h\eta(r).
	\end{equation}
	In this case, $(0,R)$ is mapped onto
	$(-\infty,t_R)$, where
	\[
	t_R:=
	\begin{cases}
		\log R, & R<\infty,\\
		+\infty, & R=\infty.
	\end{cases}
	\]  Taking $s=t$ and $a(r)=r^h$ in
	\eqref{eq:comparison-transform}, we see that
	\eqref{eq:invariance} holds.
	Moreover, by \eqref{eq:comparison-coefficients},
	we have
	\begin{equation}\label{eq:V}
		V=\nu^2+r^2,\qquad
		b_0=e^{(p-1)Kt}.
	\end{equation}
	Consequently,
	\begin{equation}\label{eq:atdata}
		P=e^{(p-1)Kt}|y|^{p-1}
		=r^2|u|^{p-1},\qquad
		k_0=K,\qquad
		\rho=\frac{r^2}{A}.
	\end{equation}
	We first establish the positivity of the energy
	function $E$ defined in \eqref{eq:generalE}.  
	\begin{lemma}\label{lem:aEnergy}
		We have $E(t)>0$ for all $t<t_R$.  
	\end{lemma}
	\begin{proof}  Consider the radial energy function
		\[
		H_0(r):=\frac{u_r^2}{2}
		+\frac{\lambda}{2r^2}u^2
		-\frac{u^2}{2}
		+\frac{|u|^{p+1}}{p+1}.
		\]
		Differentiating $H_0$ and using
		\eqref{eq:radial}, we obtain
		\[
		(H_0)_r
		=-\frac{n-1}{r}u_r^2
		-\frac{\lambda}{r^3}u^2<0.
		\]
		since $\lambda>0$ and $u$ and $u_r$
		cannot vanish simultaneously. 	 
		If $R<\infty$, then
		\[
		H_0(R)=\frac12u_r(R)^2>0.
		\]
		If $R=\infty$, then $u$ is a bound state
		and $H_0(r)\to0$ as $r\to\infty$ by
		Lemma~\ref{lem:infinity}.
		Thus, in either case,
		\begin{equation}\label{eq:positive-H0}
			H_0(r)>0
			\qquad\text{for all }0<r<R.
		\end{equation} 
		On the other hand, a direct computation
		using \eqref{eq:generalE} and
		\eqref{eq:generalE-derivative} implies
		\begin{equation}\label{eq:attenergy}
			\begin{aligned}
				E(t)
				&=r^nH_0(r)+hr^{n-1}uu_r,\\
				E_t(t)
				&=r^nu^2
				\left(
				\frac{(p-1)K}{p+1}|u|^{p-1}-1
				\right).
			\end{aligned}
		\end{equation}
		We observe that when $\lambda=0$, the quantity $2E(\log r)$
		coincides with the Pohozaev function defined in
		\cite[(2.18)]{Tang}.
		The proof of the positivity of $E$ follows the idea of
		\cite[Proposition~2.5(i)]{Tang}.
		The main point here is that, although $u$ is singular at
		the origin, $E(\log r)$ still tends to zero as $r\downarrow0$.
		Indeed, by \eqref{eq:local} and \eqref{eq:bound-state-decay},
		we have
		\begin{equation}\label{eq:attenergy-ends}
			\lim_{t\to-\infty}E(t)=0,
			\qquad
			\lim_{t\uparrow t_R}E(t)
			=
			\begin{cases}
				\dfrac{R^n}{2}u_r(R)^2,
				& R<\infty,\\[2mm]
				0, & R=\infty.
			\end{cases}
		\end{equation}
		It follows from \eqref{eq:positive-H0}
		and \eqref{eq:attenergy} that $E(t)>0$
		whenever $uu_r\ge0$.

		It remains to consider the intervals
		on which $uu_r<0$.
		Let $(r_1,r_2)$ be a connected component
		of
		\[
		\{r\in(0,R):u(r)u_r(r)<0\}.
		\]
		Since $|u|$ is strictly decreasing on
		$(r_1,r_2)$, the function
		\[
		\frac{(p-1)K}{p+1}|u|^{p-1}-1
		\]
		is also strictly decreasing  on
		$(r_1,r_2)$.
		Hence, by the second identity in
		\eqref{eq:attenergy}, $E_t$ can change
		sign at most once, and only from positive
		to negative.
		Thus $E$ has no interior minimum on
		this interval.  At every endpoint $r_i\in(0,R)$, we have
		$u(r_i)u_r(r_i)=0$ and hence
		$E(\log r_i)>0$.
		If $r_1=0$ or $r_2=R$, the corresponding
		limits of $E$ are nonnegative by
		\eqref{eq:attenergy-ends}.
		Consequently,
		\[
		E(t)>0
		\qquad\text{whenever }r_1<e^t<r_2.
		\]
		This completes the proof.
		
	\end{proof}
	By Lemma~\ref{lem:aEnergy} and
	\eqref{eq:cA}, we have
	\[
	A>0,\qquad 0<B<p+1
	\]
	on each nodal interval of $y$.
	In particular, since $Z_t=-A<0$,
	the function $Z$ is strictly decreasing
	on each such interval.
	Moreover,
	\[
	Z\to-\infty
	\]
	at the right endpoint of every nodal interval.
	This follows from the simplicity of the zeros
	of $y$ at finite endpoints and from
	\eqref{eq:tail} at infinity. \medbreak
	
	We next investigate the behavior of $B$ and $\rho$
	at the zeros of $y$.
	By \eqref{eq:abstractA}, we have
	\[
	A=-Z_t
	=\frac{y_t^2-yy_{tt}}{y^2}
	\qquad\text{whenever }y\ne0.
	\]
	Thus, by \eqref{eq:abstractB} and
	\eqref{eq:atdata},
	\begin{equation}\label{eq:att-extension}
		B=\frac{(p-1)e^{(p-1)Kt}|y|^{p+1}}
		{y_t^2-yy_{tt}},
		\qquad
		\rho=\frac{r^2y^2}{y_t^2-yy_{tt}}.
	\end{equation}
	Since every zero of $y$ is simple,
	both $B$ and $\rho$ extend to $C^1$
	functions on $(-\infty,t_R)$ and vanish
	at every zero of $y$.

	\vskip 0.2in
	We now turn to the choice of the auxiliary
	function $T$.
	By \eqref{eq:residual} and \eqref{eq:atdata},
	we have
	\[
	\mathcal P(T)
	=\big(B(K-T)-2\rho\big)(Z+T)-T_t.
	\]
	Since $Z$ may change sign, we first seek
	a choice of $T$ that eliminates the terms
	involving $Z$.
	
	\medbreak
	For this purpose, set
	\[
	D:=p+1-B.
	\]
	Using $P_t=(p-1)P(Z+K)$, we obtain
	\begin{equation}\label{eq:atdiff}
		\begin{aligned}
			\frac{A_t}{A}
			&=-2Z+B(Z+K)-2\rho,\\
			B_t
			&=B\big[D(Z+K)-2K+2\rho\big],\\
			\frac{\rho_t}{\rho}
			&=2+2Z-B(Z+K)+2\rho
		\end{aligned}
	\end{equation}
	on each nodal interval of $y$.  The last identity in \eqref{eq:atdiff}
	suggests the choice $T=K-\rho$.
	Indeed, a direct computation gives
	\begin{equation}\label{eq:basic-residual}
		\mathcal P(K-\rho)
		=2(1-K)\rho+(4-B)\rho^2.
	\end{equation}
	The first term on the right-hand side is
	negative when $K>1$, while the sign of
	the second term is not determined by
	\eqref{eq:Bbound} when $p>3$.
	We therefore distinguish the following
	two cases.
	
	\vskip 0.12in
	
	\medskip
	\noindent
	\emph{Case 1. $1<p\le3$.}
	\vskip 0.12in
	
	\begin{lemma}\label{lem:alow}
		Let $1<p\le3$ and set
		\[
		\gamma:=\frac{(K-1)_+}{p+1}.
		\]
		Then the function
		\begin{equation}\label{eq:alow}
			T:=K-\rho-\gamma D
		\end{equation}
		belongs to $C^1(-\infty,t_R)$ and satisfies
		$\mathcal P(T)>0$ on each nodal interval
		of $y$.
		Moreover, if $R<\infty$, then
		\begin{equation}\label{limitT}
			\lim_{t\uparrow t_R}T(t)=\min\{K,1\}.
		\end{equation}
		
	\end{lemma}
	
	\begin{proof}  By \eqref{eq:att-extension}, we have  $\rho,B\in C^1(-\infty,t_R)$.  Since  $D=p+1-B$, it follows  that  $T\in C^1(-\infty,t_R)$. 
		Moreover, if $R<\infty$, then $y(t_R)=0$
		and $y_t(t_R)\ne0$.
		Thus \eqref{eq:att-extension} gives
		\[
		B(t)\to0,\qquad \rho(t)\to0
		\qquad\text{as }t\uparrow t_R,
		\]
		and hence
		\[
		\lim_{t\uparrow t_R}T(t)
		=K-\gamma(p+1)=\min\{K,1\}.
		\]  
		
		It remains to prove that $\mathcal P(T)>0$.
		Since $1<p\le3$, we see from \eqref{eq:Bbound} that 
		\[
		4-B>3-p\ge0.
		\]
		If $K\le1$, then $\gamma=0$ and $T=K-\rho$.
		It follows from \eqref{eq:basic-residual} that
		\[
		\mathcal P(T)
		=2(1-K)\rho+(4-B)\rho^2>0.
		\] 
		Suppose now that $K>1$.    
		By \eqref{eq:atdiff} and
		\eqref{eq:residual}, we obtain  
		\begin{equation}\label{eq:alowres}
			\begin{aligned}
				\mathcal P(T)
				={}&2\big(1-K+(p+1)\gamma\big)\rho
				+(4-B)\rho^2\\
				&+\gamma B
				\big[2K-2(D+2)\rho-\gamma D^2\big].
			\end{aligned}
		\end{equation}
		The details of this computation are given
		in Appendix~\ref{app:att}.
		By the choice of $\gamma$, we have
		\[
		1-K+(p+1)\gamma=0.
		\]
		Then we infer from \eqref{eq:alowres} that  
		\[
		\mathcal P(T)
		\ge\gamma B
		\left[
		2K-\gamma
		\left(
		D^2+\frac{B(D+2)^2}{4-B}
		\right)
		\right].
		\]
		Using $D=p+1-B$, we have
		\begin{equation}\label{u123}
			D^2+\frac{B(D+2)^2}{4-B}
			=\frac{4\big((p+1)^2-pB\big)}{4-B}.
		\end{equation} 	Note that 
		\[
		(p-1)K=2-h(p-1)<2.
		\]
		Then we see from $K>1$ that  $p<3$.   
		Since the right-hand side of \eqref{u123} is strictly
		increasing in $B$ and $0<B<p+1<4$,
		it follows that
		\[
		D^2+\frac{B(D+2)^2}{4-B}
		\le\frac{4(p+1)}{3-p}.
		\]
		Consequently,
		\[
		\begin{aligned}
			\mathcal P(T)
			&\ge\gamma B
			\left(
			2K-\frac{4(K-1)}{3-p}
			\right) =\frac{2\gamma B}{3-p}
			\big(2-(p-1)K\big)\\
			&=\frac{2h(p-1)\gamma B}{3-p}>0.
		\end{aligned}
		\]     
		This completes the proof.
	\end{proof}
	
	\vskip 0.12in
	\medskip
	\noindent
	\emph{Case 2. $3<p<p_S$.} 
	\vskip 0.12in
	This situation is more delicate. In this case, necessarily $n=3$ and $3<p<5$.
	Thus \[
	K=\frac{2}{p-1}-\frac12\in\left(0,\frac12\right).
	\] 
	By \eqref{eq:basic-residual}, the choice
	$T=K-\rho$ still implies $\mathcal P(T)>0$
	for sufficiently small $\rho$.
	For larger values of $\rho$, we modify $T$
	as follows. Set
	\[
	\rho_1:=\frac{2}{p-1}=K+\frac12,
	\qquad
	\rho_2:=1+K.
	\]  On each nodal interval of $y$, set
	\begin{equation}\label{eq:ahigh}
		d_*:=
		\begin{cases}
			\rho_1, & Z\ge0,\\
			\rho_2, & Z<0,
		\end{cases}
		\qquad
		Y:=
		\begin{cases}
			0, & \rho\le d_*,\\[2mm]
			\dfrac{\rho-d_*}{Z+K}, & \rho>d_*,
		\end{cases}
	\end{equation}
	and define
	\begin{equation}\label{eq:ahigh-T}
		T:=K-\frac{\rho}{1+Y}.
	\end{equation}
	
	\begin{lemma}\label{lem:ahigh}
		Let $n=3$ and $3<p<5$.
		Then $1+Y>0$ on each nodal interval of $y$,
		and the function $T$ defined by
		\eqref{eq:ahigh-T} extends to a locally
		Lipschitz function on $(-\infty,t_R)$
		satisfying
		\[
		\mathcal P(T)>0
		\qquad\text{almost everywhere in }
		(-\infty,t_R).
		\]
	\end{lemma}
	
	\begin{proof}
		We first derive an estimate that will be
		used repeatedly below.
		Since
		\[
		A=Z^2-\nu^2-r^2+P,\qquad
		r^2=A\rho,\qquad
		P=\frac{AB}{p-1},
		\]we have 
		\begin{equation}\label{eq:amainbound}
			A(\rho-\rho_1)
			=Z^2-\nu^2-\frac{AD}{p-1}<Z^2,
		\end{equation}
		where we have used $\rho_1=2/(p-1)$ and
		$D=p+1-B>0$.
		In particular, since $A>0$,
		\begin{equation}\label{eq:rho-at-zero}
			\rho<\rho_1\qquad\text{whenever }Z=0.
		\end{equation}
		If $\rho<d_*$, then $Y=0$ and $T=K-\rho$.
		Since $B<p+1$ and $\rho<d_*\le \rho_2$,
		we deduce from \eqref{eq:basic-residual} that
		\[
		\begin{aligned}
			\frac{\mathcal P(T)}{\rho}
			&=2(1-K)+(4-B)\rho\\
			&>2(1-K)-(p-3)\rho_2 =\frac{5-p}{2}>0.
		\end{aligned}
		\]

		We next consider the case $\rho>d_*$. Note that, whenever  $Z+K\ne0$ and $1+Y\ne0$, we have
		\begin{equation}\label{eq:ahighres}
			\frac{(1+Y)^2}{\rho}\mathcal P(T)
			=2(1-K+d_*)
			\left(1-\frac{d_*}{Z+K}\right)
			-\frac{A(\rho-d_*)}{(Z+K)^2}.
		\end{equation}
		The derivation of \eqref{eq:ahighres}
		is given in Appendix~\ref{app:att}.

		We distinguish two cases according to
		the sign of $Z$.
		\vskip 0.12in 
		\medskip
		\noindent
		\emph{(i) $Z\ge0$.  } 	\vskip 0.12in  In this case, $d_*=\rho_1$ and $\rho>\rho_1$. 
		We claim that
		\begin{equation}\label{eq:Z-lower}
			Z>Z_0:=\frac{1+\rho_1}{2}=\frac{p+1}{2(p-1)}.
		\end{equation}
		Suppose, to the contrary, that there exists
		$t_0$ such that
		\[
		\rho(t_0)>\rho_1,\qquad 0\le Z(t_0)\le Z_0.
		\]
		By \eqref{eq:rho-at-zero}, we have $Z(t_0)>0$.
		Since $Z$ is strictly decreasing and tends to
		$-\infty$ at the right endpoint of the nodal
		interval, there exists $t_1>t_0$ such that
		$Z(t_1)=0$.
		By \eqref{eq:rho-at-zero}, $\rho(t_1)<\rho_1$.
		Let $t_*\in(t_0,t_1)$ be the first point
		at which $\rho(t_*)=\rho_1$.
		Then
		\[
		\rho_t(t_*)\le0,\qquad 0<Z(t_*)<Z_0.
		\]
		At $t=t_*$, however, \eqref{eq:atdiff}
		and $B<p+1$ give
		\[
		\begin{aligned}
			\frac{\rho_t}{\rho}
			&=2+2Z-B(Z+K)+2\rho_1\\
			&>2+2Z-(p+1)(Z+K)+2\rho_1\\
			&=(p-1)(Z_0-Z)>0,
		\end{aligned}
		\]
		a contradiction. This proves \eqref{eq:Z-lower}.
		
		Consequently,
		\[
		Z+K>Z_0+K=\frac32\rho_1>0,
		\]
		and hence $Y>0$.
		Since $1-K+\rho_1=3/2$, we have
		\[
		2(1-K+\rho_1)
		\left(1-\frac{\rho_1}{Z+K}\right)>1.
		\]
		On the other hand, by \eqref{eq:amainbound},
		\[
		\frac{A(\rho-\rho_1)}{(Z+K)^2}
		<\frac{Z^2}{(Z+K)^2}<1.
		\]
		It follows from \eqref{eq:ahighres} that
		$\mathcal P(T)>0$.
		\vskip 0.12in \medskip
		\noindent
		\emph{(ii) $Z<0$. } 	\vskip 0.12in 
		In this case, $d_*=\rho_2$ and  $\rho>\rho_2$.    Let $(t_-,t_+)$ be a nodal interval of $y$,
		with $t_+\le t_R$. 
		We first show that
		\begin{equation}\label{eq:att-endpoint}
			\lim_{t\uparrow t_+}(1-Z-\rho)
			=
			\begin{cases}
				+\infty, & t_+<\infty,\\[2mm]
				\dfrac32, & t_+=\infty.
			\end{cases}
		\end{equation}
		Indeed, 	if $t_+<\infty$, then $y(t_+)=0$ and  	$y_t(t_+)\ne0$. Hence, by Taylor's formula and  
		\eqref{eq:att-extension},  we have
		\[
		Z=\frac{y_t}{y}\sim\frac1{t-t_+}\to-\infty,
		\qquad
		\rho=\frac{r^2}{Z^2-\nu^2-r^2+P}\to0
		\qquad\text{as }t\uparrow t_+.
		\]   
		If $t_+=\infty$, then $R=\infty$ and $u$
		is a bound state by
		\eqref{eq:right-end-condition}. Let $f=r^{(n-1)/2}u$.
		Since $y=r^{-1/2}f$, we have
		\[
		Z=\frac{y_t}{y}
		=-\frac12+r\frac{f_r}{f}.
		\]
		Using \eqref{eq:tail} and the exponential
		decay of $P$, we obtain
		\begin{equation}\label{eq:attasym}
			\begin{aligned}
				Z&=-r-\frac12-\frac{\mu_1}{2r}
				+O(r^{-2}),\\
				A&=Z^2-\nu^2-r^2+P
				=r+O(r^{-1}),\\
				\rho&=\frac{r^2}{A}=r+O(r^{-1})
			\end{aligned}
		\end{equation}
		as $r\to\infty$, where $\mu_1=\nu^2-1/4$.    Thus
		\[
		1-Z-\rho=\frac32+O(r^{-1}),
		\]
		which proves \eqref{eq:att-endpoint}.
		
		\medbreak In particular, $\rho<1-Z$ near $t_+$.	 We now claim that
		\begin{equation}\label{eq:atupper}
			\rho<1-Z
			\qquad\text{whenever }Z<0.
		\end{equation}
		Recall that $Z$ is strictly decreasing on
		each nodal interval of $y$. 	  Suppose, to the contrary, that there exists
		$t_0\in(t_-,t_+)$ such that
		\[
		Z(t_0)<0,\qquad
		\rho(t_0)\ge1-Z(t_0).
		\]By \eqref{eq:att-endpoint}, there exists
		a last point $t_*\in[t_0,t_+)$ at which
		$\rho+Z=1$.  Since $Z$ is strictly decreasing, we have
		\[
		Z(t_*)<0,\qquad
		(\rho+Z)_t(t_*)\le0.
		\]
		At $t=t_*$, however, we see from \eqref{eq:atdiff} that 
		\[
		\begin{aligned}
			\frac{\rho_t}{\rho}
			&=2+2Z-B(Z+K)+2\rho\\
			&=4-B(Z+K)\\
			&>4-BK>1,
		\end{aligned}
		\]
		where we have used $0<B<p+1<6$ and
		$0<K<1/2$.  Moreover, since $\rho_1<1$, it follows from
		\eqref{eq:amainbound} that
		\[
		-Z_t=A
		<\frac{Z^2}{\rho-\rho_1}
		=\frac{Z^2}{1-Z-\rho_1}
		<-Z.
		\]
		Consequently,
		\[
		(\rho+Z-1)_t
		>\rho+Z=1>0,
		\]
		a contradiction. This proves \eqref{eq:atupper} 
		
		Since $\rho>\rho_2$, we obtain 
		\[
		1+K=\rho_2<\rho<1-Z.
		\]
		Thus $Z+K<0$, and hence
		\[
		1+Y
		=1+\frac{\rho-\rho_2}{Z+K}
		=\frac{1-Z-\rho}{-Z-K}>0.
		\]

		To prove that $\mathcal P(T)>0$,  we deduce  from     \eqref{eq:amainbound} and
		\eqref{eq:atupper} that 
		\[
		\begin{aligned}
			A(\rho-\rho_2)
			&=A(\rho-\rho_1)
			\frac{\rho-\rho_2}{\rho-\rho_1}\\
			&<Z^2\frac{\rho-\rho_2}{\rho-\rho_1}\\
			&<Z^2\frac{1-Z-\rho_2}{1-Z-\rho_1}\\
			&=Z^2\frac{-Z-K}{1-Z-\rho_1}\\
			&<(-Z)(-Z-K),
		\end{aligned}
		\]
		where the last inequality follows from $\rho_1<1$.
		Since $d_*=\rho_2=1+K$, we obtain from
		\eqref{eq:ahighres} that
		\[
		\begin{aligned}
			\frac{(1+Y)^2}{\rho}\mathcal P(T)
			&=\frac{4(1-Z)}{-Z-K}
			-\frac{A(\rho-\rho_2)}{(Z+K)^2}\\
			&>\frac{4(1-Z)+Z}{-Z-K}\\
			&=\frac{4-3Z}{-Z-K}>0.
		\end{aligned}
		\]
		Thus $\mathcal P(T)>0$.
		
		\medskip
		
		It remains to verify the local Lipschitz
		continuity of $T$.
		By \eqref{eq:rho-at-zero} and
		\eqref{eq:atupper}, we have
		\[
		\rho<\rho_1\quad\text{if }Z=0,
		\qquad
		\rho<\rho_2\quad\text{if }Z+K=0.
		\] Moreover, by \eqref{eq:att-extension},
		$\rho$ extends to a $C^1$ function that
		vanishes at every zero of $y$.
		Thus, by continuity, $Y=0$ in a neighborhood
		of every point where $Z=0$, $Z=-K$ or $y=0$.   At all other points, $d_*$ is locally
		constant and $Z+K$ is locally bounded
		away from zero.
		Since $Z$ and $\rho$ are of class $C^1$
		on each nodal interval of $y$ and the
		positive part function is Lipschitz
		continuous,
		\[
		Y=\frac{(\rho-d_*)_+}{Z+K}
		\]
		is locally Lipschitz.
		Since $1+Y>0$, the same holds for
		$T=K-\rho/(1+Y)$ on $(-\infty,t_R)$.
		
		A locally Lipschitz function has derivative zero almost
		everywhere on each of its level sets
		\cite[p.~314, item~4]{Brezis}. Thus $Y_t=0$ almost everywhere
		on $\{Y=0\}$, and we have 
		\[
		T=K-\rho,\qquad T_t=-\rho_t
		\]
		almost everywhere on $\{\rho=d_*\}$.
		Thus the same argument as in the case
		$\rho<d_*$ implies  $\mathcal P(T)>0$ almost
		everywhere on $\{\rho=d_*\}$.
		This completes the proof. 
	\end{proof}

	\vskip 0.2in
	
	We are now ready to prove
	Proposition~\ref{prop:wronskian} (i)--(ii)
	in the attractive case.
	\begin{proof}[\bf Proof of Proposition~\ref{prop:wronskian}  (i)--(ii)
		for $0<\lambda<\lambda_H$]
		By Lemma~\ref{lem:aEnergy}, we have
		$A>0$ whenever $y\ne0$.
		Moreover, by Lemmas~\ref{lem:alow}
		and~\ref{lem:ahigh}, the function $T$
		is locally Lipschitz on $(-\infty,t_R)$
		and satisfies $\mathcal P(T)>0$
		almost everywhere.
		To apply Lemma~\ref{lem:compare}, it remains
		to verify the positivity of $W$ and $Q$
		near $-\infty$ and the integrability
		condition \eqref{eq:integrable} at $t_R$.
		
		\medskip
		\noindent 
		\emph{Step 1. Behavior of $W$ and $Q$
			as $t\to-\infty$.} By \eqref{eq:local} and \eqref{eq:local-alpha},
		we see from  \eqref{eq:abstractA}, \eqref{ssoo} and \eqref{eq:atdata} that 
		\begin{equation}\label{eq:att-origin}
			y\sim\alpha r^\nu,\qquad
			\phi\sim r^\nu,\qquad
			Z\to\nu,\qquad
			P\sim\alpha^{p-1}r^b, \qquad \text{as }~~t\to-\infty,
		\end{equation}
		where
		\[
		b=2-(p-1)\sigma=(p-1)(K+\nu).
		\]
		Since $0<\lambda<\lambda_H$, we have 
		$\sigma>0$ and hence $0<b<2$. By the first identity in \eqref{eq:atdiff},
		we obtain
		\begin{equation}\label{ui1}
			\begin{aligned}
				(Ay^2)_t
				&=(A_t+2AZ)y^2\\
				&=\big((p-1)P(Z+K)-2r^2\big)y^2.
			\end{aligned}
		\end{equation} 
		Since $(p-1)(K+\nu)=b$ and $b<2$,
		it follows from \eqref{eq:att-origin} that
		\begin{equation}\label{ui2}
			(Ay^2)_t
			\sim b\alpha^{p+1}r^{2\nu+b}
			\qquad\text{as }t\to-\infty.
		\end{equation} 
		Moreover, since $Z\to\nu$ and $P\to0$, we see from \eqref{eq:abstractA}, \eqref{eq:V} and \eqref{eq:atdata} that
		\[
		A=Z^2-\nu^2-r^2+P\to0
		\qquad\text{as }t\to-\infty.
		\]
		Integrating from $-\infty$ to $t$, we obtain
		\begin{equation}\label{ui3}
			Ay^2\sim
			\frac{b\alpha^{p+1}}{2\nu+b}
			r^{2\nu+b}.
		\end{equation}
		Consequently,
		\begin{equation}\label{eq:att-A-origin}
			A\sim\frac{b}{2\nu+b}P,\qquad
			\rho=O(r^{2-b}).
		\end{equation}
		In particular, $\rho\to0$ and
		\[
		B=(p-1)\frac{P}{A} \to\frac{(p-1)(2\nu+b)}{b},
		\qquad
		D=p+1-B\to\frac{2K}{K+\nu}>0, \qquad\text{as }t\to-\infty.
		\]     
		
		\medbreak
		
		We next show that $W$ and $Q$ are positive
		for all sufficiently negative $t$.
		By \eqref{eq:local}, \eqref{eq:local-alpha}
		and \eqref{eq:pair}, we have
		\[
		y,y_t,y_{tt},\phi,\phi_t=O(r^\nu)
		\qquad\text{as }t\to-\infty.
		\]
		Thus, by \eqref{eq:WJ},
		\begin{equation}\label{eq:att-WJ-origin}
			\lim_{t\to-\infty}W(t)
			=\lim_{t\to-\infty}J(t)=0.
		\end{equation}
		On the other hand, by \eqref{eq:WJprime}
		and \eqref{eq:att-origin},
		\[
		W_t=(p-1)Py\phi
		\sim(p-1)\alpha^pr^{2\nu+b}.
		\]
		Integrating from $-\infty$ to $t$ gives
		\begin{equation}\label{eq:att-W-origin}
			W(t)\sim
			\frac{(p-1)\alpha^p}{2\nu+b}
			r^{2\nu+b}
			\qquad\text{as }t\to-\infty.
		\end{equation}
		In particular, $W(t)>0$ for all sufficiently
		negative $t$.
		
		\medbreak
		
		To prove the positivity of $Q$, we distinguish
		between $K>1$ and $K\le1$.

		If $K>1$, then $p<3$ and $\gamma>0$
		in \eqref{eq:alow}.
		By \eqref{eq:V}  and \eqref{eq:atdata}, we have $k_0=K$ and $V_t=2r^2$, then it follows
		from \eqref{eq:WJprime} that
		\[
		(J-KW)_t=-2r^2y\phi.
		\]
		Using \eqref{eq:att-WJ-origin} and
		\eqref{eq:att-origin}, we obtain
		\[
		\begin{aligned}
			J-KW
			&=-2\int_{-\infty}^t
			e^{2s}y(s)\phi(s)\,\dd s =O(r^{2\nu+2})=o(W),
		\end{aligned}
		\]
		where the last equality follows from
		\eqref{eq:att-W-origin} and $b<2$.
		Therefore, by \eqref{eq:alow},   \[
		\frac{Q}{W}
		=\frac{J-KW}{W}+\rho+\gamma D
		\longrightarrow
		\frac{2\gamma K}{K+\nu}>0
		\qquad\text{as }t\to-\infty.
		\]
		Thus $Q(t)>0$ for all sufficiently
		negative $t$.  
		
		\medbreak
		
		If $K\le1$, we have $T=K-\rho$ for all
		sufficiently negative $t$.
		Indeed, this follows from \eqref{eq:alow}
		when $1<p\le3$, and from \eqref{eq:ahigh},
		\eqref{eq:ahigh-T} and $\rho\to0$ when $p>3$. Since $k_0=K$, the second equation in
		\eqref{eq:cooperative} reduces to
		\begin{equation}\label{i12}
			Q_t=\mathcal P(T)W+(B-2)\rho Q.
		\end{equation}By \eqref{eq:Bbound} and \eqref{eq:att-A-origin},
		\[
		(B-2)\rho=O(e^{(2-b)t})
		\qquad\text{as }t\to-\infty.
		\]
		Since $b<2$, the coefficient $(B-2)\rho$
		is integrable near $-\infty$.
		Moreover, since $\mathcal P(T)>0$ and $W>0$
		for all sufficiently negative $t$, we have
		\[
		\begin{aligned}
			&\frac{\dd}{\dd t}
			\left[
			Q(t)\exp\left(
			-\int_{-\infty}^t(B(s)-2)\rho(s)\,\dd s
			\right)
			\right]\\
			&\quad=\mathcal P(T)W
			\exp\left(
			-\int_{-\infty}^t(B(s)-2)\rho(s)\,\dd s
			\right)>0.
		\end{aligned}
		\]
		Since $Q(t)\to0$ as $t\to-\infty$, we conclude
		that $Q(t)>0$ for all sufficiently negative $t$.

		\medbreak
		We have thus established the positivity
		of both $W$ and $Q$ near $-\infty$.
		\vskip 0.12in
		\medskip
		\noindent
		\emph{Step 2. Verification of
			\eqref{eq:integrable} at $t_R$.}  
		\medbreak

		We consider separately the cases $R<\infty$
		and $R=\infty$.
		\medbreak
		
		If $R<\infty$, then $y(t_R)=0$ and
		$y_t(t_R)\ne0$.
		By \eqref{eq:att-extension}, we have
		\[
		B\to0,\qquad \rho\to0,\qquad D\to p+1
		\qquad\text{as }t\uparrow t_R.
		\]
		For $1<p\le3$ we use \eqref{limitT}.
		For $p>3$, we have $K<1$ and $Y=0$ near $t_R$ by \eqref{eq:ahigh},
		so $T=K-\rho$ there. In either case,
		\[
		\lim_{t\uparrow t_R}T(t)=\min\{K,1\}.
		\]
		In particular, $T$ is bounded near $t_R$.
		Since $t_R$ is a simple zero of $y$,
		the same estimates as in
		\eqref{eq:node-coefficients} give
		\[
		Z\sim\frac1{t-t_R},\qquad
		B=O\big((t_R-t)^{p+1}\big)
		\qquad\text{as }t\uparrow t_R.
		\]
		Consequently,
		\[
		B|Z+T|=O\big((t_R-t)^p\big),
		\]
		which proves \eqref{eq:integrable}.

		\medbreak
		If $R=\infty$, then $u$ is a bound state.
		By Lemma~\ref{lem:infinity}, $y$ has no
		zeros for all sufficiently large $t$.
		The estimates in \eqref{eq:attasym} hold
		for all $1<p<p_S$, since their derivation
		uses only \eqref{eq:tail} and the exponential
		decay of $P$.
		In particular,
		\begin{equation}\label{eq:att-infinity}
			Z=-r-\frac12+O(r^{-1}),\qquad
			A=r+O(r^{-1}),\qquad
			\rho=r+O(r^{-1}) \qquad\text{as }r\to\infty.
		\end{equation}
		We claim that for all $1<p < p_S$, there holds 
		\begin{equation}\label{ty1}
			|Z+T|=O(r^2).
		\end{equation}
		Indeed,  if $1<p\le3$, then $D$ is bounded by
		\eqref{eq:Bbound}. Then  from
		\eqref{eq:alow}, we have  
		\[
		T=K-\rho-\gamma D=O(r).
		\]
		If $3<p<p_S$, then by \eqref{eq:att-infinity},  $Z<0$ and $\rho>\rho_2$
		for all sufficiently large $r$.
		By \eqref{eq:ahigh} and
		\eqref{eq:att-infinity}, we have
		\[
		1+Y=\frac{1-Z-\rho}{-Z-K}
		\sim\frac{3}{2r}.
		\]
		It follows from \eqref{eq:ahigh-T} that
		\[
		T=K-\frac{\rho}{1+Y}=O(r^2).
		\]
		Thus,  \eqref{ty1} holds.

		On the other hand, by
		\eqref{eq:bound-state-decay} and
		\eqref{eq:att-infinity},
		\[
		B=\frac{(p-1)r^2|u|^{p-1}}{A}
		=O(e^{-cr})
		\]
		for some $c>0$.
		Since $\dd t=\dd r/r$, we obtain
		\[
		\int_{t_0}^\infty B|Z+T|\,\dd t
		\le C\int_{e^{t_0}}^\infty
		re^{-cr}\,\dd r<\infty
		\]
		for all sufficiently large $t_0$.
		This proves \eqref{eq:integrable}. 
		
		\medskip
		
		All the assumptions of Lemma~\ref{lem:compare}
		are now satisfied. 
		Consequently,
		\[
		W(t)>0\qquad\text{for all }-\infty<t<t_R,
		\qquad
		\liminf_{t\uparrow t_R}W(t)>0.
		\]
		Recalling that $t=\log r$ and
		$W(t)=\mathcal W(r)$, we obtain
		\eqref{eq:W-right-end}.
		This completes the proof of
		Proposition~\ref{prop:wronskian} (i)-(ii)
		for $0<\lambda<\lambda_H$. \end{proof}
	
	\subsection{The repulsive and free cases}
	\label{sec:rep}
	Throughout this subsection, we assume that
	$\lambda\le0$.
	\medbreak
	
	In the attractive case $0<\lambda<\lambda_H$,
	the positivity of $E$ 
	was established in Lemma~\ref{lem:aEnergy} by using the monotonicity
	of the radial energy $H_0$.
	For $\lambda<0$, however, the derivative
	\[
	(H_0)_r
	=-\frac{n-1}{r}u_r^2-\frac{\lambda}{r^3}u^2
	\]
	no longer has a definite sign. 
	\medbreak
	
	A further difficulty arises near the origin. Under the logarithmic change of variables
	\eqref{ssoo}, it follows from \eqref{eq:att-origin}
	that     
	\[
	y\sim\alpha r^\nu,\qquad
	Z\to\nu,\qquad
	P\sim\alpha^{p-1}r^b
	\qquad\text{as }r\downarrow0,
	\]
	where $b=2-(p-1)\sigma$. Since $\sigma$ has the same sign as $\lambda$,
	we have $b<2$ for $\lambda>0$ and $b>2$
	for $\lambda<0$.
	Thus, by \eqref{ui1} and
	\eqref{eq:att-origin},
	\[
	\begin{aligned}
		(Ay^2)_t
		&=\big((p-1)P(Z+K)-2r^2\big)y^2 \sim
		\begin{cases}
			b\alpha^{p+1}r^{2\nu+b},
			&0<\lambda<\lambda_H,\\[2mm]
			-2\alpha^2r^{2\nu+2},
			&\lambda<0,
		\end{cases} \qquad\text{as }r\downarrow0.
	\end{aligned}
	\]
	Integrating from $-\infty$ to $t$ as in
	the derivation of \eqref{ui3}, we obtain
	\begin{equation}\label{eq:A-sign}
		A\sim
		\begin{cases}
			\dfrac{b\alpha^{p-1}}{2\nu+b}r^b,
			&0<\lambda<\lambda_H,\\[3mm]
			-\dfrac{r^2}{\nu+1},
			&\lambda<0,
		\end{cases}
		\qquad\text{as }r\downarrow0.
	\end{equation}
	In particular, the positivity condition
	\eqref{assumePositiveA} fails near the origin
	in the repulsive case. 
	In the free case $\lambda=0$, we have $b=2$,
	so that $P$ and $r^2$ are of the same order
	near the origin.
	Thus the estimate $r^2=o(P)$ used in the
	derivation of \eqref{eq:att-A-origin}
	no longer holds.
	\vskip 0.12in
	
	We use a generalized Liouville transformation
	(cf.~\cite[pp.~39--40]{StepinShafarevich2022}) for
	both the repulsive and the free cases.
	Following Kwong and Li \cite[Section~3]{KwongLi1992},
	we take $a(r)=r^{\hat b}$ in \eqref{eq:comparison-transform}.
	We choose $\xi$ so that \eqref{eq:invariance} holds. Thus
	\begin{equation}\label{eq:rep-transform}
		\xi=\frac{r^{\hat\beta}}{\hat\beta},
		\qquad
		z(\xi)=r^{\hat b}u(r),
		\qquad
		\psi(\xi)=r^{\hat b}\eta(r).
	\end{equation} 
	where
	\begin{equation}\label{eq:liouville}
		\hat b:=\frac{2(n-1)}{p+3},
		\qquad
		\hat\beta:=\frac{n+2-(n-2)p}{p+3}\in(0,1).
	\end{equation} Since
	\[
	2\hat b=n-2+\hat\beta,\qquad
	(p-1)\hat b=2(1-\hat\beta),
	\]we have
	\[
	\frac{a(r)^2}{\xi_r}=r^{n-1},
	\qquad
	\frac{a(r)^{1-p}}{\xi_r^2}=1.
	\]
	Hence \eqref{eq:invariance} holds, and by
	\eqref{eq:comparison-coefficients},
	\[
	b_0\equiv1,\qquad k_0\equiv0.
	\]
	Under \eqref{eq:rep-transform}, the interval
	$(0,R)$ is mapped onto $(0,\xi_R)$, where
	\[
	\xi_R:=
	\begin{cases}
		\dfrac{R^{\hat\beta}}{\hat\beta},
		& R<\infty,\\[3mm]
		+\infty,& R=\infty.
	\end{cases}
	\]
	In what follows, we use the notation of
	Subsection~\ref{sec:general-comparison}
	with $(s,y,\phi)=(\xi,z,\psi)$. In particular,
	\begin{equation}\label{eq:repdata}
		Z=\frac{z_\xi}{z},\qquad
		A=Z^2-V+P,\qquad
		B=\frac{(p-1)P}{A},\qquad
		\rho=\frac{V_\xi}{2A}.
	\end{equation}  
	and
	\begin{equation}\label{eq:rep-WJ}
		W=z_\xi\psi-z\psi_\xi,\qquad
		J=z_\xi\psi_\xi-z_{\xi\xi}\psi.
	\end{equation} 
	By \eqref{eq:comparison-coefficients}, the system \eqref{eq:pair} takes the form
	\begin{equation}\label{eq:repode}
		\begin{aligned}
			z_{\xi\xi}&=(V-P)z, \qquad 
			\psi_{\xi\xi} =(V-pP)\psi,
		\end{aligned}
		\qquad \xi>0,
	\end{equation}
	where 
	\begin{equation}\label{eq:rep-potential}
		V=\frac{\hat a}{\xi^2}
		+(\hat\beta\xi)^{2c},
		\qquad
		P=|z|^{p-1}, 
	\end{equation}
	and 
	\begin{equation}\label{eq:rep-parameters}
		\hat a:=\frac{\nu^2}{\hat\beta^2}-\frac14,
		\qquad
		c:=\frac1{\hat\beta}-1
		=\frac{(n-1)(p-1)}{n+2-(n-2)p}.
	\end{equation}
	Since $\lambda\le0$, we have $\nu\ge h\ge1/2$,
	and hence
	\begin{equation}\label{eq:rep-a}
		\hat a\ge\frac{c(c+2)}4>0.
	\end{equation}
	By \eqref{eq:generalE} and \eqref{eq:rep-potential},
	the energy function $E$ takes the form
	\begin{equation}\label{eq:rep-energy}
		E=\frac{z_\xi^2}{2}
		-\frac V2z^2
		+\frac{|z|^{p+1}}{p+1}.
	\end{equation}
	Since $k_0=0$, the energy identity
	\eqref{eq:generalE-derivative} reduces to
	\begin{equation}\label{eq:rep-energy-derivative}
		E_\xi=-\frac12V_\xi z^2.
	\end{equation}
	Thus the monotonicity of $E$ is determined
	by the sign of $V_\xi$.

	\begin{lemma}\label{lem:rEnergy}
		We have $E(\xi)>0$ for all
		$0<\xi<\xi_R$.
	\end{lemma}
	
	\begin{proof} 
		
		We first show that	\begin{equation}\label{eq:rep-energy-ends}
			\lim_{\xi\downarrow0}E(\xi)=0,\qquad
			\lim_{\xi\uparrow\xi_R}E(\xi)=
			\begin{cases}
				\dfrac12 z_\xi(\xi_R)^2>0,&R<\infty,\\[2mm]
				0,&R=\infty.
			\end{cases}
		\end{equation}
		Set
		\begin{equation}\label{eq:rep-kappa}
			\kappa:=\frac{\hat b-\sigma}{\hat\beta}
			=\frac12+\frac{\nu}{\hat\beta}.
		\end{equation}
		Since $\nu\ge1/2$ and $0<\hat\beta<1$,
		we have $\kappa>1$.  Moreover, since
		\[
		z=r^{\hat b-\sigma}v
		=(\hat\beta\xi)^\kappa v,
		\]
		it follows from \eqref{eq:local} that
		\begin{equation}\label{eq:rep-origin}
			z\sim\alpha\hat\beta^\kappa\xi^\kappa,
			\qquad
			z_\xi\sim\alpha\kappa\hat\beta^\kappa
			\xi^{\kappa-1}
			\qquad\text{as }\xi\downarrow0.
		\end{equation}
		Since $V=O(\xi^{-2})$ as $\xi\downarrow0$,
		we deduce from \eqref{eq:rep-energy} that
		\[
		E(\xi)=O(\xi^{2\kappa-2})\to0
		\qquad\text{as }\xi\downarrow0.
		\]
		We next consider the right endpoint.  If $R<\infty$, then $z(\xi_R)=0$ and
		$z_\xi(\xi_R)\ne0$.
		Hence
		\[
		E(\xi_R)=\frac12z_\xi(\xi_R)^2>0.
		\]
		If $R=\infty$, then $u$ is a bound state
		by \eqref{eq:right-end-condition}.
		The exponential decay of $u$ and $u_r$
		in \eqref{eq:bound-state-decay} implies that
		$E(\xi)\to0$ as $\xi\to\infty$.
		Thus, in either case,  \eqref{eq:rep-energy-ends} holds.

		On the other hand, by \eqref{eq:rep-potential},
		we have   
		\[
		V_\xi
		=\frac{2}{\xi^3}
		\left(c\hat\beta^{2c}\xi^{2c+2}-\hat a\right).
		\]
		Since $\hat a>0$ and $c>0$, there exists
		a unique $\xi_*>0$ such that
		\[
		V_\xi<0\quad\text{in }(0,\xi_*),
		\qquad
		V_\xi>0\quad\text{in }(\xi_*,\infty).
		\]
		Since the zeros of $z$ are isolated,  it follows from \eqref{eq:rep-energy-derivative}
		that $E$ is strictly increasing on
		$(0,\min\{\xi_*,\xi_R\})$ and, if
		$\xi_*<\xi_R$, strictly decreasing on
		$(\xi_*,\xi_R)$.    
		Together with \eqref{eq:rep-energy-ends},
		this proves that $E(\xi)>0$ for all
		$0<\xi<\xi_R$. 
	\end{proof}
	\vskip 0.2in
	By Lemma~\ref{lem:rEnergy} and \eqref{eq:energy-A},
	we have
	\[
	A>0,\qquad 0<B<p+1
	\]
	on each nodal interval of $z$.   In particular, since $Z_\xi=-A<0$, $Z$ is strictly decreasing on
	each nodal interval of $z$.   Since
	\[
	A=\frac{z_\xi^2-zz_{\xi\xi}}{z^2},
	\]
	we see from \eqref{eq:repdata} that 
	\begin{equation}\label{eq:rep-extension}
		B=\frac{(p-1)|z|^{p+1}}
		{z_\xi^2-zz_{\xi\xi}},
		\qquad
		\rho=\frac{V_\xi z^2}
		{2(z_\xi^2-zz_{\xi\xi})}.
	\end{equation}
	Since every zero of $z$ is simple, both
	$B$ and $\rho$ extend to $C^1$ functions
	on $(0,\xi_R)$ and vanish at every zero
	of $z$.  
	
	As in the attractive case, set $$D:=p+1-B.$$
	Using $P_\xi=(p-1)PZ$ and differentiating
	\eqref{eq:repdata}, we obtain
	\begin{equation}\label{eq:repdiff}
		\begin{aligned}
			\frac{A_\xi}{A}
			&=(B-2)Z-2\rho,  \qquad 
			B_\xi
			=B(DZ+2\rho),\\
			\rho_\xi
			&=\frac{V_{\xi\xi}}{2A}
			+(2-B)\rho Z+2\rho^2.
		\end{aligned}
	\end{equation}  
	These identities hold on each nodal interval
	of $z$.  
	\medbreak
	We next establish several estimates for $Z$,
	$A$ and $\rho$ that will be used in the
	construction of $T$.  For convenience, set
	\begin{equation}\label{eq:repvariables}
		\hat Z:=\xi Z,\qquad
		\hat A:=\xi^2A,\qquad
		\hat\rho:=\xi\rho,
	\end{equation}
	and
	\begin{equation}\label{eq:rep-thresholds}
		d_-:=-\frac{2}{p-1},\qquad
		d_+:=\frac{2c}{p-1}.
	\end{equation}
	Since
	\[
	\xi^2(\hat\beta\xi)^{2c}
	=\frac{r^2}{\hat\beta^2},
	\]
	it follows from \eqref{eq:rep-potential}
	and \eqref{eq:repdata} that
	\begin{equation}\label{eq:rep-identities}
		\hat A
		=\hat Z^2-\hat a
		-\frac{r^2}{\hat\beta^2}+\xi^2P,
		\qquad
		\hat A\hat\rho
		=\frac{cr^2}{\hat\beta^2}-\hat a.
	\end{equation}
	
	\begin{lemma}\label{lem:rep-estimates}
		The following assertions hold.
		\begin{enumerate}
			\item[(i)]
			On each nodal interval of $z$, we have
			\begin{equation}\label{eq:rep-bounds}
				\hat A(d_--\hat\rho)<\hat Z^2,
				\qquad
				\hat A(\hat\rho-d_+)<c\hat Z^2.
			\end{equation}
			In particular,
			\begin{equation}\label{eq:rep-Z-zero}
				d_-<\hat\rho<d_+
				\qquad\text{whenever }\hat Z=0.
			\end{equation}
			
			\item[(ii)]
			As $\xi\downarrow0$, we have
			\begin{equation}\label{eq:rep-left}
				\hat Z\to\kappa,\qquad
				\hat A\to\kappa,\qquad
				\hat\rho\to1-\kappa,
			\end{equation}
			where $\kappa$ is defined in
			\eqref{eq:rep-kappa}.
			Moreover, at every finite positive zero
			$\xi_0\le\xi_R$ of $z$, we have
			\begin{equation}\label{eq:rep-node}
				\hat Z\sim\frac{\xi_0}{\xi-\xi_0},
				\qquad
				\hat A\to\infty,\qquad
				\hat\rho\to0
			\end{equation}
			as $\xi\to\xi_0$ within $(0,\xi_R)$.
			
			\item[(iii)]
			If $R=\infty$, then, as $r\to\infty$,
			\begin{equation}\label{eq:repasym}
				\begin{aligned}
					\hat Z
					&=-\frac{r}{\hat\beta}-\frac c2
					-\frac{\mu_1}{2\hat\beta r}
					+O(r^{-2}),\\
					\hat A
					&=\frac{cr}{\hat\beta}-\frac c2
					+O(r^{-1}),\\
					\hat\rho
					&=\frac{r}{\hat\beta}+\frac12
					+O(r^{-1}),
				\end{aligned}
			\end{equation}
			where $\mu_1=\nu^2-1/4$.
			In particular,
			\begin{equation}\label{eq:rep-sum-limit}
				\lim_{\xi\to\infty}(\hat Z+\hat\rho)
				=\frac{1-c}{2}.
			\end{equation}
		\end{enumerate}
	\end{lemma}
	\begin{proof}
		(i) Since $\xi^2P=B\hat A/(p-1)$,
		it follows from \eqref{eq:rep-identities}
		that
		\[
		\begin{aligned}
			\hat a+\frac{r^2}{\hat\beta^2}
			&=\hat Z^2-\hat A+\frac{B\hat A}{p-1} =\hat Z^2+\frac{2\hat A}{p-1}
			-\frac{D\hat A}{p-1}\\
			&<\hat Z^2+\frac{2\hat A}{p-1}.
		\end{aligned}
		\]
		On the other hand, by the second identity
		in \eqref{eq:rep-identities}, we have
		\[
		-\hat A\hat\rho
		<\hat a+\frac{r^2}{\hat\beta^2},
		\qquad
		\hat A\hat\rho
		<c\left(\hat a+\frac{r^2}{\hat\beta^2}\right).
		\]
		Combining these inequalities and recalling
		\eqref{eq:rep-thresholds}, we obtain
		\eqref{eq:rep-bounds}.
		Since $\hat A>0$, \eqref{eq:rep-Z-zero}
		follows immediately.
		
		\medskip
		\noindent
		(ii) By \eqref{eq:rep-origin}, we have
		\[
		\hat Z=\frac{\xi z_\xi}{z}\to\kappa
		\qquad\text{as }\xi\downarrow0.
		\]
		Since $\hat a=\kappa(\kappa-1)$ and
		$\xi^2P\to0$, we deduce from
		\eqref{eq:rep-identities} that
		\[
		\hat A\to\kappa^2-\hat a=\kappa,
		\qquad
		\hat\rho\to-\frac{\hat a}{\kappa}
		=1-\kappa.
		\]
		This proves \eqref{eq:rep-left}.
		
		Let $\xi_0\le\xi_R$ be a finite positive
		zero of $z$.
		Since $z_\xi(\xi_0)\ne0$,  by using Taylor's formula, we have  
		\[
		\hat Z=\frac{\xi z_\xi}{z}
		\sim\frac{\xi_0}{\xi-\xi_0}
		\qquad\text{as }\xi\to\xi_0.
		\]
		The remaining estimates in
		\eqref{eq:rep-node} follow from
		\eqref{eq:rep-identities}.
		
		\medskip
		\noindent
		(iii) Suppose that $R=\infty$.
		Then $u$ is a bound state by
		\eqref{eq:right-end-condition}.
		Let $f=r^{(n-1)/2}u$.
		Since $z=r^{-(1-\hat\beta)/2}f$, we have
		\[
		\hat Z=\frac{\xi z_\xi}{z}
		=\frac{r}{\hat\beta}\frac{f_r}{f}
		-\frac c2.
		\]
		Thus, by \eqref{eq:tail},
		\[
		\hat Z
		=-\frac{r}{\hat\beta}-\frac c2
		-\frac{\mu_1}{2\hat\beta r}
		+O(r^{-2}).
		\]
		Substituting this expansion into
		\eqref{eq:rep-identities} and using
		the exponential decay of $P$, we obtain
		\[
		\begin{aligned}
			\hat A
			&=\frac{cr}{\hat\beta}
			+\frac{c^2}{4}
			+\frac{\mu_1}{\hat\beta^2}
			-\hat a+O(r^{-1})\\
			&=\frac{cr}{\hat\beta}
			-\frac c2+O(r^{-1}),
		\end{aligned}
		\]
		where we have used
		\[
		\frac{c^2}{4}
		+\frac{\mu_1}{\hat\beta^2}
		-\hat a=-\frac c2.
		\]
		Consequently,
		\[
		\hat\rho
		=\frac{cr^2/\hat\beta^2-\hat a}{\hat A}
		=\frac{r}{\hat\beta}+\frac12+O(r^{-1}).
		\]
		This proves \eqref{eq:repasym}, and
		\eqref{eq:rep-sum-limit} follows immediately.
	\end{proof}
	\vskip0.2in
	We now turn to the choice of $T$.
	Since $k_0=0$, the expression for
	$\mathcal P(T)$ in \eqref{eq:residual}
	reduces to
	\begin{equation}\label{eq:rep-residual}
		\mathcal P(T)
		=-(BT+2\rho)(Z+T)-T_\xi.
	\end{equation}
	As in the attractive case, we first seek
	a function $T$ for which the terms involving
	$Z$ cancel.
	In view of the last identity in
	\eqref{eq:repdiff}, a natural choice is
	$T=-\rho$.
	Indeed, a direct computation gives
	\begin{equation}\label{eq:basic-residual-rep}
		\mathcal P(-\rho)
		=\frac{V_{\xi\xi}}{2A}+(4-B)\rho^2.
	\end{equation}
	By \eqref{eq:rep-potential}, we have
	\begin{equation}\label{eq:rep-V-second}
		V_{\xi\xi}
		=\frac{6\hat a}{\xi^4}
		+2c(2c-1)\hat\beta^{2c}\xi^{2c-2}.
	\end{equation}
	If $1<p\le3$, then $4-B>0$ by \eqref{eq:Bbound}, but $V_{\xi\xi}$
	may be negative when $2c<1$.
	If $3<p<p_S$, then  necessarily $n=3$ and
	$3<p<5$, so that
	\[
	c=\frac{2(p-1)}{5-p}>2.
	\]
	Hence $V_{\xi\xi}>0$ by \eqref{eq:rep-V-second},
	whereas the estimate $B<p+1$ no longer
	guarantees that $4-B>0$.
	We therefore distinguish the following two cases according to the value of $p$.

	\vskip 0.12in
	
	\medskip
	\noindent
	\emph{Case 1. $1<p\le3$.}
	\vskip 0.12in
	In this case, $4-B>0$, and  a correction to $T=-\rho$
	is needed only when $2c<1$.
	
	\begin{lemma}\label{lem:rlow}
		Let $1<p\le3$ and set
		\[ 
		\delta_0:=\frac{(1-2c)_+}{2(p+1)}.
		\]
		Then the function
		\begin{equation}\label{eq:rlow}
			T:=-\rho+\frac{\delta_0D}{\xi}
		\end{equation}
		belongs to $C^1(0,\xi_R)$ and satisfies
		$\mathcal P(T)>0$ on each nodal interval
		of $z$.
	\end{lemma}
	
	\begin{proof}
		By \eqref{eq:rep-extension}, both $B$ and
		$\rho$ belong to $C^1(0,\xi_R)$.
		Since $D=p+1-B$, it follows that
		$T\in C^1(0,\xi_R)$.

		It remains to show that $\mathcal P(T)>0$
		on each nodal interval of $z$.  If $2c\ge1$, then $\delta_0=0$ and
		$T=-\rho$.
		Since $V_{\xi\xi}>0$ and $B<p+1\le4$,
		we deduce from \eqref{eq:basic-residual-rep}
		that $\mathcal P(T)>0$.  
		
		Suppose that $2c<1$. 	 
		Using \eqref{eq:repdiff} and
		\eqref{eq:rep-residual}, we obtain
		\begin{equation}\label{eq:rlowres}
			\begin{aligned}
				\xi^2\mathcal P(T)
				={}&\frac{\xi^2V_{\xi\xi}}{2A}
				+(4-B)\xi^2\rho^2\\
				&+2\delta_0\big(D(B-1)+B\big)\xi\rho\\
				&+\delta_0D(1-\delta_0BD).
			\end{aligned}
		\end{equation}
		The derivation of \eqref{eq:rlowres}
		is given in Appendix~\ref{app:rep}. 	By \eqref{eq:rep-potential} and
		\eqref{eq:rep-V-second}, we have
		\[
		V_{\xi\xi}-(2c-1)\frac{V_\xi}{\xi}
		=\frac{4(c+1)\hat a}{\xi^4}>0.
		\]
		Consequently,
		\[
		\frac{\xi^2V_{\xi\xi}}{2A}
		>(2c-1)\xi\rho
		=-2(p+1)\delta_0\xi\rho.
		\]
		Substituting this inequality into
		\eqref{eq:rlowres} and using $D=p+1-B$,
		we obtain
		\[
		\begin{aligned}
			\xi^2\mathcal P(T)
			>{}&(4-B)\xi^2\rho^2
			+2\delta_0D(B-2)\xi\rho+\delta_0D(1-\delta_0BD).
		\end{aligned}
		\]
		The right-hand side is a quadratic polynomial
		in $\xi\rho$ with positive leading coefficient
		$4-B$.
		Completing the square, we obtain
		\[
		\begin{aligned}
			\xi^2\mathcal P(T)
			>{}&(4-B)
			\left(\xi\rho+
			\frac{\delta_0D(B-2)}{4-B}\right)^2 +\frac{\delta_0D}{4-B}
			\big(4-B-4\delta_0D\big).
		\end{aligned}
		\]
		Since $1<p\le3$ and $2c<1$, we have
		\[
		0<D=p+1-B\le4-B,
		\qquad
		0<4\delta_0=\frac{2(1-2c)}{p+1}<1.
		\]
		Consequently,
		\[
		4-B-4\delta_0D
		\ge(1-4\delta_0)(4-B)>0.
		\]
		This proves that $\mathcal P(T)>0$. 
	\end{proof}
	\vskip 0.12in
	\medskip
	\noindent
	\emph{Case 2. $3<p<p_S$. }
	\vskip 0.12in
	
	This case requires a more careful choice of $T$.
	Since $3<p<p_S$, we necessarily have 
	\begin{equation}
		n=3,\qquad  3<p<5.
	\end{equation}
	Then we see  from \eqref{eq:rep-parameters} that
	\begin{equation}\label{eq:relations}
		c=\frac{2(p-1)}{5-p}>2,
		\qquad
		d_+=	\frac{2c}{p-1}=1+\frac c2,
	\end{equation}For convenience, we introduce the logarithmic
	variable 
	\[
	\tau:=\log\xi,
	\qquad
	\frac{\dd}{\dd\tau}
	=\xi\frac{\dd}{\dd\xi}
	=\frac{r}{\hat\beta}\frac{\dd}{\dd r}.
	\]
	Differentiating \eqref{eq:repvariables} and
	using \eqref{eq:repdiff}, we obtain
	\begin{equation}\label{eq:repsystem}
		\begin{aligned}
			\hat Z_\tau&=\hat Z-\hat A,\\
			\frac{\hat A_\tau}{\hat A}
			&=2+(B-2)\hat Z-2\hat\rho,\\
			\hat\rho_\tau
			&=\hat\rho
			\big(2c+(2-B)\hat Z+2\hat\rho\big)
			+\frac{2(c+1)\hat a}{\hat A}.
		\end{aligned}
	\end{equation}
	By \eqref{eq:rep-identities}, we have $
	\hat A\hat\rho >-\hat a$. Then the last
	identity in \eqref{eq:repsystem}  implies
	\begin{equation}\label{eq:rep-rho-estimate}
		\begin{aligned}
			\frac{\hat\rho_\tau}{\hat\rho}
			&<-2+(2-B)\hat Z+2\hat\rho
			&&\text{if }\hat\rho<0,\\
			\frac{\hat\rho_\tau}{\hat\rho}
			&>2c+(2-B)\hat Z+2\hat\rho
			&&\text{if }\hat\rho>0.
		\end{aligned}
	\end{equation}

	We now turn to the choice of $T$.
	As in the attractive case, we retain the
	choice $T=-\rho$ when
	$d_-\le\hat\rho\le d_+$ and modify it
	outside this range.
	More precisely, set
	
	\begin{equation}\label{eq:rhigh}
		Y:=
		\begin{cases}
			\dfrac{\hat\rho-d_-}{\hat Z},
			&\hat\rho<d_-,\\[3mm]
			0,
			&d_-\le\hat\rho\le d_+,\\[2mm]
			\dfrac{\hat\rho-d_+}{\hat Z},
			&\hat\rho>d_+,
		\end{cases}
	\end{equation}
	and set
	\begin{equation}\label{eq:rhigh-T}
		T:=-\frac{\rho}{1+Y}.
	\end{equation}
	By \eqref{eq:rep-Z-zero}, $\hat Z\ne0$
	whenever $\hat\rho<d_-$ or $\hat\rho>d_+$.
	Thus $Y$ is well defined on each nodal
	interval of $z$. The next lemma establishes the positivity of $1+Y$
	and the required properties of $T$.

	\begin{lemma}\label{lem:rhigh}
		Let $3<p<p_S$.
		Then $1+Y>0$ on each nodal interval of $z$,
		and the function $T$ defined by
		\eqref{eq:rhigh-T} extends to a locally
		Lipschitz function on $(0,\xi_R)$
		satisfying
		\[
		\mathcal P(T)>0
		\qquad\text{almost everywhere in }(0,\xi_R).
		\]
	\end{lemma}\begin{proof}
		We first consider the case  $d_-\le\hat\rho\le d_+$.  In this case, $Y=0$ and $T=-\rho$.
		By \eqref{eq:basic-residual-rep},
		\[
		\xi^2\mathcal P(-\rho)
		=\frac{\xi^2V_{\xi\xi}}{2A}
		+(4-B)\hat\rho^2.
		\]
		Using \eqref{eq:rep-V-second} and
		\eqref{eq:rep-identities}, we obtain
		\[
		\frac{\xi^2V_{\xi\xi}}{2A}
		=(2c-1)\hat\rho
		+\frac{2(c+1)\hat a}{\hat A}.
		\]
		Since $\hat A\hat\rho>-\hat a$ and
		$\hat a>0$, it follows that
		\[
		\frac{\xi^2V_{\xi\xi}}{2A}>
		\begin{cases}
			-3\hat\rho,
			&\hat\rho<0,\\
			(2c-1)\hat\rho,
			&\hat\rho\ge0.
		\end{cases}
		\]
		Recalling that $4-B>3-p$, we deduce that
		\[
		\xi^2\mathcal P(-\rho)>
		\begin{cases}
			-\hat\rho\big(3+(p-3)\hat\rho\big),
			&d_-\le\hat\rho<0,\\[1mm]
			\hat\rho\big(2c-1-(p-3)\hat\rho\big),
			&0\leq \hat\rho\le d_+.
		\end{cases}
		\]
		Since 
		\[
		3+(p-3)d_-
		=3-\frac{2(p-3)}{p-1}>0
		\]
		and
		\[
		2c-1-(p-3)d_+
		=\frac{4c}{p-1}-1>0, 
		\]
		we obtain \begin{equation}\label{eq:rep-middle}
			\mathcal P(-\rho)>0
			\qquad\text{whenever }
			d_-\le\hat\rho\le d_+.
		\end{equation} 
		
		\vskip0.12in
		
		It remains to consider the cases
		$\hat\rho<d_-$ and $\hat\rho>d_+$.
		For convenience, write
		\[
		d_*:=
		\begin{cases}
			d_-,&\hat\rho<d_-,\\
			d_+,&\hat\rho>d_+.
		\end{cases}
		\]
		Then
		\[
		Y=\frac{\hat\rho-d_*}{\hat Z}.
		\]
		Whenever $1+Y\ne0$, a direct computation gives
		\begin{equation}\label{eq:rhighres}
			\begin{aligned}
				\frac{\xi^2(1+Y)^2}{\hat\rho}
				\mathcal P(T)
				={}&
				\left(
				2c+2d_*+
				\frac{2(c+1)\hat a}{\hat A\hat\rho}
				\right)
				\left(1-\frac{d_*}{\hat Z}\right)\\
				&-1-\frac{\hat A(\hat\rho-d_*)}{\hat Z^2}.
			\end{aligned}
		\end{equation}
		The derivation of \eqref{eq:rhighres}
		is given in Appendix~\ref{app:rep}.
		\medbreak
		
		Let $(\xi_-,\xi_+)$ be a nodal interval of $z$,
		with $0\le\xi_-<\xi_+\le\xi_R$.
		We shall prove that $1+Y>0$ and
		$\mathcal P(T)>0$ in each of the following
		three cases: (i)$\hat\rho<d_-$; (ii) $\hat\rho>d_+$ and $\hat Z<0$; (iii)$\hat\rho>d_+$ and $\hat Z> 0$.

		\vskip 0.12in
		\noindent
		\emph{(i) $\hat\rho<d_-$.}
		\vskip 0.12in
		In this case, $d_*=d_-<0$.
		We first show that
		\begin{equation}\label{eq:rep-negative}
			1+Y>0,\qquad
			1-\frac{d_-}{\hat Z}>0.
		\end{equation}  
		Suppose first that $\hat Z>0$.
		We claim that
		\begin{equation}\label{eq:rep-left-bound}
			\hat Z+\hat\rho>d_-
			\qquad\text{whenever }\hat Z>0.
		\end{equation}
		Indeed, by \eqref{eq:rep-left} and
		\eqref{eq:rep-node}, we have
		\[
		\lim_{\xi\downarrow\xi_-}(\hat Z+\hat\rho)
		=
		\begin{cases}
			1, & \xi_-=0,\\[1mm]
			+\infty, & \xi_->0.
		\end{cases}
		\]
		Since $d_-<0$, \eqref{eq:rep-left-bound}
		holds near $\xi_-$.
		
		Suppose, to the contrary, that   there exists
		$\xi_0\in(\xi_-,\xi_+)$ such that
		\[
		\hat Z(\xi_0)>0,\qquad
		\hat Z(\xi_0)+\hat\rho(\xi_0)\le d_-.
		\]
		Since $Z$ is strictly decreasing and
		$\hat Z=\xi Z$, we have $\hat Z>0$
		on $(\xi_-,\xi_0]$.
		Let $\xi_*\in(\xi_-,\xi_0]$ be the first
		point at which $\hat Z+\hat\rho=d_-$.
		Then, at $\xi=\xi_*$,
		\[
		\hat Z>0,\qquad
		\hat\rho=d_--\hat Z<0,\qquad
		(\hat Z+\hat\rho)_\tau\le0.
		\]
		On the other hand, by \eqref{eq:rep-bounds},
		\[
		\hat A\hat Z
		=\hat A(d_--\hat\rho)<\hat Z^2.
		\]
		Hence, by \eqref{eq:repsystem},
		\[
		\hat Z_\tau=\hat Z-\hat A>0.
		\]
		Moreover, by \eqref{eq:rep-rho-estimate},
		\[
		\begin{aligned}
			\frac{\hat\rho_\tau}{\hat\rho}
			&<-2+(2-B)\hat Z+2\hat\rho\\
			&=-2+2d_--B\hat Z<0.
		\end{aligned}
		\]
		Since $\hat\rho<0$, we have $\hat\rho_\tau>0$.
		Consequently,
		\[
		(\hat Z+\hat\rho)_\tau>0,
		\]
		a contradiction.
		This proves \eqref{eq:rep-left-bound}.

		\medbreak
		It follows that
		\[
		1+Y
		=1+\frac{\hat\rho-d_-}{\hat Z}
		=\frac{\hat Z+\hat\rho-d_-}{\hat Z}>0.
		\]
		Since $d_-<0<\hat Z$, we also have
		\[
		1-\frac{d_-}{\hat Z}>0.
		\]
		Thus \eqref{eq:rep-negative} holds when
		$\hat Z>0$.    
		
		\medbreak
		
		Suppose next that $\hat Z<0$.
		Since $\hat\rho<d_-$, we have $Y>0$.  
		It remains to show that
		\begin{equation}\label{eq:rep-negative-Z}
			\hat Z<d_-.
		\end{equation}
		Suppose, to the contrary, that  there exists
		$\xi_2\in(\xi_-,\xi_+)$ such that
		\[
		d_-\le\hat Z(\xi_2)<0,\qquad
		\hat\rho(\xi_2)<d_-.
		\]
		By \eqref{eq:rep-left} and \eqref{eq:rep-node},
		we have $\hat Z>0$ near $\xi_-$.
		Thus there exists $\xi_1\in(\xi_-,\xi_2)$
		such that $\hat Z(\xi_1)=0$.
		By \eqref{eq:rep-Z-zero}, we have
		$$ \hat\rho(\xi_1)>d_-.$$ Since $\hat Z_\tau=\hat Z-\hat A<0$
		whenever $\hat Z\le0$, it follows that
		\[
		d_-<\hat Z<0
		\qquad\text{on }(\xi_1,\xi_2).
		\]
		Moreover, since
		$\hat\rho(\xi_1)>d_->\hat\rho(\xi_2)$,
		there exists a first point in $(\xi_1,\xi_2)$
		at which
		\[
		\hat\rho=d_-,\qquad
		\hat\rho_\tau\le0,\qquad
		d_-<\hat Z<0.
		\]
		At this point, however, \eqref{eq:rep-rho-estimate}
		and $B<p+1$ give
		\[
		\begin{aligned}
			\frac{\hat\rho_\tau}{\hat\rho}
			&<-2+(2-B)\hat Z+2d_-\\
			&<-2-(p-1)d_-+2d_-\\
			&=2d_-<0,
		\end{aligned}
		\]
		where we have used $(p-1)d_-=-2$. Since $\hat\rho=d_-<0$, we obtain
		$\hat\rho_\tau>0$, a contradiction.   This proves \eqref{eq:rep-negative-Z}. Consequently, $\hat Z<d_-<0$, and hence
		\[
		1-\frac{d_-}{\hat Z}>0.
		\]
		Thus \eqref{eq:rep-negative} holds also
		when $\hat Z<0$.
		
		\medbreak
		We now prove that $\mathcal P(T)>0$.
		Since $-\hat a<\hat A\hat\rho<0$, we have
		\[
		2c+2d_-+
		\frac{2(c+1)\hat a}{\hat A\hat\rho}
		<-2+2d_-<0.
		\]
		Moreover, by \eqref{eq:rep-bounds},
		\[
		-1-\frac{\hat A(\hat\rho-d_-)}{\hat Z^2}
		=-1+\frac{\hat A(d_--\hat\rho)}{\hat Z^2}<0.
		\]
		It follows from \eqref{eq:rhighres} and
		\eqref{eq:rep-negative} that
		\[
		\frac{\xi^2(1+Y)^2}{\hat\rho}
		\mathcal P(T)<0.
		\]
		Since $\hat\rho<0$, we conclude that
		$\mathcal P(T)>0$.

		\vskip 0.2in
		\noindent
		\emph{(ii) $\hat\rho>d_+$ and $\hat Z<0$.} 
		\vskip 0.12in
		In this case, $d_*=d_+=1+c/2>2$. 
		By \eqref{eq:rep-node} and
		\eqref{eq:rep-sum-limit}, we have\[
		\lim_{\xi\uparrow\xi_+}
		(d_+-\hat Z-\hat\rho)
		=
		\begin{cases}
			+\infty, & \xi_+<\infty,\\[2mm]
			c+\dfrac12, & \xi_+=\infty.
		\end{cases}
		\]
		In particular, $\hat\rho<d_+-\hat Z$
		near $\xi_+$.
		\medbreak
		We now claim that
		\begin{equation}\label{eq:rep-upper}
			\hat\rho<d_+-\hat Z
			\qquad\text{whenever }\hat Z<0.
		\end{equation}
		Suppose, to the contrary, that
		$\hat\rho\ge d_+-\hat Z$ at some point
		where $\hat Z<0$.
		Since $\hat Z_\tau=\hat Z-\hat A<0$
		whenever $\hat Z<0$, there exists a point at which
		\[
		\hat\rho=d_+-\hat Z,\qquad
		(\hat Z+\hat\rho)_\tau\le0,\qquad
		\hat Z<0.
		\]
		At this point, however, by \eqref{eq:rep-bounds},
		\[
		-\hat A\hat Z
		=\hat A(\hat\rho-d_+)<c\hat Z^2.
		\]
		Since $\hat Z<0$, we obtain
		\[
		\hat A<-c\hat Z,\qquad
		\hat Z_\tau=\hat Z-\hat A>(1+c)\hat Z.
		\]
		Moreover, by \eqref{eq:rep-rho-estimate},
		\[
		\begin{aligned}
			\frac{\hat\rho_\tau}{\hat\rho}
			&>2c+(2-B)\hat Z+2\hat\rho\\
			&=2c+2d_+-B\hat Z\\
			&>2c+2d_+>1+c.
		\end{aligned}
		\]
		Consequently,
		\[
		(\hat Z+\hat\rho)_\tau
		>(1+c)(\hat Z+\hat\rho)
		=(1+c)d_+>0,
		\]
		a contradiction.
		This proves \eqref{eq:rep-upper}.
		\medbreak
		It follows that
		\[
		1+Y
		=1+\frac{\hat\rho-d_+}{\hat Z}
		=\frac{d_+-\hat Z-\hat\rho}{-\hat Z}>0.
		\]
		Since $\hat Z<0$ and $\hat\rho>d_+$,
		we deduce from \eqref{eq:rhighres} and
		\eqref{eq:rep-bounds} that
		\[
		\begin{aligned}
			\frac{\xi^2(1+Y)^2}{\hat\rho}
			\mathcal P(T)
			&>(2c+2d_+)
			\left(1-\frac{d_+}{\hat Z}\right)-1-c\\
			&>2c+2d_+-1-c>0.
		\end{aligned}
		\]
		Thus $\mathcal P(T)>0$.

		\vskip 0.12in
		\medskip
		\noindent
		\emph{(iii) $\hat\rho>d_+$ and $\hat Z>0$.}
		\vskip 0.12in
		
		In this case, $d_*=d_+>1$ and $Y>0$, so that
		$1+Y>0$. To prove that $\mathcal P(T)>0$, it suffices
		to show that
		\begin{equation}\label{eq:rep-Z-lower}
			\hat Z>Z_0:=
			\frac{d_+(2c+2d_+)}{2c+1}.
		\end{equation}Indeed, since $d_+>1$, we have $Z_0>d_+$.
		Thus, assuming \eqref{eq:rep-Z-lower}, we have
		\[
		1-\frac{d_+}{\hat Z}
		>1-\frac{d_+}{Z_0}>0.
		\]
		Moreover, by \eqref{eq:rep-bounds},
		\[
		\frac{\hat A(\hat\rho-d_+)}{\hat Z^2}<c.
		\]
		It follows from \eqref{eq:rhighres} that 
		\begin{equation}\label{op3}
			\begin{aligned}
				\frac{\xi^2(1+Y)^2}{\hat\rho}
				\mathcal P(T)
				&>(2c+2d_+)
				\left(1-\frac{d_+}{\hat Z}\right)-1-c\\
				&>(2c+2d_+)
				\left(1-\frac{d_+}{Z_0}\right)-1-c\\
				&=2d_+-2-c=0,
			\end{aligned}
		\end{equation} 
		where we have used $d_+=1+c/2$.   Since $\hat\rho>0$, this implies
		$\mathcal P(T)>0$.
		\medbreak
		It remains to prove \eqref{eq:rep-Z-lower}.
		Suppose, to the contrary, that there exists
		a point $\tau_0$ such that
		\[
		\hat\rho(\tau_0)>d_+,\qquad
		0<\hat Z(\tau_0)\le Z_0.
		\]
		Since $(p-1)d_+=2c$ and $d_+>1$, we have
		\[
		\frac{p-1}{2}Z_0
		=c+d_+-\frac{c+d_+}{2c+1}
		<c+d_+-\frac12.
		\]
		Consequently,
		\[
		\hat\rho(\tau_0)>d_+
		>\frac{p-1}{2}\hat Z(\tau_0)-c+\frac12.
		\]    
		By \eqref{eq:rep-node} and \eqref{eq:repasym},
		$\hat Z\to-\infty$ at the right endpoint
		of the nodal interval of $z$.
		Let $\tau_1>\tau_0$ be the first point at which
		$\hat Z(\tau_1)=0$.
		Since
		\[
		\hat A\hat\rho
		=\frac{cr^2}{\hat\beta^2}-\hat a
		\]
		is strictly increasing and $\hat A>0$,
		it follows from $\hat\rho(\tau_0)>0$ that
		$$\hat\rho>0 \qquad \text{ on } [\tau_0,\tau_1]. $$
		Moreover, since $B<p+1$, we deduce from
		\eqref{eq:repsystem} that
		\begin{equation}\label{eq:rep-rho-lower}
			\begin{aligned}
				\hat\rho_\tau
				&=\hat\rho
				\big(2c+(2-B)\hat Z+2\hat\rho\big)
				+\frac{2(c+1)\hat a}{\hat A}\\
				&>\hat\rho
				\big(2c-(p-1)\hat Z+2\hat\rho\big)
				+\frac{2(c+1)\hat a}{\hat A} \qquad \text{ for all  } \tau\in[\tau_0,\tau_1).
			\end{aligned}
		\end{equation}
		
		We claim that
		\begin{equation}\label{eq:rep-region}
			\hat\rho>
			\frac{p-1}{2}\hat Z-c+\frac12
			\qquad\text{on }[\tau_0,\tau_1).
		\end{equation}
		Suppose, to the contrary, that
		\eqref{eq:rep-region} fails at some point
		in $(\tau_0,\tau_1)$. Let $\bar\tau\in(\tau_0,\tau_1)$ be the first
		point at which equality holds.
		Then,
		\begin{equation}\label{eq:rep-contact}
			\hat\rho=\frac{p-1}{2}\hat Z-c+\frac12,
			\qquad
			\hat\rho_\tau-\frac{p-1}{2}\hat Z_\tau\le0\qquad \text{ at }\tau=\bar\tau.
		\end{equation}
		At this point, however, we have
		\[
		2c-(p-1)\hat Z+2\hat\rho=1\qquad \text{ at }\tau=\bar\tau.
		\]
		Hence, by \eqref{eq:rep-rho-lower} and
		$\hat Z_\tau=\hat Z-\hat A$, we obtain
		\begin{equation}\label{op1}
			\begin{aligned}
				\hat\rho_\tau
				-\frac{p-1}{2}\hat Z_\tau
				&>\hat\rho
				+\frac{2(c+1)\hat a}{\hat A}
				-\frac{p-1}{2}(\hat Z-\hat A)\\
				&=\frac12-c+
				\frac{2(c+1)\hat a}{\hat A}
				+\frac{p-1}{2}\hat A\\ 	&>\frac12, \qquad \text{ at }\tau=\bar\tau,
			\end{aligned}
		\end{equation}   where the last inequality follows from
		the arithmetic-geometric mean inequality
		and \eqref{eq:rep-a}.
		Indeed, since $p>3$ and $c>2$, 
		\[
		\begin{aligned}
			\frac{2(c+1)\hat a}{\hat A}
			+\frac{p-1}{2}\hat A
			&\ge2\sqrt{(p-1)(c+1)\hat a}\\
			&\ge\sqrt{(p-1)c(c+1)(c+2)}\\
			&>c.
		\end{aligned}
		\]
		Hence, \eqref{op1} contradicts \eqref{eq:rep-contact}.  This proves   \eqref{eq:rep-region}.    
		\medbreak
		Combining \eqref{eq:rep-region} with
		\eqref{eq:rep-rho-lower}, we obtain
		\[
		\hat\rho_\tau>\hat\rho>0
		\qquad\text{on }[\tau_0,\tau_1).
		\]
		Thus
		\[
		\hat\rho(\tau_1)>\hat\rho(\tau_0)>d_+.
		\]
		which contradicts \eqref{eq:rep-Z-zero},
		since $\hat Z(\tau_1)=0$.
		This proves \eqref{eq:rep-Z-lower} and   hence
		$\mathcal P(T)>0$ in case~\textup{(iii)}.

		\medskip
		
		It remains to show that $T$ is locally Lipschitz
		on $(0,\xi_R)$. By \eqref{eq:rep-Z-zero}, we have
		\[
		d_-<\hat\rho<d_+
		\qquad\text{whenever }\hat Z=0.
		\]
		Moreover, by \eqref{eq:rep-extension},
		$\hat\rho=\xi\rho$ extends to a $C^1$ function
		on $(0,\xi_R)$ and vanishes at every zero of $z$.
		Since $d_-<0<d_+$, it follows by continuity
		that $Y=0$ near every point where $\hat Z=0$
		or $z=0$, provided that we set $Y=0$ at
		the zeros of $z$.  At all other points, $\hat Z$ is locally
		bounded away from zero, and we may write
		\[
		Y=\frac{(\hat\rho-d_+)_+-(d_--\hat\rho)_+}
		{\hat Z}.
		\]
		Since $\hat Z$ and $\hat\rho$ are of class
		$C^1$ on each nodal interval of $z$ and
		the map $s\mapsto s_+$ is Lipschitz continuous,
		$Y$ is locally Lipschitz on $(0,\xi_R)$.
		Together with $1+Y>0$, this implies that
		\[
		T=-\frac{\rho}{1+Y}
		\]
		is locally Lipschitz on $(0,\xi_R)$.
		
		Applying the level-set property used in the proof of
		Lemma~\ref{lem:ahigh}, we have $Y_\xi=0$ almost everywhere
		on $\{Y=0\}$. Hence
		\[
		\mathcal P(T)=\mathcal P(-\rho)>0
		\quad\text{almost everywhere on }
		\{d_-\le\hat\rho\le d_+\},
		\]
		by \eqref{eq:rep-middle}.
		Combining this with cases~\emph{(i)--(iii)},
		we conclude that $\mathcal P(T)>0$
		almost everywhere on $(0,\xi_R)$.
		This completes the proof. \end{proof}
	\vskip0.2in
	We are now ready to prove
	Proposition~\ref{prop:wronskian} (i)--(ii)
	in both the repulsive and free cases.
	\begin{proof}[\bf Proof of
		Proposition~\ref{prop:wronskian} (i)--(ii)
		for $\lambda\le0$]
		By Lemmas~\ref{lem:rlow} and \ref{lem:rhigh},
		the function $T$ is locally Lipschitz on
		$(0,\xi_R)$ and satisfies $\mathcal P(T)>0$
		almost everywhere.
		To apply Lemma~\ref{lem:compare}, it remains
		to verify the positivity of $W$ and $Q$ near
		$\xi=0$ and the integrability condition
		\eqref{eq:integrable} near $\xi_R$.
		
		\medbreak
		
		We first consider the behavior of $W$ and $Q$
		as $\xi\downarrow0$. 	Recall from \eqref{eq:rep-origin} that
		\[
		z\sim\alpha\hat\beta^\kappa\xi^\kappa,
		\qquad
		z_\xi\sim\alpha\kappa\hat\beta^\kappa
		\xi^{\kappa-1}, \qquad \text{as } \xi\downarrow0,
		\]
		where $\kappa$ is given by \eqref{eq:rep-kappa}. 	Since $\hat b-\sigma=\hat\beta\kappa$, we have
		\[
		\psi=r^{\hat b}\eta
		=(\hat\beta\xi)^\kappa\partial_\alpha v,
		\]
		and
		\[
		\psi_\xi
		=(\hat\beta\xi)^{\kappa-1}
		\left(
		\hat\beta\kappa\partial_\alpha v
		+r\partial_\alpha v_r
		\right).
		\]
		By \eqref{eq:local-alpha} and
		\eqref{eq:rep-transform}, we have
		\begin{equation}\label{eq:rep-psi-origin}
			\psi\sim\hat\beta^\kappa\xi^\kappa,
			\qquad
			\psi_\xi\sim\kappa\hat\beta^\kappa
			\xi^{\kappa-1}
			\qquad\text{as }\xi\downarrow0.
		\end{equation}
		Together with \eqref{eq:rep-origin} and
		\eqref{eq:rep-WJ}, this gives
		\[
		\lim_{\xi\downarrow0}W(\xi)=0,
		\]
		since $\kappa>1$.
		Moreover, by \eqref{eq:WJprime},
		\[
		\begin{aligned}
			W_\xi
			&=(p-1)Pz\psi \sim(p-1)\alpha^p
			\hat\beta^{(p+1)\kappa}
			\xi^{(p+1)\kappa}
			\qquad\text{as }\xi\downarrow0.
		\end{aligned}
		\]
		Integrating from $0$ to $\xi$, we obtain
		\begin{equation}\label{eq:rep-W-origin}
			W(\xi)\sim
			\frac{(p-1)\alpha^p
				\hat\beta^{(p+1)\kappa}}
			{(p+1)\kappa+1}
			\xi^{(p+1)\kappa+1}
			\qquad\text{as }\xi\downarrow0.
		\end{equation}
		In particular, $W(\xi)>0$ for all
		sufficiently small $\xi>0$.
		\vskip 0.12in
		We next show that $Q(\xi)>0$ near $\xi=0$.
		By \eqref{eq:repvariables} and
		\eqref{eq:rep-left}, we have
		\begin{equation}\label{eq:rep-A-origin}
			Z\sim\frac{\kappa}{\xi},\qquad
			A\sim\frac{\kappa}{\xi^2},\qquad
			\rho\sim\frac{1-\kappa}{\xi}
			\qquad\text{as }\xi\downarrow0.
		\end{equation} We claim that
		\begin{equation}\label{eq:rep-T-origin}
			T=O(\xi^{-1})
			\qquad\text{as }\xi\downarrow0.
		\end{equation}
		Indeed, if $1<p\le3$, then $D$ is bounded
		by \eqref{eq:Bbound}, and hence
		\eqref{eq:rlow} implies
		\[
		T=-\rho+\frac{\delta_0D}{\xi}
		=O(\xi^{-1}).
		\]
		If $3<p<p_S$, then by \eqref{eq:rep-left},
		\[
		\hat Z\to\kappa,\qquad
		\hat\rho\to1-\kappa<0<d_+
		\qquad\text{as }\xi\downarrow0.
		\]
		Thus, by \eqref{eq:rhigh},
		\[
		\begin{aligned}
			1+Y
			&=1+\frac{\min\{\hat\rho-d_-,0\}}{\hat Z}\longrightarrow
			\min\left\{1,\frac{1-d_-}{\kappa}\right\}>0.
		\end{aligned}
		\]
		It follows from \eqref{eq:rhigh-T} and
		\eqref{eq:rep-A-origin} that
		\[
		T=-\frac{\rho}{1+Y}=O(\xi^{-1}).
		\]
		This proves \eqref{eq:rep-T-origin}.
		\medbreak
		Consequently, by \eqref{eq:rep-W-origin},
		\eqref{eq:rep-A-origin} and
		\eqref{eq:rep-T-origin},
		\[
		(Z+T)W
		=O\big(\xi^{(p+1)\kappa}\big)
		=o\big(\xi^{2\kappa-2}\big)	\qquad\text{as }\xi\downarrow0.
		\]
		On the other hand, by \eqref{eq:rep-origin},
		\eqref{eq:rep-psi-origin} and
		\eqref{eq:rep-A-origin},
		\[
		Az\psi\sim
		\alpha\kappa\hat\beta^{2\kappa}
		\xi^{2\kappa-2}	\qquad\text{as }\xi\downarrow0.
		\]
		Thus, by \eqref{eq:JZW} and
		\eqref{eq:auxiliaryQ},
		\begin{equation}\label{eq:rep-Q-origin}
			Q=Az\psi-(Z+T)W
			\sim\alpha\kappa\hat\beta^{2\kappa}
			\xi^{2\kappa-2}
			\qquad\text{as }\xi\downarrow0.
		\end{equation}
		In particular, $Q(\xi)>0$ for all
		sufficiently small $\xi>0$.

		\vskip 0.12in

		Finally, we verify \eqref{eq:integrable}
		near the right endpoint $\xi_R$.
		
		\medskip
		\noindent
		\emph{Case 1. $R<\infty$.}
		\medskip
		
		In this case, $z(\xi_R)=0$ and
		$z_\xi(\xi_R)\ne0$.
		By \eqref{eq:rep-extension}, we have
		\[
		B\to0,\qquad \rho\to0,\qquad D\to p+1
		\qquad\text{as }\xi\uparrow\xi_R.
		\]
		If $1<p\le3$, then \eqref{eq:rlow} gives
		\[
		T\to\frac{\delta_0(p+1)}{\xi_R}
		\qquad\text{as }\xi\uparrow\xi_R.
		\]
		If $3<p<p_S$, then $\hat\rho\to0$,
		and hence $Y=0$ near $\xi_R$ by
		\eqref{eq:rhigh}.
		Thus
		\[
		T=-\rho\to0
		\qquad\text{as }\xi\uparrow\xi_R.
		\]
		In either case, $T$ remains bounded
		near $\xi_R$.
		
		Since $\xi_R$ is a simple zero of $z$,
		the same estimates as in
		\eqref{eq:node-coefficients} give
		\[
		B=O\big((\xi_R-\xi)^{p+1}\big),
		\qquad
		Z=O\big((\xi_R-\xi)^{-1}\big)\qquad\text{as }\xi\uparrow\xi_R.
		\]
		Consequently,
		\[
		B|Z+T|=O\big((\xi_R-\xi)^p\big)
		\qquad\text{as }\xi\uparrow\xi_R,
		\]
		which proves \eqref{eq:integrable}.
		
		\medskip
		\noindent
		\emph{Case 2. $R=\infty$.}
		\medskip
		
		In this case, $u$ is a bound state by
		\eqref{eq:right-end-condition}.
		By Lemma~\ref{lem:infinity}, $z$ has no
		zeros for all sufficiently large $\xi$.
		Moreover, by \eqref{eq:repasym}, we have
		\[
		Z=O\left(\frac r\xi\right),\qquad
		A\sim\frac{cr}{\hat\beta\xi^2},\qquad
		\rho=O\left(\frac r\xi\right)
		\qquad\text{as }r\to\infty.
		\]
		We claim that
		\begin{equation}\label{eq:rep-ZT-infinity}
			|Z+T|=O\left(\frac{r^2}{\xi}\right)
			\qquad\text{as }r\to\infty.
		\end{equation}
		Indeed, if $1<p\le3$, then the boundedness
		of $D$ and \eqref{eq:rlow} give
		\[
		T=-\rho+\frac{\delta_0D}{\xi}
		=O\left(\frac r\xi\right).
		\]
		If $3<p<p_S$, then by \eqref{eq:repasym},
		$\hat Z<0$ and $\hat\rho>d_+$ for all
		sufficiently large $\xi$.
		Since $d_+=1+c/2$, it follows from
		\eqref{eq:rhigh} and \eqref{eq:rep-sum-limit}
		that
		\[
		1+Y
		=\frac{d_+-\hat Z-\hat\rho}{-\hat Z}
		\sim\frac{\hat\beta(c+1/2)}{r}.
		\]
		Hence, by \eqref{eq:rhigh-T},
		\[
		T=-\frac{\rho}{1+Y}
		=O\left(\frac{r^2}{\xi}\right).
		\]
		This proves \eqref{eq:rep-ZT-infinity}.
		\medbreak
		On the other hand, by
		\eqref{eq:bound-state-decay} and
		\eqref{eq:repasym},
		\[
		B=\frac{(p-1)|z|^{p-1}}{A}
		=O(e^{-\varepsilon r})
		\]
		for some $\varepsilon>0$.
		Since
		\[
		\frac{\dd\xi}{\xi}
		=\hat\beta\frac{\dd r}{r},
		\]
		we obtain, for all sufficiently large $r_0$
		and $\xi_0=r_0^{\hat\beta}/\hat\beta$,
		\[
		\int_{\xi_0}^\infty B|Z+T|\,\dd\xi
		\le C\int_{r_0}^\infty
		re^{-\varepsilon r}\,\dd r<\infty.
		\]
		This proves \eqref{eq:integrable}
		in the case $R=\infty$.
		
		\medbreak
		
		All the assumptions of Lemma~\ref{lem:compare}
		are now satisfied.
		Consequently,
		\[
		W(\xi)>0
		\qquad\text{for all }0<\xi<\xi_R,
		\qquad
		\liminf_{\xi\uparrow\xi_R}W(\xi)>0.
		\]
		Recalling that $W(\xi)=\mathcal W(r)$,
		we obtain \eqref{eq:W-right-end}.
		This completes the proof of
		Proposition~\ref{prop:wronskian} (i)--(ii) in   the repulsive and free cases. 
	\end{proof}
	
	\subsection{Consequences of Wronskian positivity}
	\label{sec:wronskian-consequences}
	
	The zeros of the shooting variation and its asymptotic
	behavior at infinity play an important role in the study
	of uniqueness and nondegeneracy of radial bound states.
	We refer to \cite[Lemma~3.1]{Tang} for the free case and
	to \cite[Sections~5--6]{CW} for a mixed-power nonlinearity.
	
	In this subsection, we shall use the positivity of the
	Wronskian established in Proposition~\ref{prop:wronskian}
	to investigate the behavior of the shooting variation
	$\eta=\partial_\alpha u$ and the dependence of the zeros
	of $u$ on the shooting parameter $\alpha$.
	We begin with the asymptotic behavior of $\eta$ at infinity
	when $u$ is a bound state.

	\begin{lemma}\label{lem:variation-infinity}
		Let $\alpha>0$ and suppose that
		$u=u(r,\alpha)$ is a bound state of
		\eqref{eq:main} with exactly $k$ nodes.
		Then there exists a constant $\gamma$
		satisfying $(-1)^{k+1}\gamma>0$ such that
		\begin{equation}\label{eq:variation-growth}
			\begin{aligned}
				\eta(r)
				&=\gamma r^{-(n-1)/2}e^r
				(1+O(r^{-1})),\\
				\eta_r(r)
				&=\gamma r^{-(n-1)/2}e^r
				(1+O(r^{-1}))\qquad\text{as }r\to\infty.
			\end{aligned}
		\end{equation} 
		In particular, $\eta\notin H$.
	\end{lemma}
	\begin{proof}
		Set
		\[
		g(r):=r^{(n-1)/2}\eta(r).
		\]
		By \eqref{eq:variation}, we have
		\begin{equation}\label{eq:variation-g}
			g_{rr}=(1+q(r))g,
			\qquad
			q(r):=\frac{\mu_1}{r^2}-p|u(r)|^{p-1},
		\end{equation}
		where $\mu_1=\nu^2-1/4$.
		By \eqref{eq:bound-state-decay}, we have
		\[
		q(r)=O(r^{-2})
		\qquad\text{as }r\to\infty.
		\] 
		Consider the integral equation \eqref{eq:infinity-integral}
		with $q$ given by \eqref{eq:variation-g}.
		Since $q(r)=O(r^{-2})$ as $r\to\infty$, we may choose
		$R_0>0$ sufficiently large so that
		\[
		\frac12\int_{R_0}^\infty |q(s)|\,\dd s<1.
		\]
		It follows that the right-hand side of
		\eqref{eq:infinity-integral} defines a contraction on
		$C_b([R_0,\infty))$ endowed with the supremum norm.
		By the contraction mapping theorem
		\cite[Theorem~2.1]{Teschl}, there exists a unique fixed
		point $V$. Moreover,
		\[
		g_-(r):=e^{-r}V(r)
		\]
		is a solution of \eqref{eq:variation-g}.
		Arguing as in the proof of Lemma~\ref{lem:infinity},
		we obtain
		\[
		g_-(r)=e^{-r}(1+O(r^{-1})),\qquad
		(g_-)_r(r)=-e^{-r}(1+O(r^{-1}))
		\]
		as $r\to\infty$.
		
		Increasing $R_0$ if necessary, we may assume that
		$g_-(r)>0$ for all $r\ge R_0$.
		By the method of reduction of order
		\cite[Problem~3.34]{Teschl}, we construct a second
		solution of \eqref{eq:variation-g} by setting
		\[
		g_+(r):=2g_-(r)
		\int_{R_0}^r\frac{\dd s}{g_-^2(s)}.
		\]
		A direct computation gives
		\[
		(g_+)_{rr}=(1+q)g_+,\qquad
		g_-(g_+)_r-(g_-)_rg_+=2.
		\]
		Hence $g_-$ and $g_+$ form a fundamental system of
		solutions of \eqref{eq:variation-g} on $[R_0,\infty)$.
		Consequently,
		\begin{equation}\label{z1}
			g=c_-g_-+\gamma g_+
		\end{equation}
		for some constants $c_-,\gamma\in\R$. 
		Moreover, by the asymptotic behavior of $g_-$, we have
		\[
		\int_{R_0}^r\frac{\dd s}{g_-^2(s)}
		=\frac12e^{2r}(1+O(r^{-1})).
		\]
		It follows from the definition of $g_+$ that
		\begin{equation}\label{z2}
			g_+(r)=e^r(1+O(r^{-1})),\qquad
			(g_+)_r(r)=e^r(1+O(r^{-1}))
		\end{equation}
		as $r\to\infty$.
		
		We next determine the sign of $\gamma$.
		Recalling that $g=r^{(n-1)/2}\eta$, we deduce from
		\eqref{z1}, \eqref{z2} and the asymptotic behavior of
		$g_-$ that
		\[
		\lim_{r\to\infty}r^{(n-1)/2}e^{-r}\eta(r)
		=\lim_{r\to\infty}r^{(n-1)/2}e^{-r}\eta_r(r)
		=\gamma.
		\]
		Together with \eqref{eq:bound-state-decay} and
		\eqref{eq:wronskian}, this yields
		\begin{equation}\label{eq:wronskian-limit}
			\lim_{r\to\infty}\mathcal W(r)
			=-2\beta\gamma>0,
		\end{equation}
		where the strict inequality follows from
		\eqref{eq:wronskian-infinity}.
		Since $u$ is positive near the origin and has exactly
		$k$ nodes, we have $(-1)^k\beta>0$.
		It follows that $(-1)^{k+1}\gamma>0$. 
		In particular, $\gamma\ne0$. Thus, combining
		\eqref{z1} and \eqref{z2}, we obtain
		\eqref{eq:variation-growth}, which also implies that
		$\eta\notin H$.
		This completes the proof. 
	\end{proof}
	Recall   the Wronskian identity
	\[
	\mathcal W(r)
	=r^{n-1}(u_r\eta-u\eta_r).
	\]
	On each nodal interval of $u$, we have
	\begin{equation}\label{eq:quotient-derivative}
		\left(\frac{\eta}{u}\right)_r
		=-\frac{\mathcal W(r)}{r^{n-1}u^2}.
	\end{equation}
	Thus the positivity of $\mathcal W$ implies
	that $\eta/u$ is strictly decreasing on
	each such interval, and  the zeros of  $u$ and  $\eta$ interlace strictly.
	
	\begin{lemma}\label{cor:interlacing}
		Let $\alpha>0$ and suppose that
		$u=u(r,\alpha)$ is a bound state of
		\eqref{eq:main} with exactly $k$ nodes.
		Then $\eta$ has exactly one zero in each
		nodal interval of $u$ and does not vanish
		at any zero of $u$.
		In particular, $\eta$ has exactly $k+1$
		positive zeros.
		Moreover,
		\begin{equation}\label{eq:eta-infinity-sign}
			\lim_{r\to\infty}\frac{\eta(r)}{u(r)}
			=-\infty.
		\end{equation}
	\end{lemma}
	
	\begin{proof}
		On each nodal interval of $u$,  by Proposition~\ref{prop:wronskian}\,\textup{(i)}, we have 
		\begin{equation} 
			\left(\frac{\eta}{u}\right)_r
			=-\frac{\mathcal W(r)}{r^{n-1}u^2}<0.
		\end{equation}
		Thus $\eta/u$ is strictly decreasing on
		each such interval. 	By \eqref{eq:local} and \eqref{eq:local-alpha},
		\[
		\lim_{r\downarrow0}\frac{\eta(r)}{u(r)}
		=\frac1\alpha>0.
		\]
		On the other hand, by
		\eqref{eq:bound-state-decay},
		\eqref{eq:variation-growth} and
		\eqref{eq:wronskian-limit}, we have
		\[
		\frac{\eta(r)}{u(r)}
		\sim\frac{\gamma}{\beta}e^{2r}
		\to-\infty
		\qquad\text{as }r\to\infty.
		\]
		This proves \eqref{eq:eta-infinity-sign}.
		
		At every positive zero $r_i$ of $u$,
		we have
		\[
		\mathcal W(r_i)
		=r_i^{n-1}u_r(r_i)\eta(r_i)>0.
		\]
		In particular, $\eta(r_i)\ne0$ and
		$\eta(r_i)/u_r(r_i)>0$.
		Since $r_i$ is a simple zero of $u$,
		\[
		\frac{\eta(r)}{u(r)}
		\sim\frac{\eta(r_i)}{u_r(r_i)}
		\frac1{r-r_i}
		\qquad\text{as }r\to r_i.
		\]
		Hence
		\[
		\lim_{r\uparrow r_i}\frac{\eta(r)}{u(r)}
		=-\infty,\qquad
		\lim_{r\downarrow r_i}\frac{\eta(r)}{u(r)}
		=+\infty.
		\]	
		Together with \eqref{eq:quotient-derivative},
		these limits show that $\eta$ has exactly
		one zero in each nodal interval of $u$.
		Since $u$ has exactly $k+1$ nodal intervals,
		the proof is complete.
	\end{proof}
	We next consider the dependence of the nodes
	on the shooting parameter $\alpha$.
	Here we do not require $u$ to be a bound state.
	For $\alpha>0$, let
	$\mathcal N(u(\cdot,\alpha))$ denote the number
	of positive zeros of $u(\cdot,\alpha)$,
	possibly infinite.
	For each integer $k\ge1$, set
	\begin{equation}\label{eq:node-domain}
		\mathcal D_k
		:=\{\alpha>0:
		\mathcal N(u(\cdot,\alpha))\ge k\}.
	\end{equation}
	For $\alpha\in\mathcal D_k$, let $r_k(\alpha)$
	denote the $k$th positive zero of
	$u(\cdot,\alpha)$.
	
	\begin{lemma}\label{cor:node-monotonicity}
		For every integer $k\ge1$, the set
		$\mathcal D_k$ is open in $(0,\infty)$
		and $r_k\in C^1(\mathcal D_k)$.
		Moreover, for every $\alpha\in\mathcal D_k$,
		\begin{equation}\label{eq:node-derivative}
			\begin{aligned}
				\partial_\alpha r_k(\alpha)
				&=-\frac{\eta(r_k(\alpha))}
				{u_r(r_k(\alpha),\alpha)}\\
				&=-\frac{\mathcal W(r_k(\alpha))}
				{r_k(\alpha)^{n-1}
					u_r(r_k(\alpha),\alpha)^2}<0.
			\end{aligned}
		\end{equation}
	\end{lemma}
	
	\begin{proof}
		Fix $\alpha_*\in\mathcal D_k$ and choose
		$R>r_k(\alpha_*)$ such that $u(\cdot,\alpha_*)$
		has exactly $k$ zeros in $(0,R)$ and
		$u(R,\alpha_*)\ne0$.
		Since all these zeros are simple, we have
		\[
		u_r(r_j(\alpha_*),\alpha_*)\ne0,
		\qquad j=1,\ldots,k.
		\]
		By Lemma~\ref{lem:local-shooting} and the
		implicit function theorem, each of these zeros
		can be continued as a $C^1$ function of $\alpha$
		near $\alpha_*$.
		
		Moreover, by the uniform estimates in
		\eqref{eq:local}, there exists
		$\varepsilon\in(0,r_1(\alpha_*))$ such that
		\[
		u(r,\alpha)>0
		\qquad\text{for }0<r\le\varepsilon
		\]
		whenever $\alpha$ is sufficiently close
		to $\alpha_*$.
		Since
		\[
		u(\cdot,\alpha)\to u(\cdot,\alpha_*)
		\quad\text{in }C^1([\varepsilon,R])
		\quad\text{as }\alpha\to\alpha_*,
		\]
		there are no additional zeros in
		$[\varepsilon,R]$.
		Thus $u(\cdot,\alpha)$ has exactly $k$
		zeros in $(0,R)$ for all $\alpha$ sufficiently
		close to $\alpha_*$.
		It follows that $\mathcal D_k$ is open and
		$r_k\in C^1(\mathcal D_k)$.
		
		\medbreak
		
		For simplicity, write $r_k=r_k(\alpha)$.
		Differentiating the identity
		\[
		u(r_k(\alpha),\alpha)=0
		\]
		with respect to $\alpha$, we obtain
		\[
		\partial_\alpha r_k(\alpha)
		=-\frac{\eta(r_k)}
		{u_r(r_k,\alpha)}.
		\]
		By Proposition~\ref{prop:wronskian}\,\textup{(ii)},
		\[
		\mathcal W(r_k)
		=r_k^{n-1}u_r(r_k,\alpha)\eta(r_k)>0.
		\]
		Consequently,
		\[
		\partial_\alpha r_k(\alpha)
		=-\frac{\mathcal W(r_k)}
		{r_k^{n-1}u_r(r_k,\alpha)^2}<0.
		\]
		This proves \eqref{eq:node-derivative}.
	\end{proof}

	\section{Uniqueness and classification of radial solutions}
	\label{sec:global-shooting}

	Throughout this section, we assume that
	\eqref{eq:range} holds. We first prove Theorem~\ref{thm:main} on the
	uniqueness of bound states in Subsection \ref{sec:uniqueness}. We then give a complete classification of
	solutions to the shooting problem
	\eqref{eq:radial}--\eqref{eq:ivp} and prove
	Theorem~\ref{thm:shooting} in
	Subsection~\ref{sec:shooting-infinity}.
	Finally, we turn to the Dirichlet problem on
	balls and prove Theorem~\ref{thm:dirichlet} in Subsection \ref{sec:global-nodes}.

	\subsection{Uniqueness of bound states}
	\label{sec:uniqueness}
	By Theorem~\ref{thm:ranges} and
	Corollary~\ref{cor:bound-state-shooting},
	the set $\mathcal D_k$ is nonempty for every
	integer $k\ge1$.
	We therefore set
	\begin{equation}\label{eq:shooting-threshold}
		a_{k-1}:=\inf\mathcal D_k,
		\qquad k\ge1.
	\end{equation}
	For convenience, we also set
	$\mathcal D_0:=(0,\infty)$ and $a_{-1}:=0$. By Lemma~\ref{cor:node-monotonicity},
	$\mathcal D_k$ is open for every $k\ge1$.
	We first show that $\mathcal D_k$ is connected. 
	\begin{lemma}\label{lem:node-domain}
		For every integer $k\ge1$, we have
		$a_{k-1}>0$ and
		\begin{equation}\label{eq:node-domain-interval}
			\mathcal D_k=(a_{k-1},\infty).
		\end{equation}
		Moreover,
		\begin{equation}\label{eq:node-left-limit}
			\lim_{\alpha\downarrow a_{k-1}}
			r_k(\alpha)=\infty.
		\end{equation}
	\end{lemma}
	
	\begin{proof}
		Let $(a,b)$ be a connected component
		of $\mathcal D_k$.
		We first show that $$b=\infty.$$ Suppose, to the contrary, that $b<\infty$.
		Since $\mathcal D_i\subseteq\mathcal D_j$
		for $1\le j\le i$, it follows from
		Lemma~\ref{cor:node-monotonicity} that
		each $r_j$, $j=1,\ldots,k$, is strictly
		decreasing on $(a,b)$.
		Hence the limits
		\[
		\ell_j:=\lim_{\alpha\uparrow b}r_j(\alpha),
		\qquad j=1,\ldots,k,
		\]
		exist and are finite. By  \eqref{eq:local},
		there exists $\varepsilon>0$ such that
		\[
		u(r,\alpha)>0
		\qquad\text{for }0<r<\varepsilon
		\]
		whenever $\alpha$ is sufficiently close
		to $b$.
		Consequently,
		\[
		0<\ell_1\le\ell_2\le\cdots\le\ell_k<\infty.
		\]
		By continuous dependence on $\alpha$,
		we have
		\[
		u(\ell_j,b)=0,
		\qquad j=1,\ldots,k.
		\]
		
		We claim that these zeros are distinct.
		Indeed, if $\ell_j=\ell_{j+1}$ for some
		$1\le j<k$, then  
		there exists  $ s_j(\alpha)\in
		(r_j(\alpha),r_{j+1}(\alpha))$
		such that
		\[
		u_r(s_j(\alpha),\alpha)=0.
		\]
		Letting $\alpha\uparrow b$, we obtain
		\[
		u(\ell_j,b)=u_r(\ell_j,b)=0,
		\]
		which is impossible since every zero  of $u(\cdot,b)$ is simple.   Thus
		\[
		0<\ell_1<\ell_2<\cdots<\ell_k<\infty.
		\]
		It follows that $b\in\mathcal D_k$.
		Since $\mathcal D_k$ is open, this contradicts
		the assumption that $(a,b)$ is a connected
		component of $\mathcal D_k$.  Therefore every connected component of
		$\mathcal D_k$ has right endpoint $+\infty$.
		Since distinct connected components are disjoint,
		$\mathcal D_k$ is connected.
		It follows from \eqref{eq:shooting-threshold}
		that
		\[
		\mathcal D_k=(a_{k-1},\infty).
		\]
		By Theorem~\ref{thm:ranges}, there exists
		a positive bound state of \eqref{eq:main}.
		Its shooting parameter is positive and
		does not belong to $\mathcal D_1$.
		Since $\mathcal D_k\subseteq\mathcal D_1$,
		we conclude that $a_{k-1}\ge a_0>0$. Hence, \eqref{eq:node-domain-interval} holds.
		
		\medbreak
		
		It remains to prove \eqref{eq:node-left-limit}. Since $r_k$ is strictly decreasing on $(a_{k-1},\infty)$
		by Lemma~\ref{cor:node-monotonicity}, the limit 
		\[
		\lim_{\alpha\downarrow a_{k-1}}r_k(\alpha)
		\]
		exists in $(0,\infty]$.
		If this limit were finite, the same
		argument as above would show that
		$u(\cdot,a_{k-1})$ has at least $k$ distinct
		positive zeros.
		This would imply $a_{k-1}\in\mathcal D_k$,
		contradicting \eqref{eq:node-domain-interval}.
		Therefore \eqref{eq:node-left-limit} holds.
	\end{proof}

	\begin{lemma}\label{lem:nodal-count}
		The sequence $\{a_k\}_{k\ge0}$ is strictly
		increasing, and the number of nodes of
		$u(\cdot,\alpha)$ is nondecreasing in $\alpha$.
		More precisely,  
		we have
		\begin{equation}\label{eq:nodal-count}
			\mathcal N(u(\cdot,\alpha))=k
			\quad\Longleftrightarrow\quad
			a_{k-1}<\alpha\le a_k,
			\qquad k\ge0.
		\end{equation}
		In particular,
		\begin{equation}\label{eq:threshold-nodes}
			\mathcal N(u(\cdot,a_k))=k
			\qquad\text{for every }k\ge0.
		\end{equation}
	\end{lemma}
	\begin{proof}
		By definition, $\mathcal D_{k+1}\subseteq
		\mathcal D_k$ for every $k\ge0$.
		By Theorem~\ref{thm:ranges}, there exists
		a bound state $u_k$ with exactly $k$ nodes
		and $\alpha_\lambda(u_k)>0$.
		Since
		\[
		\alpha_\lambda(u_k)
		\in\mathcal D_k\setminus\mathcal D_{k+1},
		\]
		we have
		\[
		\mathcal D_{k+1}\subsetneq\mathcal D_k
		\qquad\text{for every }k\ge0.
		\]
		It follows from \eqref{eq:node-domain-interval}
		that
		\[
		0<a_0<a_1<\cdots.
		\] 
		Moreover, since $\mathcal D_i=(a_{i-1},\infty)$,
		for any $0<\alpha<\beta$ we have
		\[
		\alpha\in\mathcal D_i
		\quad\Longrightarrow\quad
		\beta\in\mathcal D_i
		\qquad\text{for every }i\ge1.
		\]
		Consequently,
		\[
		\mathcal N(u(\cdot,\alpha))
		\le\mathcal N(u(\cdot,\beta)).
		\] 
		Finally, for every integer $k\ge0$,
		\[
		\begin{aligned}
			\mathcal N(u(\cdot,\alpha))=k
			&\quad\Longleftrightarrow\quad
			\alpha\in
			\mathcal D_k\setminus\mathcal D_{k+1} \quad\Longleftrightarrow\quad
			a_{k-1}<\alpha\le a_k.
		\end{aligned}
		\]
		This proves \eqref{eq:nodal-count}, and
		\eqref{eq:threshold-nodes} follows by
		taking $\alpha=a_k$.
	\end{proof} 
	
	\vskip0.12in
	\begin{lemma}\label{lem:additional-node}
		Let $\alpha_*>0$ and suppose that
		$u(\cdot,\alpha_*)$ is a bound state of
		\eqref{eq:main} with exactly $k$ nodes.
		Then there exists $\delta>0$ such that
		\begin{equation}\label{eq:additional-node}
			\mathcal N(u(\cdot,\alpha))\ge k+1
			\qquad\text{for all }
			\alpha\in(\alpha_*,\alpha_*+\delta).
		\end{equation}
	\end{lemma}
	
	\begin{proof}
		We adapt the comparison argument on the last nodal interval
		employed by McLeod \cite[Lemma~3(b)]{McLeod1993} for positive
		solutions and by Tang \cite[proof of Lemma~3.1]{Tang} for
		sign-changing solutions. Since the inverse-square potential
		vanishes at infinity, we can carry out the comparison on
		$[R,\infty)$ for sufficiently large $R$.	For convenience, set
		\[
		u_*(r):=(-1)^ku(r,\alpha_*),
		\qquad
		\eta_*(r):=(-1)^k~
		\partial_\alpha u(r,\alpha_*)
		.
		\]
		By Lemmas~\ref{lem:infinity} and
		\ref{lem:variation-infinity},  	we may choose $R>0$ sufficiently large such that 
		\[
		u_*(r)>0,\qquad
		\eta_*(r)<0,\qquad
		(\eta_*)_r(r)<0 	\qquad\text{for all }r\ge R,
		\]
		and 	\begin{equation}\label{eq:tail-comparison}
			1-\frac{\lambda}{r^2}
			-pu_*(r)^{p-1}\ge\frac12
			\qquad\text{for all }r\ge R.
		\end{equation} 
		For $\alpha>\alpha_*$, set
		\[
		\widetilde u(r):=(-1)^ku(r,\alpha).
		\]
		By Lemma~\ref{lem:local-shooting}, we have 
		\[
		\begin{aligned}
			\widetilde u(R)
			&=u_*(R)+(\alpha-\alpha_*)\eta_*(R)
			+o(\alpha-\alpha_*),\\
			\widetilde u_r(R)
			&=(u_*)_r(R)+(\alpha-\alpha_*)(\eta_*)_r(R)
			+o(\alpha-\alpha_*), 	\qquad\text{ as }~\alpha\downarrow\alpha_*.
		\end{aligned}
		\]
		Since $u_*(R)>0$, $\eta_*(R)<0$ and
		$(\eta_*)_r(R)<0$, there exists $\delta>0$
		such that
		\begin{equation}\label{eq:tail-initial-order}
			0<\widetilde u(R)<u_*(R),\qquad
			\widetilde u_r(R)<(u_*)_r(R) 	\qquad\text{for all }\alpha\in(\alpha_*,\alpha_*+\delta).
		\end{equation}
		Moreover, since every zero  of 	$u(\cdot,\alpha_*)$ is simple,  by continuous dependence on $\alpha$,
		we may assume, after decreasing $\delta$
		if necessary, that $\widetilde u$ has at least
		$k$ zeros in $(0,R)$.
		It therefore suffices to show that
		$\widetilde u$ has a zero in $(R,\infty)$.
		
		\medbreak
		
		Suppose, to the contrary, that
		$\widetilde u(r)>0$ for all $r\ge R$.
		Set
		\[
		w(r):=u_*(r)-\widetilde u(r).
		\]
		By \eqref{eq:tail-initial-order}, we have $
		w(R)>0$  and   $w_r(R)>0$. 
		Since both $u_*$ and $\widetilde u$ satisfy
		\eqref{eq:radial}, we obtain
		\begin{equation}\label{eq:difference-tail}
			(r^{n-1}w_r)_r
			=r^{n-1}
			\left[
			\left(1-\frac{\lambda}{r^2}\right)w
			-(u_*^p-\widetilde u^p)
			\right].
		\end{equation} 
		As long as $w>0$, we have
		$0<\widetilde u<u_*$.
		By the mean value theorem,
		\[
		u_*^p-\widetilde u^p
		\le pu_*^{p-1}(u_*-\widetilde u)
		=pu_*^{p-1}w.
		\]
		Thus, by \eqref{eq:tail-comparison} and
		\eqref{eq:difference-tail}, we obtain
		\[
		\begin{aligned}
			(r^{n-1}w_r)_r
			&\ge r^{n-1}
			\left(
			1-\frac{\lambda}{r^2}
			-pu_*^{p-1}
			\right)w \ge\frac12r^{n-1}w>0.
		\end{aligned}
		\]
		Since $w_r(R)>0$, it follows that
		\[
		r^{n-1}w_r(r)\ge R^{n-1}w_r(R)>0
		\]
		as long as $w>0$.
		Consequently, $w$ is strictly increasing
		and cannot vanish.
		Thus
		\[
		0<w(R)\le w(r)<u_*(r)
		\qquad\text{for all }r\ge R,
		\]
		which contradicts $u_*(r)\to0$ as
		$r\to\infty$.	Therefore, $\widetilde u$ has at least
		one zero in $(R,\infty)$.
		This proves \eqref{eq:additional-node}.
	\end{proof}
	We are now ready to prove Theorem~\ref{thm:main}.
	
	\begin{proof}[\bf Proof of Theorem~\ref{thm:main}]
		Fix an integer $k\ge0$.
		By Theorem~\ref{thm:ranges} and
		Corollary~\ref{cor:bound-state-shooting},
		there exists a bound state $u(\cdot,\alpha_*)$
		with exactly $k$ nodes and $\alpha_*>0$. 
		
		We claim that $\alpha_*=a_k$.
		Indeed, by \eqref{eq:nodal-count}, we have
		\[
		a_{k-1}<\alpha_*\le a_k.
		\]
		If $\alpha_*<a_k$, then
		\eqref{eq:nodal-count} implies that
		\[
		\mathcal N(u(\cdot,\alpha))=k
		\]
		for all $\alpha>\alpha_*$ sufficiently
		close to $\alpha_*$.
		This contradicts Lemma~\ref{lem:additional-node}.
		Hence $\alpha_*=a_k$ and  the claim is true.

		Thus every bound state with exactly $k$ nodes
		and positive shooting parameter corresponds
		to the same shooting parameter $a_k$.
		By uniqueness for the initial value problem
		\eqref{eq:radial}--\eqref{eq:ivp},
		such a bound state is unique.
		We denote it by
		\begin{equation}\label{eq:unique-bound-state}
			u_{k,\lambda}(r):=u(r,a_k).
		\end{equation}
		In particular, $u_{0,\lambda}$ is a  positive bound state. 	Finally, since \eqref{eq:main} is invariant
		under the change of sign $u\mapsto-u$,
		the set of all bound states is precisely
		\[
		\{\pm u_{k,\lambda}:k=0,1,2,\ldots\}.
		\]
		This completes the proof.
	\end{proof}
	
	\subsection{Classification of shooting solutions}
	\label{sec:shooting-infinity}
	By \eqref{eq:unique-bound-state} and
	\eqref{eq:ivp}, we have
	\begin{equation}\label{eq:threshold-identification}
		\alpha_k(\lambda)
		=\alpha_\lambda(u_{k,\lambda})
		=\lim_{r\downarrow0}r^\sigma u(r,a_k)
		=a_k,
		\qquad k\ge0.
	\end{equation}
	It follows from \eqref{eq:nodal-count} that the solution
	$u(\cdot,\alpha)$ has exactly $k$ nodes
	for every $\alpha\in(a_{k-1},a_k]$.
	Then by Theorem~\ref{thm:main}, $u(\cdot,\alpha)$ is a bound
	state if and only if $\alpha=a_k$.
	\vskip0.12in 
	We now investigate the asymptotic behavior
	of the remaining shooting solutions.
	More precisely, we shall show that every
	shooting solution has only finitely many
	nodes and that
	\[
	\lim_{r\to\infty}
	(u(r,\alpha),u_r(r,\alpha))
	=((-1)^k,0)
	\qquad\text{for }a_{k-1}<\alpha<a_k.
	\]
	Consider the  energy function associated with \eqref{eq:radial}--\eqref{eq:ivp}
	\begin{equation}\label{eq:radial-energy}
		H_0(r,\alpha)
		:=\frac{u_r^2}{2}
		+\frac{\lambda}{2r^2}u^2+F(u),
	\end{equation}
	where $u=u(r,\alpha)$, and 
	\begin{equation}\label{eq:potential-F}
		F(s):=\frac{|s|^{p+1}}{p+1}-\frac{s^2}{2}.
	\end{equation} By \eqref{eq:radial}, we have
	\begin{equation}\label{eq:radial-energy-derivative}
		(H_0)_r
		=-\frac{n-1}{r}u_r^2
		-\frac{\lambda}{r^3}u^2.
	\end{equation}For $\lambda=0$ this is  exactly the energy   identity
	in the proof of \cite[Proposition~2.1(i)]{Tang}.
	Although $H_0$ need not be monotone when
	$\lambda<0$, the following lemma shows that
	it has a finite limit at infinity.
	
	\begin{lemma}\label{lem:energy-limit}
		Let $\alpha>0$ and $r_0>0$.
		Then the following assertions hold.
		\begin{enumerate}
			\item[(i)]
			Both $u$ and $u_r$ are bounded on
			$[r_0,\infty)$, uniformly for $\alpha$
			in compact subsets of $(0,\infty)$.
			
			\item[(ii)]
			The limit
			\begin{equation}\label{eq:radial-energy-limit}
				H_\infty(\alpha)
				:=\lim_{r\to\infty}H_0(r,\alpha)
			\end{equation}
			exists and is finite.
			Moreover,
			\begin{equation}\label{eq:radial-dissipation}
				\int_{r_0}^\infty
				\frac{u_r^2}{r}\,\dd r<\infty.
			\end{equation}
		\end{enumerate}
	\end{lemma}
	
	\begin{proof}
		\emph{(i)}
		For simplicity, write $u=u(r,\alpha)$
		and $H_0=H_0(r,\alpha)$.
		For $r\ge r_0$, we have
		\[
		\begin{aligned}
			H_0
			&=\frac{u_r^2}{2}
			-\frac12\left(1-\frac{\lambda}{r^2}\right)u^2
			+\frac{|u|^{p+1}}{p+1}\\
			&\ge\frac{u_r^2}{2}
			-\frac12\left(1+\frac{|\lambda|}{r_0^2}\right)u^2
			+\frac{|u|^{p+1}}{p+1}.
		\end{aligned}
		\]
		Since $p>1$, the function
		\[
		s\mapsto\frac{|s|^{p+1}}{p+1}
		-\frac12\left(2+\frac{|\lambda|}{r_0^2}\right)s^2
		\]
		is bounded from below on $\R$.
		Hence there exists a constant $C>0$,
		independent of $\alpha$, such that
		\[
		H_0+C \ge\frac12(u_r^2+u^2)
		\qquad\text{for all }r\ge r_0.
		\]
		It follows from
		\eqref{eq:radial-energy-derivative} that
		\[
		(H_0)_r
		\le\frac{|\lambda|}{r^3}u^2
		\le\frac{2|\lambda|}{r^3}(H_0+C ).
		\]
		By Gronwall's inequality, we obtain
		\[
		\begin{aligned}
			H_0(r,\alpha)+C 
			&\le\big(H_0(r_0,\alpha)+C \big)
			\exp\left(
			2|\lambda|\int_{r_0}^r
			\frac{\dd s}{s^3}
			\right)\\
			&\le\big(H_0(r_0,\alpha)+C \big)
			\exp\left(\frac{|\lambda|}{r_0^2}\right)
		\end{aligned}
		\]
		for all $r\ge r_0$.
		Thus both $u$ and $u_r$ are bounded
		on $[r_0,\infty)$.
		Since $H_0(r_0,\alpha)$ depends continuously
		on $\alpha$, these bounds are uniform for
		$\alpha$ in compact subsets of $(0,\infty)$.
		
		\medbreak
		
		\emph{(ii)}  
		Integrating \eqref{eq:radial-energy-derivative}
		from $r_0$ to $r$, we obtain
		\begin{equation}\label{eq:energy-integral}
			H_0(r,\alpha)+(n-1)\int_{r_0}^r
			\frac{u_s^2}{s}\,\dd s
			=H_0(r_0,\alpha)
			-\lambda\int_{r_0}^r
			\frac{u^2}{s^3}\,\dd s.
		\end{equation}
		By part~\textup{(i)}, both $u$ and $u_r$ are bounded on $[r_0,\infty)$. Hence $H_0$ is bounded on this interval and
		\[
		\int_{r_0}^\infty\frac{u^2}{r^3}\,\dd r<\infty.
		\]
		It follows from \eqref{eq:energy-integral}
		that the nondecreasing function
		\[
		r\mapsto\int_{r_0}^r\frac{u_s^2}{s}\,\dd s
		\]
		is bounded from above and hence has a finite limit as $r\to\infty$.
		This proves \eqref{eq:radial-dissipation}. Passing to the
		limit in \eqref{eq:energy-integral}, we obtain
		\eqref{eq:radial-energy-limit}.     This completes the proof. 	 
	\end{proof}
	We next determine the possible values of
	$H_\infty(\alpha)$.
	Recall that the function $F$ defined in
	\eqref{eq:potential-F} attains its global
	minimum at $s=\pm1$, with
	\[
	F(\pm1)=-\frac{p-1}{2(p+1)}.
	\]

	\begin{lemma}\label{lem:energy-values}
		For every $\alpha>0$, we have
		\begin{equation}\label{eq:energy-values}
			H_\infty(\alpha)\in
			\left\{0,-\frac{p-1}{2(p+1)}\right\}.
		\end{equation}
		Moreover, if $H_\infty(\alpha)<0$, then
		$u(\cdot,\alpha)$ has only finitely many
		nodes and
		\begin{equation}\label{eq:nonzero-limit}
			\lim_{r\to\infty}u(r,\alpha)=(-1)^k,
			\qquad
			\lim_{r\to\infty}u_r(r,\alpha)=0,
		\end{equation}
		where $k=\mathcal N(u(\cdot,\alpha))$.
	\end{lemma}\begin{proof}
		For simplicity, write $u=u(r,\alpha)$.
		We first show that there exists a sequence
		$r_j\to\infty$ such that
		\begin{equation}\label{eq:small-dissipation}
			\lim_{j\to\infty}
			\int_{r_j}^{r_j+1}u_r^2\,\dd r=0.
		\end{equation}
		Otherwise, there exist $\varepsilon>0$
		and $R_0>0$ such that
		\[
		\int_R^{R+1}u_r^2\,\dd r\ge\varepsilon
		\qquad\text{for all }R\ge R_0.
		\]
		Consequently,
		\[
		\begin{aligned}
			\int_{R_0}^\infty\frac{u_r^2}{r}\,\dd r
			&\ge\sum_{j=0}^\infty
			\frac1{R_0+j+1}
			\int_{R_0+j}^{R_0+j+1}u_r^2\,\dd r \ge\varepsilon\sum_{j=0}^\infty
			\frac1{R_0+j+1}=\infty,
		\end{aligned}
		\]
		contradicting \eqref{eq:radial-dissipation}.
		This proves \eqref{eq:small-dissipation}.
		
		\medbreak
		Since $\{u(r_j)\}$ is bounded by
		Lemma~\ref{lem:energy-limit}\,\textup{(i)},
		we may assume, after passing to a subsequence,
		that $u(r_j)\to\ell$ for some $\ell\in\R$.
		By the Cauchy--Schwarz inequality and
		\eqref{eq:small-dissipation}, we have
		\[
		\begin{aligned}
			\sup_{r_j\le r\le r_j+1}|u(r)-\ell|
			&\le |u(r_j)-\ell|
			+\int_{r_j}^{r_j+1}|u_r|\,\dd r\\
			&\le |u(r_j)-\ell|
			+\left(
			\int_{r_j}^{r_j+1}u_r^2\,\dd r
			\right)^{1/2}\to0 \qquad \text{ as } j \to \infty.
		\end{aligned}
		\]Moreover, by \eqref{eq:radial} and
		Lemma~\ref{lem:energy-limit}\,\textup{(i)},
		$u_{rr}$ is bounded on $[1,\infty)$. Then 
		\[
		\begin{aligned}
			\sup_{r_j\le r\le r_j+1}u_r(r)^2
			&\le\int_{r_j}^{r_j+1}u_r^2\,\dd r
			+2\int_{r_j}^{r_j+1}|u_ru_{rr}|\,\dd r\\
			&\le\int_{r_j}^{r_j+1}u_r^2\,\dd r
			+2C\left(
			\int_{r_j}^{r_j+1}u_r^2\,\dd r
			\right)^{1/2}\to0\qquad \text{ as } j \to \infty.
		\end{aligned}
		\]
		Consequently,
		\begin{equation}\label{eq:uniform-convergence}
			\sup_{r_j\le r\le r_j+1}
			\big(|u(r)-\ell|+|u_r(r)|\big)\to0
			\qquad\text{as }j\to\infty.
		\end{equation} 
		Integrating \eqref{eq:radial} over
		$[r_j,r_j+1]$ and using Lemma~\ref{lem:energy-limit}\,\textup{(i)}, we obtain
		\[
		u_r(r_j+1)-u_r(r_j)
		+\int_{r_j}^{r_j+1}
		\big(|u|^{p-1}u-u\big)\,\dd r
		=O(r_j^{-1}).
		\]
		Letting $j\to\infty$ and using
		\eqref{eq:uniform-convergence}, we have
		\[
		|\ell|^{p-1}\ell-\ell=0,
		\]
		and hence $\ell\in\{0,\pm1\}$.
		It follows from \eqref{eq:radial-energy} that
		\[
		H_\infty(\alpha)
		=\lim_{j\to\infty}H_0(r_j,\alpha)
		=F(\ell)
		\in\left\{0,-\frac{p-1}{2(p+1)}\right\}.
		\]
		This proves \eqref{eq:energy-values}.
		
		\medbreak
		
		Suppose now that $H_\infty(\alpha)<0$.
		By \eqref{eq:energy-values}, we have
		$H_\infty(\alpha)=F(1)$.
		Since $u$ is bounded, we deduce from
		\eqref{eq:radial-energy} that
		\[
		\frac{u_r^2}{2}+F(u)-F(1)\to0
		\qquad\text{as }r\to\infty.
		\]
		Since $F(s)\ge F(1)$ for all $s\in\R$,
		with equality if and only if $s=\pm1$,
		we conclude that
		\[
		u_r(r)\to0,\qquad |u(r)|\to1
		\qquad\text{as }r\to\infty.
		\]
		In particular, $u$ has a fixed sign
		for all sufficiently large $r$.  Recall that $u$ is positive near the origin
		and all its positive zeros are simple.
		Thus $u$ has only finitely many nodes.
		Since $u$ changes sign at each node,
		we obtain
		\[
		\lim_{r\to\infty}u(r,\alpha)=(-1)^k,
		\qquad k=\mathcal N(u(\cdot,\alpha)).
		\]
		This proves \eqref{eq:nonzero-limit}.
	\end{proof}It remains to consider the case
	$H_\infty(\alpha)=0$.
	The following lemma gives an energy
	characterization of bound states.
	
	\begin{lemma}\label{lem:zero-energy}
		Let $\alpha>0$.
		Then $u(\cdot,\alpha)$ is a bound state of
		\eqref{eq:main} if and only if
		\begin{equation}\label{eq:zero-energy}
			H_\infty(\alpha)=0.
		\end{equation}
	\end{lemma}
	
	\begin{proof}
		For simplicity, write $u=u(r,\alpha)$
		and $H_0=H_0(r,\alpha)$.
		If $u$ is a bound state, then
		\eqref{eq:zero-energy} follows directly from
		\eqref{eq:bound-state-decay} and
		\eqref{eq:radial-energy}.
		
		Conversely, suppose that $H_\infty(\alpha)=0$.
		Integrating \eqref{eq:radial-energy-derivative}
		from $r$ to $\infty$, we obtain
		\[
		H_0(r)
		=(n-1)\int_r^\infty\frac{u_s^2}{s}\,\dd s
		+\lambda\int_r^\infty\frac{u^2}{s^3}\,\dd s.
		\]
		Since $u$ is bounded on $[1,\infty)$ by
		Lemma~\ref{lem:energy-limit}\,\textup{(i)},
		it follows that
		\begin{equation}\label{eq:energy-lower}
			H_0(r)
			\ge-|\lambda|\int_r^\infty
			\frac{u^2}{s^3}\,\dd s
			\ge-\frac{C}{r^2},
			\qquad r\ge1.
		\end{equation}
		
		\medbreak
		
		We first show that
		\begin{equation}\label{eq:zero-energy-decay}
			\lim_{r\to\infty}u(r)
			=\lim_{r\to\infty}u_r(r)=0.
		\end{equation}
		For this purpose, we introduce the auxiliary
		function
		\begin{equation}\label{eq:auxiliary-G}
			G(r):=rH_0(r)+\frac12uu_r.
		\end{equation}
		By \eqref{eq:energy-lower} and Lemma \ref{lem:energy-limit} (i), we have
		\begin{equation}\label{eq1}
			G(r)\ge-C\qquad\text{for all }r\ge1.
		\end{equation}
		Differentiating \eqref{eq:auxiliary-G}
		and using \eqref{eq:radial} and
		\eqref{eq:radial-energy-derivative},
		we obtain
		\begin{equation}\label{eq:G-derivative}
			\begin{aligned}
				G_r
				&=H_0+r(H_0)_r
				+\frac12u_r^2+\frac12uu_{rr}\\
				&=-(n-2)u_r^2
				-\frac{p-1}{2(p+1)}|u|^{p+1} -\frac{n-1}{2r}uu_r
				-\frac{\lambda}{r^2}u^2.
			\end{aligned}
		\end{equation}
		Since $n\ge3$, by  Young's inequality, we have 
		\[
		\frac{n-1}{2r}|uu_r|
		\le\frac{n-2}{2}u_r^2+\frac{C}{r^2}u^2.
		\]
		By using Lemma \ref{lem:energy-limit} (i),
		we deduce from \eqref{eq:G-derivative} that
		\[
		G_r
		\le-\frac{n-2}{2}u_r^2
		-\frac{p-1}{2(p+1)}|u|^{p+1}
		+\frac{C}{r^2}.
		\]
		Integrating from $1$ to $R$ and using \eqref{eq1}, we obtain
		\[
		\begin{aligned}
			&\frac{n-2}{2}\int_1^R u_r^2\,\dd r
			+\frac{p-1}{2(p+1)}
			\int_1^R|u|^{p+1}\,\dd r  \le G(1)-G(R)
			+C\int_1^R\frac{\dd r}{r^2}\le C.
		\end{aligned}
		\]
		Letting $R\to\infty$, we find that
		\begin{equation}\label{eq:zero-energy-integrability}
			\int_1^\infty
			\big(u_r^2+|u|^{p+1}\big)\,\dd r<\infty.
		\end{equation} Since $u_r$ is bounded on $[1,\infty)$,
		$u$ is uniformly continuous there.
		It follows from \eqref{eq:zero-energy-integrability}
		that $u(r)\to0$ as $r\to\infty$.
		Since $H_\infty(\alpha)=0$, we further deduce
		from \eqref{eq:radial-energy} that
		$u_r(r)\to0$ as $r\to\infty$.
		This proves \eqref{eq:zero-energy-decay}.
		\medbreak
		It remains to show that $u\in H$.
		By \eqref{eq:zero-energy-decay} and
		Lemma~\ref{lem:infinity}, we have
		\[
		\int_1^\infty
		(u_r^2+u^2)r^{n-1}\,\dd r<\infty.
		\]
		Moreover, by \eqref{eq:local} and
		$n-2-2\sigma=2\nu>0$, we obtain
		\[
		\int_0^1(u_r^2+u^2)r^{n-1}\,\dd r
		\le C\int_0^1r^{2\nu-1}\,\dd r<\infty.
		\]
		Thus $u\in H$, and $u$ is a bound state. This completes the proof.
	\end{proof}

	We are now ready to complete the classification of shooting solutions and prove Theorem~\ref{thm:shooting}.
	
	\begin{proof}[\bf Proof of Theorem~\ref{thm:shooting}]
		The existence and uniqueness of the global
		shooting solution follow from
		Lemmas~\ref{lem:local-shooting} and
		\ref{lem:global-shooting}.
		Statements~\textup{(i)} and~\textup{(ii)}
		follow from Theorem~\ref{thm:main} and
		\eqref{eq:threshold-identification}.
		
		We next show that every shooting solution
		has only finitely many nodes.
		By Lemma~\ref{lem:energy-values}, either
		$H_\infty(\alpha)<0$ or
		$H_\infty(\alpha)=0$.
		In the former case, the conclusion follows
		from Lemma~\ref{lem:energy-values}.
		In the latter case, it follows from
		Lemmas~\ref{lem:zero-energy} and
		\ref{lem:infinity}.
		
		We claim that
		\[
		\lim_{k\to\infty}a_k=\infty.
		\]
		Indeed, since $\{a_k\}_{k\ge0}$ is strictly
		increasing, it suffices to show that it
		is unbounded.
		Suppose, to the contrary, that
		\[
		a_k\to a_*<\infty
		\qquad\text{as }k\to\infty.
		\]
		Then $a_*>a_k$ for every $k\ge0$.
		By \eqref{eq:node-domain-interval}, we have
		\[
		a_*\in\mathcal D_{k+1}
		\qquad\text{for every }k\ge0.
		\]
		Thus $u(\cdot,a_*)$ has infinitely many
		nodes,  which is impossible since every shooting solution
		has only finitely many nodes.
		Together with \eqref{eq:threshold-identification},
		this proves \eqref{eq:order}.
		
		Finally, suppose that
		$a_{k-1}<\alpha<a_k$ for some $k\ge0$.
		By \eqref{eq:nodal-count}, we have
		\[
		\mathcal N(u(\cdot,\alpha))=k.
		\]
		Since $\alpha\ne a_k$, it follows from
		Theorem~\ref{thm:main} and
		\eqref{eq:threshold-identification} that
		$u(\cdot,\alpha)$ is not a bound state.
		Hence, by Lemmas~\ref{lem:zero-energy}
		and~\ref{lem:energy-values},
		\[
		H_\infty(\alpha)
		=-\frac{p-1}{2(p+1)}<0.
		\]
		It follows from \eqref{eq:nonzero-limit}
		that
		\[
		\lim_{r\to\infty}
		(u(r,\alpha),u_r(r,\alpha))
		=((-1)^k,0).
		\]
		In particular, if $k=0$, then
		$u(r,\alpha)>0$ for all $r>0$.
		This proves statements~\textup{(iii)}
		and~\textup{(iv)} and completes the proof.
	\end{proof}

	\subsection{Uniqueness for the Dirichlet problem on balls}
	\label{sec:global-nodes}
	
	Having established the classification of shooting solutions,
	we now turn to the Dirichlet problem \eqref{eq:dirichlet}. 
	\begin{proof}[\bf Proof of Theorem~\ref{thm:dirichlet}]
		Fix $R>0$ and an integer $k\ge0$.
		We first prove existence by adapting the variational
		construction in Section~\ref{sec:exitencenode} to the interval
		$(-\infty,t_R)$, where $t_R:=\log R$.

		For $k=0$, taking $I=(-\infty,t_R)$ in
		Lemma~\ref{lem:interval-solution}, we obtain
		a positive solution $y$ of \eqref{eq:allEF}
		on $(-\infty,t_R)$ with $y(t_R)=0$.
		For $k\ge1$, we follow the proof of
		Theorem~\ref{thm:ranges} with the right
		endpoint fixed at $t_R$.
		More precisely, we minimize
		\[
		\sum_{j=0}^k c(I_j),
		\qquad I_j=(t_j,t_{j+1}),
		\]
		over all partitions
		\[
		-\infty=t_0<t_1<\cdots<t_k<t_{k+1}=t_R.
		\]
		The compactness argument in the proof of
		Theorem~\ref{thm:ranges} shows that the minimum is attained.
		
		Let $\{t_j\}_{j=1}^k$ be a minimizing partition
		and let $f_j=f_{I_j}$ be the positive solution
		given by Lemma~\ref{lem:interval-solution}
		on $I_j$ with $j=0,\ldots,k$.
		By varying only the interior points
		$t_1,\ldots,t_k$ and keeping $t_R$ fixed,
		the argument leading to \eqref{eq:matching}
		gives
		\[
		(f_{j-1})_t(t_j^-)=-(f_j)_t(t_j^+),
		\qquad j=1,\ldots,k.
		\]
		Hence the function
		\[
		y(t):=\sum_{j=0}^k(-1)^j f_j(t)
		\]
		is of class $C^1$ on $(-\infty,t_R)$ and
		satisfies \eqref{eq:allEF} there.
		Moreover, $y$ has exactly $k$ zeros in
		$(-\infty,t_R)$ and vanishes at $t_R$.
		
		\medbreak
		Thus,	for every $k\ge0$, by extending $y$ by zero to
		$[t_R,\infty)$, we obtain  a function in $X_\nu$.
		By \eqref{s3}, the function
		\[
		u(r):=r^{-h}y(\log r)
		\]
		belongs to $H$ and vanishes for $r\ge R$.
		By the characterization of $H^1_0$ by zero extension
		\cite[Proposition~9.18]{Brezis}, we have $u|_{B_R}\in H^1_0(B_R)$.
		As in the proof of Theorem~\ref{thm:ranges}, density and spherical
		averaging show that this restriction is a radial weak solution
		of \eqref{eq:dirichlet} with exactly $k$ interior nodes.
		
		\medbreak
		
		We next prove uniqueness. Let $u$ be a nontrivial radial solution of
		\eqref{eq:dirichlet} in $H^1_0(B_R)$ with
		exactly $k$ interior nodes.
		Since the proof of Lemma~\ref{lem:origin}
		uses only the equation and the finite energy
		of $u$ near the origin, the same argument
		applies here.
		Thus, after changing the sign of $u$ if
		necessary, we have
		\[
		\alpha:=\lim_{r\downarrow0}r^\sigma u(r)>0.
		\]
		Recall that $	u(r,\alpha)=r^{-\sigma}v(r,\alpha)$, 
		where $v(r,\alpha)$ is the unique local
		solution of \eqref{eq:weighted-radial}
		with $\lim_{r\downarrow0}v(r,\alpha)=\alpha$.
		Since $r^\sigma u(r)$ also satisfies
		\eqref{eq:weighted-radial} and tends to
		$\alpha$ as $r\downarrow0$, it follows from
		Lemma~\ref{lem:local-shooting} that
		\[
		u(r)=u(r,\alpha)
		\]
		for all sufficiently small $r>0$.
		By uniqueness for the initial value problem
		away from the origin,  we obtain
		\[
		u(r)=u(r,\alpha)
		\qquad\text{for all }0<r\le R.
		\] 
		Since $u$ has exactly $k$ zeros in $(0,R)$
		and $u(R)=0$, it follows that
		\begin{equation}\label{eq:dirichlet-node}
			r_{k+1}(\alpha)=R.
		\end{equation}
		By Lemmas~\ref{lem:node-domain}
		and~\ref{cor:node-monotonicity},
		$r_{k+1}$ is strictly decreasing on
		\[
		\mathcal D_{k+1}=(a_k,\infty).
		\]
		Hence \eqref{eq:dirichlet-node} admits
		at most one solution $\alpha>0$.
		Since $u(r,\alpha)$ is uniquely determined
		by $\alpha$, we conclude that $u$ is unique
		up to a change of sign.
		This completes the proof. 
	\end{proof}

	\medbreak
	\section{Qualitative and asymptotic properties of shooting solutions}
	\label{sec:oscillation}
	Having established the uniqueness of bound states
	and the classification of shooting solutions, we
	now study some qualitative properties of these
	solutions.
	We assume that
	\eqref{eq:range} holds  throughout this section except when proving Corollary \ref{cor:free-growth} for $n=2$. We take $\alpha>0$.
	\medbreak
	
	By Theorem~\ref{thm:shooting}, every shooting 
	solution has only finitely many positive zeros.  
	We first study the dependence of the zeros
	of shooting solutions on $\alpha$,
	and prove Corollary~\ref{cor:node-map} in
	Subsection~\ref{sec:nodal-radii}.
	We then investigate the asymptotic behavior of solutions at infinity and prove Theorem~\ref{thm:oscillations} and
	Corollary~\ref{cor:intersection} in
	Subsection~\ref{sec:osc-profile}.
	Finally, in Subsection~\ref{sec:growth},
	we determine the asymptotic growth of the
	shooting coefficients $\alpha_k(\lambda)$
	as $k\to\infty$ and prove
	Theorem~\ref{thm:shoot-asymptotic} and Corollary~\ref{cor:free-growth}.
	
	\subsection{Dependence of the zeros on the shooting parameter}
	\label{sec:nodal-radii}
	
	Recall that $r_k(\alpha)$ denotes the $k$th
	positive zero of $u(\cdot,\alpha)$ whenever
	it exists.
	By Lemmas~\ref{lem:node-domain} and
	\ref{cor:node-monotonicity}, $r_k$ is of
	class $C^1$ and strictly decreasing on
	$(\alpha_{k-1},\infty)$.
	Moreover,
	\[
	\lim_{\alpha\downarrow\alpha_{k-1}}
	r_k(\alpha)=\infty.
	\]
	In the free case, Tang \cite[proof of Theorem~1]{Tang}
	uses the monotonicity and range of the nodal radii to
	prove uniqueness on balls. Here we use existence on balls
	to prove surjectivity of $r_k$. We then estimate the rate
	at which $r_k(\alpha)$ tends to infinity as
	$\alpha\downarrow\alpha_{k-1}$.

	\begin{proof}[\bf Proof of Corollary~\ref{cor:node-map}]
		Fix an integer $k\ge0$.
		By Theorem~\ref{thm:dirichlet}, for every
		$R>0$, there exists a radial solution of
		\eqref{eq:dirichlet} with exactly $k$
		interior nodes.
		Thus, by \eqref{eq:dirichlet-node}, there
		exists $\alpha>\alpha_k$ such that
		\[
		r_{k+1}(\alpha)=R.
		\]
		Hence the map
		\[
		r_{k+1}\colon(\alpha_k,\infty)
		\longrightarrow(0,\infty)
		\]
		is surjective.
		Since $r_{k+1}$ is of class $C^1$ and
		$\partial_\alpha r_{k+1}<0$, the inverse
		function theorem implies that $r_{k+1}$
		is a $C^1$ diffeomorphism.
		
		\medbreak
		It remains to prove \eqref{eq:node-asym-intro} with $i=k+1$. 
		For $\alpha>\alpha_k$, 
		by \eqref{eq:node-left-limit}, we have
		\[
		r_{k+1}(\alpha)\to\infty
		\qquad\text{as }\alpha\downarrow\alpha_k.
		\] 
		To estimate $r_{k+1}(\alpha)$, we compare
		the shooting solution $u(\cdot,\alpha)$
		with the bound state $u(\cdot,\alpha_k)$.
		For convenience, write
		\[
		u_*(r):=(-1)^k u(r,\alpha_k),\qquad
		\widetilde u(r):=(-1)^k u(r,\alpha).
		\]
		Since $u(\cdot,\alpha_k)$ has exactly $k$
		nodes and is positive near the origin,
		$u_*$ is positive for all sufficiently large $r$.
		By Lemma~\ref{lem:infinity}, there exists
		a constant $C_*>0$ such that
		\begin{equation}\label{eq:node-asym-decay}
			r^{(n-1)/2}u_*(r)\sim C_*e^{-r}
			\qquad\text{as }r\to\infty.
		\end{equation}
		Set
		\[
		h_{\delta_0}(r):=
		\frac{r^{(n-1)/2}}{\delta_0}
		\big(u_*(r)-\widetilde u(r)\big) \qquad \text{ with }~~\delta_0:=\alpha-\alpha_k.
		\]
		By Lemma~\ref{lem:local-shooting} and the $C^1$ dependence of solutions on
		the initial data away from the origin  \cite[Section~2.4]{Teschl},
		we have 
		\begin{equation}\label{eq:node-variation-limit}
			h_{\delta_0}\longrightarrow
			(-1)^{k+1}r^{(n-1)/2}
			\partial_\alpha u(r,\alpha_k)
			\qquad\text{in }C^1_{\mathrm{loc}}(0,\infty) \qquad\text{as }\alpha\downarrow\alpha_k.
		\end{equation} By Lemma~\ref{lem:variation-infinity},
		the limiting function in
		\eqref{eq:node-variation-limit} and its
		derivative are positive for all sufficiently
		large $r$.
		We may therefore fix $R_*>0$ sufficiently
		large so that 
		\begin{equation}
			u_*(r)>0, \quad \text{ for all }r\ge R_*,
		\end{equation}
		both $h_{\delta_0}(R_*)$ and
		$h_{\delta_0}'(R_*)$ converge to positive
		limits as $\alpha\downarrow\alpha_k$, and
		\begin{equation}\label{eq:node-q}
			q_*(r):=\frac{|\nu^2-1/4|}{r^2}
			+p u_*(r)^{p-1}\le\frac12
			\qquad\text{for all }r\ge R_*.
		\end{equation}
		By \eqref{eq:node-left-limit}, for all
		$\alpha>\alpha_k$ sufficiently close to
		$\alpha_k$, the function $\widetilde u$
		has exactly $k$ zeros in $(0,R_*)$ and
		$r_{k+1}(\alpha)>R_*$.
		Consequently,
		\[
		\widetilde u(r)>0
		\qquad\text{for }R_*\le r<r_{k+1}(\alpha),
		\qquad
		\widetilde u(r_{k+1}(\alpha))=0.
		\]
		
		\medbreak
		
		We next estimate $h_{\delta_0}$ on
		$[R_*,r_{k+1}(\alpha)]$.
		By \eqref{eq:radial}, we have
		\begin{equation}\label{eq:node-h-equation}
			h_{\delta_0}''-h_{\delta_0}
			=\frac{\nu^2-1/4}{r^2}h_{\delta_0}
			-\frac{r^{(n-1)/2}}{\delta_0}
			(u_*^p-\widetilde u^p).
		\end{equation}
		Observe that 
		$0\le\widetilde u<u_*$ whenever $h_{\delta_0}>0$.
		By the mean value theorem,
		\[
		0\le u_*^p-\widetilde u^p
		\le p u_*^{p-1}(u_*-\widetilde u).
		\]
		It follows from \eqref{eq:node-q} and
		\eqref{eq:node-h-equation} that
		\begin{equation}\label{eq:node-h-estimate}
			|h_{\delta_0}''-h_{\delta_0}|
			\le q_*(r)h_{\delta_0}
			\le\frac12h_{\delta_0}.
		\end{equation}
		In particular,
		\[
		h_{\delta_0}''\ge\frac12h_{\delta_0}>0
		\]
		as long as $h_{\delta_0}>0$.
		Since $h_{\delta_0}(R_*)>0$ and
		$h_{\delta_0}'(R_*)>0$, it follows that
		$h_{\delta_0}'$ is positive and increasing
		as long as $h_{\delta_0}$ remains positive.
		Thus $h_{\delta_0}$ cannot vanish, and hence
		\[
		h_{\delta_0}(r)>0,\qquad
		h_{\delta_0}'(r)>0
		\qquad\text{for all }R_*\le r\le r_{k+1}(\alpha).
		\]
		Using \eqref{eq:node-h-estimate}, we obtain
		\[
		\begin{aligned}
			\left|\frac{\dd}{\dd r}
			\log\big(e^{-r}(h_{\delta_0}
			+h_{\delta_0}')\big)\right|
			&=\frac{|h_{\delta_0}''-h_{\delta_0}|}
			{h_{\delta_0}+h_{\delta_0}'}\le q_*(r).
		\end{aligned}
		\]
		By \eqref{eq:node-asym-decay},
		$q_*\in L^1(R_*,\infty)$.
		Since $h_{\delta_0}(R_*)+h_{\delta_0}'(R_*)$
		converges to a positive limit as
		$\alpha\downarrow\alpha_k$, integration
		from $R_*$ to $r$ gives
		\[
		C_1e^r\le h_{\delta_0}(r)+h_{\delta_0}'(r)
		\le C_2e^r,
		\qquad R_*\le r\le r_{k+1}(\alpha),
		\]
		where $C_1,C_2>0$ are independent of $\alpha$. Since
		$
		(e^r h_{\delta_0})'
		=e^r(h_{\delta_0}+h_{\delta_0}'),
		$
		integrating once more and using the fact
		that $h_{\delta_0}(R_*)$ converges to a
		positive limit, we obtain
		\begin{equation}\label{eq:node-h-growth}
			c_1e^r\le h_{\delta_0}(r)\le c_2e^r,
			\qquad R_*\le r\le r_{k+1}(\alpha),
		\end{equation}
		for some constants $c_1,c_2>0$
		independent of $\alpha$.
		
		\medbreak
		
		On the other hand, since
		$\widetilde u(r_{k+1}(\alpha))=0$, we have
		\[
		\delta_0 h_{\delta_0}(r)
		=r^{(n-1)/2}u_*(r)
		\qquad\text{at }r=r_{k+1}(\alpha).
		\]
		Combining \eqref{eq:node-asym-decay} and
		\eqref{eq:node-h-growth} at
		$r=r_{k+1}(\alpha)$, we obtain
		\[
		c\le(\alpha-\alpha_k)e^{2r_{k+1}(\alpha)}
		\le C
		\]
		for some constants $c,C>0$ independent
		of $\alpha$ sufficiently close to
		$\alpha_k$ from above.
		Therefore, we conclude that
		\[
		r_{k+1}(\alpha)
		=\frac12\log\frac1{\alpha-\alpha_k}+O(1)
		\qquad\text{as }\alpha\downarrow\alpha_k.
		\]
		This proves \eqref{eq:node-asym-intro}
		and completes the proof.
		
	\end{proof}
	
	\subsection{Asymptotic behavior at infinity}
	\label{sec:osc-profile}
	
	We now consider shooting solutions that tend to
	$1$ or $-1$ at infinity.
	Recall from \eqref{eq:intervals} that
	\[
	I_0=(0,\alpha_0),\qquad
	I_j=(\alpha_{j-1},\alpha_j),\quad j\ge1.
	\]
	Fix $j\ge0$ and $\alpha\in I_j$.
	By Theorem~\ref{thm:shooting}, we have
	\[
	\lim_{r\to\infty}u(r,\alpha)=(-1)^j,
	\qquad
	\lim_{r\to\infty}u_r(r,\alpha)=0.
	\]
	Set
	\[
	U(r):=(-1)^j u(r,\alpha),\qquad
	m:=\frac{n-1}{2},\qquad
	\omega:=\sqrt{p-1}.
	\]
	Since $U(r)\to1$ as $r\to\infty$, we have   $U>0$  for all
	sufficiently large $r$. Recalling the definition of $F$ in
	\eqref{eq:potential-F}, we deduce from
	\eqref{eq:radial} that
	\begin{equation}\label{eq:osc-radial}
		U_{rr}+\frac{2m}{r}U_r
		+\frac{\lambda}{r^2}U+F'(U)=0.
	\end{equation}
	For convenience, set
	\begin{equation}\label{eq:osc-remainder}
		\mathcal B(a,x)
		:=F'(a+x)-F'(a)-F''(a)x.
	\end{equation}Since $F$ is smooth near $1$,  by  using Taylor's formula, we obtain
	\begin{equation}\label{eq:osc-taylor}
		|\mathcal B(a,x)|+|\partial_a\mathcal B(a,x)|
		\le Cx^2,\qquad
		|\partial_x\mathcal B(a,x)|\le C|x|
	\end{equation}
	for $|a-1|$ and $|x|$ sufficiently small. 
	\begin{lemma}\label{lem:osc-profile}
		There exist $R>0$ and a positive solution
		$\mathcal U_\lambda$ of \eqref{eq:radial}
		on $[R,\infty)$, independent of $\alpha$,
		such that \eqref{eq:background} holds.
	\end{lemma}
	
	\begin{proof}
		For $\lambda=0$, we may take $	\mathcal U_\lambda \equiv1$ since $F'(1)=0$. 
		Suppose now that $\lambda\ne0$. 	We look for a solution of the form
		\[
		\mathcal U_\lambda(r)=P_*(r)+r^{-m}\zeta(r),
		\qquad \text{ where }~~
		P_*(r)=1+\sum_{i=1}^{N_0}d_i r^{-2i},
		\]
		where $N_0\ge2$ and the coefficients
		$d_1,\ldots,d_{N_0}$ will be determined below.

		We first choose $d_1,\ldots,d_{N_0}$ so that
		\begin{equation}\label{eq:approximate-solution}
			\mathcal R(P_*):=(P_*)_{rr}
			+\frac{2m}{r}(P_*)_r
			+\frac{\lambda}{r^2}P_*+F'(P_*)
			=O(r^{-2N_0-2}) \qquad \text{ as }r\to\infty.
		\end{equation} 
		Indeed, since $F'(1)=0$ and
		$F''(1)=p-1=\omega^2$, by using Taylor's formula,  we obtain
		\[
		F'(P_*)=\frac{\omega^2d_1}{r^2}+O(r^{-4}).
		\]
		Consequently,
		\[
		\mathcal R(P_*)
		=\frac{\lambda+\omega^2d_1}{r^2}+O(r^{-4}).
		\]
		Thus, taking
		\begin{equation}\label{eq:osc-d1}
			d_1=-\frac{\lambda}{\omega^2}
			=-\frac{\lambda}{p-1},
		\end{equation}
		we have $\mathcal R(P_*)=O(r^{-4})$. 	Similarly, for each $2\le i\le N_0$, the
		coefficient of $r^{-2i}$ in $\mathcal R(P_*)$
		is of the form
		\[
		\omega^2d_i+C_i,
		\]
		where $C_i$ depends only on $d_1,\ldots,d_{i-1}$
		for fixed $n$, $p$ and $\lambda$.
		Since $\omega^2>0$, we may choose
		$d_2,\ldots,d_{N_0}$ successively so that
		all these coefficients vanish.
		This proves \eqref{eq:approximate-solution}.
		
		\medbreak
		We claim that $\mathcal U_\lambda=P_*+r^{-m}\zeta$
		satisfies \eqref{eq:osc-radial} if and only if
		$\zeta$ satisfies
		\begin{equation}\label{eq:osc-zeta}
			\zeta_{rr}+\omega^2\zeta=g(r,\zeta),
		\end{equation}
		where
		\begin{equation}\label{eq:osc-g}
			\begin{aligned}
				g(r,\zeta)
				:={}&-r^m\mathcal R(P_*)
				-\left(
				\frac{\lambda-m(m-1)}{r^2}
				+F''(P_*)-\omega^2
				\right)\zeta\\
				&-r^m\mathcal B(P_*,r^{-m}\zeta).
			\end{aligned}
		\end{equation}
		Indeed, by  a direct computation, we have 
		\[
		(r^{-m}\zeta)_{rr}
		+\frac{2m}{r}(r^{-m}\zeta)_r
		=r^{-m}\left(
		\zeta_{rr}-\frac{m(m-1)}{r^2}\zeta
		\right).
		\]
		Moreover, by \eqref{eq:osc-remainder}, we have
		\[
		F'(P_*+r^{-m}\zeta)
		=F'(P_*)+F''(P_*)r^{-m}\zeta
		+\mathcal B(P_*,r^{-m}\zeta).
		\]
		Consequently,
		\[
		\begin{aligned}
			0=&(\mathcal U_\lambda)_{rr}
			+\frac{2m}{r}(\mathcal U_\lambda)_r
			+\frac{\lambda}{r^2}\mathcal U_\lambda
			+F'(\mathcal U_\lambda)  =r^{-m}\big(
			\zeta_{rr}+\omega^2\zeta-g(r,\zeta)
			\big).
		\end{aligned}
		\]
		This proves the claim. 
		\medbreak
		
		To solve \eqref{eq:osc-zeta}, we first derive
		some estimates for $g$. We choose $N_0$ sufficiently large so that
		$2N_0\ge m+4$.
		Then, by \eqref{eq:approximate-solution},
		\[
		r^m\mathcal R(P_*)=O(r^{-6}).
		\]
		Moreover, since $P_*=1+O(r^{-2})$ and
		$F''(1)=\omega^2$, we have
		\[
		F''(P_*)-\omega^2=O(r^{-2}).
		\]
		It follows from \eqref{eq:osc-taylor}
		and \eqref{eq:osc-g} that
		\[
		\begin{aligned}
			|g(r,\zeta)|
			&\le C\big(
			r^{-6}+r^{-2}|\zeta|+r^{-m}|\zeta|^2
			\big), \qquad \text{ and }\qquad
			|\partial_\zeta g(r,\zeta)|
			&\le C\big(r^{-2}+r^{-m}|\zeta|\big)
		\end{aligned}
		\]
		for all sufficiently large $r$ and
		$|\zeta|\le r^{-4}$.
		In particular,
		\begin{equation}\label{eq:osc-g-estimate}
			|g(r,\zeta)|\le Cr^{-6},\qquad
			|\partial_\zeta g(r,\zeta)|\le Cr^{-2}.
		\end{equation}
		
		\medbreak
		
		We now consider the integral equation
		\begin{equation}\label{eq:osc-integral}
			\zeta(r)=\int_r^\infty
			\frac{\sin(\omega(t-r))}{\omega}
			g(t,\zeta(t))\,\dd t.
		\end{equation}
		Let $\mathcal T$ denote the right-hand side
		of \eqref{eq:osc-integral} and set
		\[
		X_R:=\{\zeta\in C_b([R,\infty)):
		|\zeta(r)|\le r^{-4}
		\text{ for all }r\ge R\}.
		\]
		Clearly, $X_R$ is a closed subset of
		$C_b([R,\infty))$ with respect to the
		supremum norm. For any $\zeta\in X_R$, we deduce from
		\eqref{eq:osc-g-estimate} that
		\[
		|(\mathcal T\zeta)(r)|
		\le C\int_r^\infty t^{-6}\,\dd t
		\le Cr^{-5}\le r^{-4}
		\]
		for all $r\ge R$ with  	sufficiently large $R$.
		Thus $\mathcal T$ maps $X_R$ into itself. Moreover, for any $\zeta_1,\zeta_2\in X_R$,
		by  
		\eqref{eq:osc-g-estimate}, we have
		\[
		\begin{aligned}
			|(\mathcal T\zeta_1)(r)
			-(\mathcal T\zeta_2)(r)| &\le
			\frac1\omega\int_r^\infty
			|g(t,\zeta_1(t))-g(t,\zeta_2(t))|\,\dd t\\
			&\qquad\le C\int_r^\infty
			t^{-2}|\zeta_1(t)-\zeta_2(t)|\,\dd t\\
			&\qquad\le\frac Cr
			\|\zeta_1-\zeta_2\|_\infty.
		\end{aligned}
		\]
		Consequently,
		\[
		\|\mathcal T\zeta_1-\mathcal T\zeta_2\|_\infty
		\le\frac CR\|\zeta_1-\zeta_2\|_\infty.
		\]
		Taking $R$ sufficiently large, we see that
		$\mathcal T$ is a contraction on $X_R$.
		Hence \eqref{eq:osc-integral} admits a unique
		solution $\zeta\in X_R$.
		
		\medbreak
		
		By \eqref{eq:osc-integral} and
		\eqref{eq:osc-g-estimate}, we have
		\[
		\zeta(r)=O(r^{-5}).
		\]
		Differentiating \eqref{eq:osc-integral}
		with respect to $r$, we obtain
		\[
		\zeta_r(r)
		=-\int_r^\infty
		\cos(\omega(t-r))g(t,\zeta(t))\,\dd t
		=O(r^{-5}).
		\]
		Then 
		\[
		\begin{aligned}
			\zeta_{rr}(r)
			&=g(r,\zeta(r))
			-\omega\int_r^\infty
			\sin(\omega(t-r))g(t,\zeta(t))\,\dd t\\
			&=g(r,\zeta(r))-\omega^2\zeta(r).
		\end{aligned}
		\]
		Thus $\zeta$ satisfies \eqref{eq:osc-zeta},
		and hence $\mathcal U_\lambda=P_*+r^{-m}\zeta$
		is a solution of \eqref{eq:radial}
		for all sufficiently large $r$.
		
		Finally, since $m\ge1$, we have
		\[
		r^{-m}\zeta=O(r^{-6}),\qquad
		(r^{-m}\zeta)_r
		=r^{-m}\zeta_r-mr^{-m-1}\zeta
		=O(r^{-6}).
		\]
		Recalling the definition of $P_*$ and
		\eqref{eq:osc-d1}, we obtain
		\[
		\begin{aligned}
			\mathcal U_\lambda(r)
			&=1+\frac{d_1}{r^2}+O(r^{-4}) =1-\frac{\lambda}{(p-1)r^2}
			+O(r^{-4}),\\
			(\mathcal U_\lambda)_r(r)
			&=-\frac{2d_1}{r^3}+O(r^{-5}) =\frac{2\lambda}{(p-1)r^3}
			+O(r^{-5})
		\end{aligned}
		\]
		as $r\to\infty$.
		This proves \eqref{eq:background}.
		In particular, increasing $R$ if necessary,
		we have $\mathcal U_\lambda(r)>0$
		for all $r\ge R$.
		Since the construction is independent of
		$\alpha$, the proof is complete. \end{proof} 
	We now study the asymptotic behavior of
	$U-\mathcal U_\lambda$ and complete the proof
	of Theorem~\ref{thm:oscillations}.
	
	\begin{proof}[\bf Proof of Theorem~\ref{thm:oscillations}]
		Let $\mathcal U_\lambda$ be the solution given by
		Lemma~\ref{lem:osc-profile} and set
		\[
		\Psi(r):=r^m\big(U(r)-\mathcal U_\lambda(r)\big),
		\qquad r\ge R.
		\]
		If $\Psi\equiv0$, then the first alternative holds.
		Suppose now that $\Psi\not\equiv0$.
		By uniqueness for \eqref{eq:radial},
		$\Psi$ and $\Psi_r$ cannot vanish simultaneously.
		Since both $U$ and $\mathcal U_\lambda$ satisfy
		\eqref{eq:osc-radial}, we deduce from the identity
		\[
		\begin{aligned}
			F'(U)-F'(\mathcal U_\lambda)
			&=(U-\mathcal U_\lambda)
			\int_0^1 F''\big(\mathcal U_\lambda
			+s(U-\mathcal U_\lambda)\big)\,\dd s,
		\end{aligned}
		\]
		that 
		\begin{equation}\label{eq:osc-difference}
			\Psi_{rr}+q(r,\Psi)\Psi=0,
		\end{equation}
		where
		\begin{equation}\label{eq:osc-q}
			q(r,t):=
			\frac{\lambda-m(m-1)}{r^2}
			+\int_0^1
			F''\big(\mathcal U_\lambda(r)
			+sr^{-m}t\big)\,\dd s.
		\end{equation}
		Since $F''(1)=p-1=\omega^2$ and $F$ is
		smooth near $1$, it follows from
		\eqref{eq:background} that
		\begin{equation}\label{eq:osc-q-estimate}
			\begin{aligned}
				|q(r,t)-\omega^2|
				&\le C\big(r^{-2}+r^{-m}|t|\big), \qquad 
				|\partial_r q(r,t)|
				&\le C\big(r^{-3}+r^{-m-1}|t|\big)
			\end{aligned}
		\end{equation}
		for all sufficiently large $r$ and
		sufficiently small $r^{-m}|t|$.
		
		\medbreak
		We now employ an energy argument similar to that used in
		\cite[Step~4 of the proof of Lemma~2.5]{MMP}
		for oscillating radial solutions of nonlinear Helmholtz
		equations. In the present case, the energy is defined in
		terms of the rescaled difference between $U$ and
		$\mathcal U_\lambda$.	More precisely, we shall show that the energy function
		\begin{equation}\label{eq:osc-H}
			\mathcal H(r):=\frac{1}{2}\Psi_r^2
			+\int_0^{\Psi(r)}tq(r,t)\,\dd t
		\end{equation}
		has a finite and strictly positive limit as $r\to\infty$.    Indeed, since $U(r)\to1$ and $\mathcal U_\lambda(r)\to1$
		as $r\to\infty$, we have
		\[
		r^{-m}\Psi=U-\mathcal U_\lambda\to0
		\qquad\text{as }r\to\infty.
		\]
		Thus, by \eqref{eq:osc-q-estimate},
		\[
		\sup_{|t|\le|\Psi(r)|}|q(r,t)-\omega^2|
		\le C\big(r^{-2}+r^{-m}|\Psi(r)|\big)
		\to0 \qquad\text{as }r\to\infty.
		\]
		It follows that
		\[
		\int_0^{\Psi(r)}tq(r,t)\,\dd t
		=\frac{\omega^2}{2}\Psi(r)^2(1+o(1)).
		\]
		Consequently, by \eqref{eq:osc-H}, we obtain
		\begin{equation}\label{eq:osc-equivalence}
			\mathcal H(r)
			=\frac12\big(\Psi_r^2+\omega^2\Psi^2\big)
			(1+o(1))>0\qquad\text{for all sufficiently large  } r.
		\end{equation}
		Differentiating \eqref{eq:osc-H} and using
		\eqref{eq:osc-difference}, we obtain
		\[
		\begin{aligned}
			\mathcal H_r
			&=\Psi_r\big(\Psi_{rr}
			+q(r,\Psi)\Psi\big)
			+\int_0^{\Psi(r)}
			t\partial_r q(r,t)\,\dd t=\int_0^{\Psi(r)}
			t\partial_r q(r,t)\,\dd t.
		\end{aligned}
		\]
		Hence, by \eqref{eq:osc-q-estimate} and
		\eqref{eq:osc-equivalence}, we have
		\[
		\begin{aligned}
			|\mathcal H_r|
			&\le C\big(r^{-3}\Psi^2
			+r^{-m-1}|\Psi|^3\big) \le C\big(r^{-3}
			+r^{-m-1}|\Psi|\big)\mathcal H.
		\end{aligned}
		\]
		In particular,
		\begin{equation}\label{eq:osc-H-derivative}
			|(\log\mathcal H)_r|
			\le C\big(r^{-3}+r^{-m-1}|\Psi|\big).
		\end{equation}
		Since $r^{-m}\Psi\to0$, the right-hand side of
		\eqref{eq:osc-H-derivative} is at most $1/r$ for large $r$.
		Integration gives
		\[
		\mathcal H(r)\le Cr,
		\]
		and hence $|\Psi(r)|\le Cr^{1/2}$ by
		\eqref{eq:osc-equivalence}. Therefore, by  
		\eqref{eq:osc-H-derivative}, we obtain
		\[
		|(\log\mathcal H)_r|
		\le C\big(r^{-3}+r^{-m-1/2}\big).
		\]
		Since $m\ge1$, we have
		\[
		\int_R^\infty|(\log\mathcal H)_r|\,\dd r
		\le C\int_R^\infty
		\big(r^{-3}+r^{-m-1/2}\big)\,\dd r<\infty
		\]
		for all sufficiently large $R>0$.
		It follows from
		\[
		\log\mathcal H(r)
		=\log\mathcal H(R)
		+\int_R^r(\log\mathcal H)_s\,\dd s
		\]
		that $\log\mathcal H(r)$ has a finite limit
		as $r\to\infty$.
		Consequently,
		\begin{equation}\label{eq:osc-H-limit}
			0<\mathcal H_\infty
			:=\lim_{r\to\infty}\mathcal H(r)<\infty.
		\end{equation}   
		Set
		\begin{equation}\label{eq:osc-amplitude-definition}
			\mathcal A(r):=
			\left(\Psi(r)^2+
			\frac{\Psi_r(r)^2}{\omega^2}\right)^{1/2}.
		\end{equation}
		Since $\Psi$ and $\Psi_r$ cannot vanish
		simultaneously, we have $\mathcal A(r)>0$.
		Moreover, by \eqref{eq:osc-equivalence} and
		\eqref{eq:osc-H-limit}, we obtain
		\begin{equation}\label{eq:osc-amplitude}
			\lim_{r\to\infty}\mathcal A(r)
			=B_\alpha:=
			\frac{\sqrt{2\mathcal H_\infty}}{\omega}>0.
		\end{equation}
		In particular, both $\Psi$ and $\Psi_r$
		are bounded for all sufficiently large $r$. Moreover, from \eqref{eq:osc-amplitude-definition}, we may write
		\begin{equation}\label{eq:osc-polar}
			\Psi(r)=\mathcal A(r)\sin\theta(r),\qquad
			\Psi_r(r)=\omega\mathcal A(r)\cos\theta(r),
		\end{equation}
		where  $\theta$ is chosen continuously.
		Differentiating \eqref{eq:osc-polar} and
		using \eqref{eq:osc-difference}, we obtain
		\begin{equation}\label{eq:osc-phase}
			\begin{aligned}
				\theta_r
				&=\omega+
				\frac{q(r,\Psi)-\omega^2}{\omega}
				\sin^2\theta,\\
				\mathcal A_r
				&=-\frac{q(r,\Psi)-\omega^2}{2\omega}
				\mathcal A\sin(2\theta).
			\end{aligned}
		\end{equation}
		We claim that there exists
		$\phi_\alpha\in\R$ such that
		\begin{equation}\label{eq:osc-phase-limit}
			\theta(r)=\omega r+\phi_\alpha+o(1)
			\qquad\text{as }r\to\infty.
		\end{equation}
		Indeed, by \eqref{eq:osc-q-estimate},
		\eqref{eq:osc-phase} and the boundedness of
		$\Psi$ and $\mathcal A$, we have
		\begin{equation}\label{eq:osc-phase-estimate}
			|\theta_r-\omega|+|\mathcal A_r|
			\le C\big(r^{-2}+r^{-m}\big) \qquad\text{for all sufficiently large  } r.
		\end{equation}  
		If $n\ge4$, then $m>1$, and hence
		\[
		\int_R^\infty|\theta_r-\omega|\,\dd r
		<\infty.
		\]
		Consequently, $\theta(r)-\omega r$ has
		a finite limit as $r\to\infty$.
		This proves \eqref{eq:osc-phase-limit}
		for $n\ge4$.
		
		\medbreak
		
		Suppose now that $n=3$.
		In this case, $m=1$. By
		\eqref{eq:osc-phase-estimate},
		\[
		\theta_r=\omega+O(r^{-1}),\qquad
		\mathcal A_r=O(r^{-1}).
		\]
		We therefore need a more precise estimate
		of $\theta_r-\omega$. Since $\mathcal U_\lambda=1+O(r^{-2})$
		by \eqref{eq:background} and $\Psi$ is
		bounded, Taylor's formula gives
		\[
		F''\left(\mathcal U_\lambda+\frac{s\Psi}{r}\right)
		=\omega^2+\frac{sF'''(1)}{r}\Psi
		+O(r^{-2}) \quad \text{	uniformly for }~s\in[0,1].
		\] 
		Thus, by \eqref{eq:osc-q} and
		\eqref{eq:osc-polar}, we obtain
		\[
		\begin{aligned}
			q(r,\Psi)-\omega^2
			&=\frac{F'''(1)}{2r}\Psi+O(r^{-2}) =\frac{F'''(1)}{2r}
			\mathcal A\sin\theta+O(r^{-2}).
		\end{aligned}
		\]
		Substituting this into \eqref{eq:osc-phase}
		and using $F'''(1)=p(p-1)=p\omega^2$,
		we obtain
		\begin{equation}\label{eq:osc-phase-three}
			\theta_r-\omega
			=\frac{p\omega}{2r}
			\mathcal A\sin^3\theta+O(r^{-2}).
		\end{equation}
		Set
		\[
		F_1(\theta):=-\cos\theta
		+\frac13\cos^3\theta.
		\]
		Since $F_1'(\theta)=\sin^3\theta$ and
		$\theta_r=\omega+O(r^{-1})$, we have
		\[
		\begin{aligned}
			\left(\frac{\mathcal A F_1(\theta)}{r}\right)_r
			&=\frac{\mathcal A}{r}
			\sin^3\theta\,\theta_r
			+O(r^{-2})=\frac{\omega\mathcal A}{r}
			\sin^3\theta+O(r^{-2}).
		\end{aligned}
		\]
		Consequently,
		\[
		\left(
		\theta-\omega r
		-\frac{F'''(1)}{2\omega^2}
		\frac{\mathcal A F_1(\theta)}{r}
		\right)_r
		=O(r^{-2}).
		\]
		Since $\mathcal A$ and $F_1$ are bounded,
		we have
		\[
		\frac{\mathcal A F_1(\theta)}{r}\to0
		\qquad\text{as }r\to\infty.
		\]
		Thus $\theta(r)-\omega r$ has a finite
		limit also in this case.
		This proves \eqref{eq:osc-phase-limit}.
		
		\medbreak
		
		Combining \eqref{eq:osc-polar},
		\eqref{eq:osc-amplitude} and
		\eqref{eq:osc-phase-limit}, we obtain
		\[
		\begin{aligned}
			\Psi(r)
			&=B_\alpha\sin(\omega r+\phi_\alpha)
			+o(1),\\
			\Psi_r(r)
			&=\omega B_\alpha
			\cos(\omega r+\phi_\alpha)+o(1)	\qquad\text{as }r\to\infty.
		\end{aligned}
		\]  
		Recalling that
		\[
		U-\mathcal U_\lambda=r^{-m}\Psi,\qquad
		U_r-(\mathcal U_\lambda)_r
		=r^{-m}\left(\Psi_r-\frac mr\Psi\right),
		\]
		we obtain \eqref{eq:oscillations}.
		
		\medbreak
		Finally, suppose that $\alpha\in I_{j_1}$
		and $\beta\in I_{j_2}$ satisfy
		\[
		(-1)^{j_1}u(r,\alpha)
		=\mathcal U_\lambda(r)
		=(-1)^{j_2}u(r,\beta)
		\]
		for all sufficiently large $r$.
		Since both $(-1)^{j_1}u(r,\alpha)$ and
		$(-1)^{j_2}u(r,\beta)$ solve \eqref{eq:radial}, by using \eqref{eq:ivp}  and the 
		uniqueness for the initial value problem, we obtain
		\[
		(-1)^{j_1}\alpha=(-1)^{j_2}\beta.
		\]
		Since $\alpha,\beta>0$, we conclude that
		$\alpha=\beta$.
		This completes the proof. \end{proof}
	\medbreak

	\begin{proof}[\bf Proof of Corollary~\ref{cor:intersection}]
		Let $\alpha,\beta>0$ be distinct shooting
		parameters satisfying \eqref{io1}.
		Write $u_1(r):=u(r,\alpha)$ and
		$u_2(r):=u(r,\beta)$, and set
		\[
		\widetilde \Psi(r):=r^m\big(u_1(r)-u_2(r)\big).
		\]
		By \eqref{eq:ivp}, we have
		$r^\sigma(u_1-u_2)\to\alpha-\beta\ne0$
		as $r\downarrow0$.
		Thus $ \widetilde\Psi$ is nontrivial and has no
		zeros near the origin. Arguing as in 
		\eqref{eq:osc-difference}, we obtain
		\begin{equation}\label{eq:intersection-ode}
			\widetilde	\Psi_{rr}+ \widetilde q(r) \widetilde\Psi=0,
		\end{equation}
		where
		\[
		\widetilde q(r):=
		\frac{\lambda-m(m-1)}{r^2}
		+\int_0^1 F''\big((1-t)u_2+tu_1\big)\,\dd t.
		\]
		Since $F''(\pm1)=p-1$, it follows from
		\eqref{io1} that
		\[
		\widetilde q(r)\to p-1=\omega^2
		\qquad\text{as }r\to\infty.
		\]
		By uniqueness for \eqref{eq:intersection-ode},
		$ \widetilde\Psi$ and $ \widetilde\Psi_r$ cannot vanish
		simultaneously. As in \eqref{eq:osc-polar}, we write
		\[
		\widetilde\Psi
		=\widetilde{\mathcal A}\sin\widetilde\theta,
		\qquad
		\widetilde\Psi_r
		=\omega\widetilde{\mathcal A}\cos\widetilde\theta,
		\]
		where $\widetilde{\mathcal A}>0$ and
		$\widetilde\theta$ is chosen continuously.
		Repeating the computation leading to \eqref{eq:osc-phase}, we obtain
		\[
		\widetilde\theta_r
		=\omega+
		\frac{\widetilde q(r)-\omega^2}{\omega}
		\sin^2\widetilde\theta
		\longrightarrow\omega>0
		\qquad\text{as }r\to\infty.
		\] Hence $\widetilde\theta$ is eventually
		strictly increasing and tends to infinity.
		Since
		\[
		u_1(r)=u_2(r)
		\quad\Longleftrightarrow\quad
		\widetilde\Psi(r)=0
		\quad\Longleftrightarrow\quad
		\widetilde\theta(r)\in\pi\mathbb Z,
		\]
		the two solutions intersect infinitely
		many times. 
		Finally, for all sufficiently large $i$, there exists some $t_i\in(s_i,s_{i+1})$ such that 
		\[
		\pi=\widetilde\theta(s_{i+1})
		-\widetilde\theta(s_i)
		=\widetilde\theta_r(t_i)(s_{i+1}-s_i).
		\]
		Since $\widetilde\theta_r(t_i)
		\to\omega=\sqrt{p-1}$, we obtain
		\eqref{eq:spacing}.
	\end{proof}

	\subsection{Asymptotic growth of the shooting coefficients}
	\label{sec:growth}
	
	We now investigate the asymptotic growth of
	$\alpha_k(\lambda)$ as $k\to\infty$ and prove
	Theorem~\ref{thm:shoot-asymptotic}.  Recall from \eqref{eq:levels} that
	\[
	\alpha_k=\alpha_k(\lambda)
	=\lim_{r\downarrow0}r^\sigma u_{k,\lambda}(r).
	\]
	By Theorem~\ref{thm:shooting}, $\alpha_k\to\infty$
	as $k\to\infty$.  Let $\hat b$, $\hat\beta$, $\hat a$, $c$ and
	$\kappa$ be defined as in \eqref{eq:liouville},
	\eqref{eq:rep-parameters} and
	\eqref{eq:rep-kappa}. Note that these definitions remain valid
	for all $\lambda<\lambda_H$ and that
	\[
	\kappa=\frac{\hat b-\sigma}{\hat\beta}
	=\frac12+\frac{\nu}{\hat\beta}>\frac12,
	\qquad
	\hat a=\kappa(\kappa-1).
	\]    We first rescale $u_{k,\lambda}$  by setting
	\begin{equation}\label{eq:growth-rescaling}
		s=L_k\frac{r^{\hat\beta}}{\hat\beta},
		\qquad
		r^{\hat b}u_{k,\lambda}(r)
		=L_k^{2/(p-1)}w_k(s),
	\end{equation}
	where $L_k>0$ is chosen so that  
	\begin{equation}\label{eq:growth-L}
		L_k^{2/(p-1)+\kappa}
		=\hat\beta^\kappa\alpha_k.
	\end{equation} With this choice of $L_k$, we have
	\begin{equation}\label{po1}
		\begin{aligned}
			s^{-\kappa}w_k(s)
			&=\frac{\hat\beta^\kappa}
			{L_k^{2/(p-1)+\kappa}}
			r^{\hat b-\hat\beta\kappa}u_{k,\lambda}(r)=\frac{r^\sigma u_{k,\lambda}(r)}{\alpha_k}
			\to1
			\qquad\text{as }s\downarrow0.
		\end{aligned}
	\end{equation}
	Moreover, arguing as in the derivation of
	\eqref{eq:repode}, we find that $w_k$ satisfies
	\begin{equation}\label{eq:growth-w}
		(w_k)_{ss}+|w_k|^{p-1}w_k
		=V_k(s)w_k,
		\qquad s>0,
	\end{equation}
	where
	\begin{equation}\label{eq:growth-potential}
		V_k(s)
		:=\frac{\hat a}{s^2}
		+\frac1{L_k^2}
		\left(\frac{\hat\beta s}{L_k}\right)^{2c}
		=\frac{\hat a}{s^2}
		+\left(\frac{s}{T_k}\right)^{2c},
	\end{equation}
	with
	\begin{equation}\label{eq:growth-T}
		T_k:=\frac{L_k^{1+1/c}}{\hat\beta}.
	\end{equation}
	Since $\alpha_k\to\infty$, it follows from
	\eqref{eq:growth-L} and \eqref{eq:growth-T}
	that
	\[
	L_k\to\infty,\qquad T_k\to\infty
	\qquad\text{as }k\to\infty.
	\]
	Since $1+1/c=1/(1-\hat\beta)$, we deduce
	from \eqref{eq:growth-L} and
	\eqref{eq:growth-T} that
	\begin{equation}\label{eq:growth-scale}
		\frac{\alpha_k}{k^{\gamma_\lambda}}
		=\hat\beta^{-\kappa}
		\left(\frac{\hat\beta T_k}{k}\right)^{\gamma_\lambda}.
	\end{equation} 
	where $ \gamma_\lambda$ is defined in \eqref{defiofgamma}. 
	Thus, to prove \eqref{eq:shoot-law}, it suffices
	to show that
	\begin{equation}\label{eq:growth-goal}
		\lim_{k\to\infty}\frac{k}{T_k}
		=D_*\in(0,\infty).
	\end{equation}   Since $w_k$ has exactly $k$ positive zeros  by \eqref{eq:growth-rescaling},
	we shall establish \eqref{eq:growth-goal}
	by estimating the number of zeros of $w_k$
	on suitable intervals.
	
	\medbreak
	
	We first study the limiting problem as
	$k\to\infty$.
	Since $T_k\to\infty$ as $k\to\infty$, it follows from
	\eqref{eq:growth-potential} that
	\[
	V_k(s)\to\frac{\hat a}{s^2}
	\qquad\text{locally uniformly in }(0,\infty).
	\]
	We therefore consider
	\begin{equation}\label{eq:growth-limit-ode}
		(w_\infty)_{ss}+|w_\infty|^{p-1}w_\infty
		=\frac{\hat a}{s^2}w_\infty,
		\qquad
		\lim_{s\downarrow0}s^{-\kappa}w_\infty(s)=1.
	\end{equation}  
	Set $V_\infty(s):=\hat a/s^2$ and introduce
	the energy function
	\begin{equation}\label{eq:growth-energy}
		E_k(s):=\frac{(w_k)_s^2}{2}
		-\frac{V_k}{2}w_k^2
		+\frac{|w_k|^{p+1}}{p+1},
	\end{equation}
	where we also allow $k=\infty$.
	Differentiating \eqref{eq:growth-energy} and
	using \eqref{eq:growth-w} and
	\eqref{eq:growth-limit-ode}, we obtain
	\begin{equation}\label{eq:growth-energy-derivative}
		(E_k)_s=-\frac12(V_k)_s w_k^2.
	\end{equation}
	
	\begin{lemma}\label{lem:growth-energy}
		Problem \eqref{eq:growth-limit-ode} admits
		a unique solution $w_\infty$ on $(0,\infty)$.
		Moreover,
		\begin{equation}\label{eq:growth-convergence}
			w_k\to w_\infty
			\qquad\text{in }C^1_{\mathrm{loc}}(0,\infty)
			\qquad\text{as }k\to\infty,
		\end{equation}
		and
		\begin{equation}\label{eq:growth-energy-limit}
			e_*:=\lim_{s\to\infty}E_\infty(s)
			\in(0,\infty).
		\end{equation}
	\end{lemma}

	\begin{proof} We first establish the local existence
		and uniqueness of $w_\infty$ and the
		convergence of $w_k$ near the origin.  
		Set $w_k=s^\kappa f_k$.
		Since $\hat a=\kappa(\kappa-1)$, we deduce
		from \eqref{eq:growth-w} and
		\eqref{eq:growth-potential} that
		\begin{equation}\label{eq:growth-f}
			\begin{aligned}
				\big(s^{2\kappa}(f_k)_s\big)_s
				=s^{2\kappa}\left[
				\left(\frac{s}{T_k}\right)^{2c}f_k
				-s^{\kappa(p-1)}|f_k|^{p-1}f_k
				\right],
				\qquad f_k(0)=1.
			\end{aligned}
		\end{equation}
		For $k=\infty$, the term containing $T_k$
		is omitted.  
		Since $f_k$ is bounded near the origin,
		the right-hand side of \eqref{eq:growth-f}
		is integrable near $s=0$.
		Thus $s^{2\kappa}(f_k)_s$ has a finite
		limit as $s\downarrow0$.
		As in the proof of Lemma~\ref{lem:local-shooting},
		this limit must be zero, since otherwise
		$2\kappa>1$ would imply that $f_k$ is
		unbounded near the origin.   Hence
		\begin{equation}\label{eq:growth-f-derivative}
			(f_k)_s(s)
			=s^{-2\kappa}\int_0^s t^{2\kappa}
			\left[
			\left(\frac{t}{T_k}\right)^{2c}f_k(t)
			-t^{\kappa(p-1)}
			|f_k(t)|^{p-1}f_k(t)
			\right]\,\dd t.
		\end{equation}  
		Since $c>0$ and $T_k\to\infty$, integrating
		\eqref{eq:growth-f-derivative} once more
		and arguing as in the proof of
		Lemma~\ref{lem:local-shooting}, we obtain
		a contraction on the closed ball
		\[
		\left\{
		f\in C([0,\varepsilon]):
		\|f-1\|_\infty\le\frac12
		\right\}
		\]
		for some $\varepsilon\in(0,1)$ independent
		of $k$, with a common contraction constant
		for all sufficiently large $k$ and for
		$k=\infty$.
		In particular, \eqref{eq:growth-limit-ode}
		admits a unique local solution
		$$w_\infty=s^\kappa f_\infty.$$ 
		Moreover, since $(s/T_k)^{2c}\to0$
		uniformly on $[0,\varepsilon]$, the
		corresponding integral operators converge
		uniformly on this ball.
		Thus $f_k\to f_\infty$ uniformly on
		$[0,\varepsilon]$.
		It then follows from
		\eqref{eq:growth-f-derivative} that
		$(f_k)_s\to(f_\infty)_s$ uniformly
		on $[0,\varepsilon]$.
		Consequently,
		\begin{equation}\label{eq:growth-f-convergence}
			f_k\to f_\infty
			\qquad\text{in }C^1([0,\varepsilon]).
		\end{equation}
		
		\medbreak
		
		We next establish uniform bounds for
		$w_k$ and $(w_k)_s$ away from the origin.  
		Fix $\tau_+>0$.
		Since
		\[
		V_k(s)=\frac{\hat a}{s^2}
		+\left(\frac{s}{T_k}\right)^{2c},
		\qquad
		(V_k)_s=-\frac{2\hat a}{s^3}
		+\frac{2c}{T_k}
		\left(\frac{s}{T_k}\right)^{2c-1},
		\]
		we have
		\begin{equation}\label{eq:growth-V-bound}
			\sup_{\varepsilon\le s\le\tau_+T_k}|V_k(s)|
			+\int_\varepsilon^{\tau_+T_k}
			|(V_k)_s|\,\dd s
			\le 2\left(
			\frac{|\hat a|}{\varepsilon^2}
			+\tau_+^{2c}\right)
		\end{equation}
		for all sufficiently large $k$.
		The same bound holds for $V_\infty$
		on $[\varepsilon,\infty)$. Since $p>1$ and $V_k$ is uniformly bounded
		on $[\varepsilon,\tau_+T_k]$,  the
		argument in the proof of Lemma~\ref{lem:energy-limit}\,\textup{(i)}
		gives
		
		\begin{equation}\label{eq:growth-energy-bound}
			1+w_k^2+(w_k)_s^2+|w_k|^{p+1}
			\le\widetilde C(E_k+\widetilde C_0),
		\end{equation}
		where $\widetilde C,\widetilde C_0>0$
		are independent of $k$.
		It follows from
		\eqref{eq:growth-energy-derivative} that
		\[
		\begin{aligned}
			|(E_k)_s|
			&=\frac12|(V_k)_s|w_k^2 \le\frac{\widetilde C}{2}
			|(V_k)_s|(E_k+\widetilde C_0).
		\end{aligned}
		\]  Hence, by Gronwall's inequality and
		\eqref{eq:growth-V-bound}, we obtain
		\[
		\begin{aligned}
			E_k(s)+\widetilde C_0
			&\le\big(E_k(\varepsilon)+\widetilde C_0\big)
			\exp\left(
			\frac{\widetilde C}{2}
			\int_\varepsilon^s|(V_k)_t|\,\dd t
			\right)\\
			&\le C_{\tau_+}.
		\end{aligned}
		\]
		Together with \eqref{eq:growth-energy-bound},
		this gives
		\begin{equation}\label{eq:growth-uniform}
			|w_k|+|(w_k)_s|+|E_k|
			\le C_{\tau_+},
			\qquad
			\varepsilon\le s\le\tau_+T_k,
		\end{equation}
		where $C_{\tau_+}>0$ is independent of $k$.
		
		\medbreak
		
		Similarly, since $V_\infty(s)=\hat a/s^2$,
		we have
		\[
		\sup_{s\ge\varepsilon}|V_\infty(s)|
		+\int_\varepsilon^\infty
		|(V_\infty)_s|\,\dd s
		\le\frac{2|\hat a|}{\varepsilon^2}.
		\]
		Applying the same argument to $w_\infty$,
		we obtain
		\begin{equation}\label{eq:growth-infty-bound}
			|w_\infty|+|(w_\infty)_s|+|E_\infty|
			\le C
		\end{equation}
		for all $s\ge\varepsilon$ in the maximal
		interval of existence of $w_\infty$.
		Thus $w_\infty$ extends to $(0,\infty)$.   Finally, since
		\[
		V_k\to V_\infty
		\qquad\text{in }C_{\mathrm{loc}}(0,\infty),
		\]
		it follows from \eqref{eq:growth-f-convergence}
		and the continuous dependence of solutions
		on the initial data and coefficients away
		from the origin that
		\[
		w_k\to w_\infty
		\qquad\text{in }C^1_{\mathrm{loc}}(0,\infty).
		\]
		This proves \eqref{eq:growth-convergence}.
		
		\medbreak
		
		It remains to prove \eqref{eq:growth-energy-limit}.
		Since $V_\infty=\hat a/s^2$, we deduce
		from \eqref{eq:growth-energy-derivative} that
		\begin{equation}\label{eq:growth-limit-derivative}
			(E_\infty)_s
			=\frac{\hat a}{s^3}w_\infty^2.
		\end{equation}
		Since $w_\infty$ is bounded on
		$[\varepsilon,\infty)$, we have
		$(E_\infty)_s\in L^1(\varepsilon,\infty)$.
		Hence the limit
		\[
		e_*:=\lim_{s\to\infty}E_\infty(s)
		\]
		exists and is finite.
		Moreover, by \eqref{eq:growth-energy},
		\[
		E_\infty(s)
		\ge-\frac{|\hat a|}{2s^2}w_\infty^2
		\ge-\frac{C}{s^2},
		\]
		and hence $e_*\ge0$.
		
		To show that $e_*>0$, we observe from
		\eqref{eq:growth-limit-ode} and
		\eqref{eq:growth-limit-derivative} that
		\begin{equation}\label{eq:growth-pohozaev}
			\left(
			sE_\infty-\frac12w_\infty(w_\infty)_s
			\right)_s
			=\frac{p+3}{2(p+1)}
			|w_\infty|^{p+1}.
		\end{equation}
		Since $w_\infty=s^\kappa f_\infty$ and
		$f_\infty(0)=1$, we have
		\[
		w_\infty\sim s^\kappa,\qquad
		(w_\infty)_s\sim\kappa s^{\kappa-1}
		\qquad\text{as }s\downarrow0.
		\]
		Thus, since $2\kappa>1$, we see from \eqref{eq:growth-energy} that 
		\[
		sE_\infty-\frac12w_\infty(w_\infty)_s
		=O(s^{2\kappa-1})\to0
		\qquad\text{as }s\downarrow0.
		\]
		Integrating \eqref{eq:growth-pohozaev}
		from $0$ to $s$, we obtain
		\begin{equation}\label{eq:growth-pohozaev-integral}
			sE_\infty-\frac12w_\infty(w_\infty)_s
			=\frac{p+3}{2(p+1)}
			\int_0^s|w_\infty(t)|^{p+1}\,\dd t.
		\end{equation} 
		Suppose, to the contrary, that $e_*=0$.
		Integrating \eqref{eq:growth-limit-derivative}
		from $s$ to infinity, we obtain
		\[
		|E_\infty(s)|
		\le|\hat a|\int_s^\infty
		\frac{w_\infty(t)^2}{t^3}\,\dd t
		=O(s^{-2}).
		\]
		Hence, by \eqref{eq:growth-energy},
		\[
		\frac{(w_\infty)_s^2}{2}
		+\frac{|w_\infty|^{p+1}}{p+1}
		=E_\infty(s)
		+\frac{\hat a}{2s^2}w_\infty^2
		=O(s^{-2}).
		\]
		It follows that
		\[
		sE_\infty-\frac12w_\infty(w_\infty)_s
		\to0
		\qquad\text{as }s\to\infty.
		\]
		Letting $s\to\infty$ in
		\eqref{eq:growth-pohozaev-integral}, we obtain
		\[
		\int_0^\infty|w_\infty(t)|^{p+1}\,\dd t=0,
		\]
		which contradicts
		$\lim_{s\downarrow0}s^{-\kappa}w_\infty(s)=1$.
		Therefore $e_*>0$.
		This completes the proof. 
	\end{proof}
	
	\medbreak
	We next estimate the number of zeros of $w_k$
	near the origin and at infinity.
	For any interval $I\subset(0,\infty)$, let
	$N_k(I)$ denote the number of zeros of $w_k$
	in $I$.
	
	\begin{lemma}\label{lem:growth-ends}
		The following statements hold.
		\begin{enumerate}
			\item[(i)]
			There exists a constant $C>0$ such that
			\begin{equation}\label{eq:growth-head}
				N_k((0,\tau_-T_k])
				\le C(1+\tau_-T_k), 	\qquad 0<\tau_-\le1.
			\end{equation}
			for  all sufficiently
			large $k$.
			
			\item[(ii)]
			For every $\tau_->0$, there exists a
			constant $C_{\tau_-}>0$ such that
			\begin{equation}\label{eq:growth-tail}
				N_k([\tau_+T_k,\infty))
				\le1+C_{\tau_-}T_kE_k(\tau_+T_k),
				\qquad \tau_+\ge \tau_-,
			\end{equation}
			for  all
			sufficiently large $k$.
		\end{enumerate}
	\end{lemma}
	
	\begin{proof}
		
		(i) By \eqref{eq:growth-f-convergence}
		and $f_\infty(0)=1$, decreasing $\varepsilon$
		if necessary, we have
		\[
		w_k(s)>0
		\qquad\text{for }0<s\le\varepsilon
		\]
		for all sufficiently large $k$.
		Moreover, by \eqref{eq:growth-V-bound}
		and \eqref{eq:growth-uniform} with
		$\tau_+=1$, there exists a constant $C>0$,
		independent of $k$, such that
		\[
		|w_k|^{p-1}-V_k\le C
		\qquad\text{on }[\varepsilon,T_k].
		\] 
		Let $s'<s''$ be two consecutive zeros
		of $w_k$ in $[\varepsilon,T_k]$.
		Multiplying \eqref{eq:growth-w} by $w_k$
		and integrating by parts, we obtain,
		by the Poincar\'e inequality,
		\[
		\begin{aligned}
			\frac{\pi^2}{(s''-s')^2}
			\int_{s'}^{s''}w_k^2\,\dd s
			&\le\int_{s'}^{s''}(w_k)_s^2\,\dd s\\
			&=\int_{s'}^{s''}
			\big(|w_k|^{p-1}-V_k\big)w_k^2\,\dd s\\
			&\le C\int_{s'}^{s''}w_k^2\,\dd s.
		\end{aligned}
		\]
		Consequently,
		\[
		s''-s'\ge\frac{\pi}{\sqrt C}.
		\]
		It follows that
		\[
		N_k((0,\tau_-T_k])
		\le1+\frac{\sqrt C}{\pi}\tau_-T_k
		\qquad\text{for all }0<\tau_-\le1.
		\]
		This proves \eqref{eq:growth-head}.
		
		\medbreak
		
		(ii) Fix $\tau_->0$.
		By \eqref{eq:growth-potential}, we have
		\[
		\begin{aligned}
			V_k(s)
			&=\left(\frac{s}{T_k}\right)^{2c}
			\left(1+\frac{\hat a T_k^{2c}}{s^{2c+2}}\right), \quad 
			(V_k)_s(s)
			=\frac{2}{s}\left(\frac{s}{T_k}\right)^{2c}
			\left(c-\frac{\hat a T_k^{2c}}{s^{2c+2}}\right).
		\end{aligned}
		\]
		Since
		\[
		\sup_{s\ge\tau_-T_k}
		\frac{|\hat a|T_k^{2c}}{s^{2c+2}}
		=\frac{|\hat a|}{\tau_-^{2c+2}T_k^2}
		\to0
		\qquad\text{as }k\to\infty,
		\]
		we obtain, for all sufficiently large $k$,
		\begin{equation}\label{eq:growth-tail-potential}
			V_k(s)\ge\frac12
			\left(\frac{s}{T_k}\right)^{2c},
			\qquad
			(V_k)_s(s)\ge\frac{c}{s}
			\left(\frac{s}{T_k}\right)^{2c}, \quad \text{ 	for all }s\ge\tau_-T_k.
		\end{equation}
		Moreover, by \eqref{eq:bound-state-decay}
		and \eqref{eq:growth-rescaling}, we have
		\[
		\lim_{s\to\infty}E_k(s)=0.
		\]
		Thus, by \eqref{eq:growth-energy-derivative},
		$E_k$ is nonincreasing and nonnegative
		on $[\tau_-T_k,\infty)$.

		Let $s'<s''$ be two consecutive zeros
		of $w_k$ in $[\tau_+T_k,\infty)$,
		where $\tau_+\ge\tau_-$.
		We claim that
		\begin{equation}\label{eq:growth-energy-loss}
			E_k(s')-E_k(s'')
			\ge\frac{c_{\tau_-}}{T_k}
		\end{equation}
		for some constant $c_{\tau_-}>0$
		independent of $\tau_+$ and $k$. 	
		Without loss of generality,  we may assume that $w_k>0$
		on $(s',s'')$, and choose   $s_0\in(s',s'')$ such that
		\[
		M:=w_k(s_0)=\max_{s'\le s\le s''}w_k(s).
		\]
		Since $(w_k)_{ss}(s_0)\le0$, we obtain
		from \eqref{eq:growth-w} and
		\eqref{eq:growth-tail-potential} that
		\begin{equation}\label{eq:growth-maximum}
			M^{p-1}\ge V_k(s_0)
			\ge\frac12\left(\frac{s_0}{T_k}\right)^{2c}.
		\end{equation}
		On the other hand, since $V_k>0$ and
		$0\le w_k\le M$ on $[s',s'']$, we have
		\[
		(w_k)_{ss}=V_kw_k-w_k^p\ge-M^p.
		\]
		Since 
		$(w_k)_s(s_0)=0$, we obtain
		\[
		w_k(s)\ge M-\frac12M^p(s-s_0)^2
		\qquad\text{for }s_0\le s\le s''.
		\]
		Set $h_0:=M^{-(p-1)/2}$.
		Since $w_k(s'')=0$, we have
		$s''-s_0\ge\sqrt2 h_0$ and hence
		\[
		w_k(s)\ge\frac M2
		\qquad\text{for }s_0\le s\le s_0+h_0.
		\]
		Moreover, by \eqref{eq:growth-maximum},
		\[
		h_0\le\sqrt2
		\left(\frac{s_0}{T_k}\right)^{-c}
		\le\sqrt2\,\tau_-^{-c}.
		\]
		Since $s_0\ge\tau_-T_k\to\infty$,
		we have $s_0+h_0\le2s_0$ for all
		sufficiently large $k$. 
		
		It follows from
		\eqref{eq:growth-energy-derivative}
		and \eqref{eq:growth-tail-potential} that
		\[
		\begin{aligned}
			E_k(s')-E_k(s'')
			&\ge\frac12\int_{s_0}^{s_0+h_0}
			(V_k)_s w_k^2\,\dd s\\
			&\ge\frac{C}{T_k}
			\left(\frac{s_0}{T_k}\right)^{2c-1}
			M^2h_0\\
			&=\frac{C}{T_k}
			\left(\frac{s_0}{T_k}\right)^{2c-1}
			M^{(5-p)/2}\\
			&\ge\frac{C}{T_k}
			\left(\frac{s_0}{T_k}\right)^{
				\frac{c(p+3)}{p-1}-1},
		\end{aligned}
		\]
		where the last inequality follows from
		\eqref{eq:growth-maximum} and $p<p_S\le5$.
		Since $s_0/T_k\ge\tau_-$ and
		\[
		\frac{c(p+3)}{p-1}-1
		=\frac{n-1}{\hat\beta}-1>0,
		\]
		we obtain \eqref{eq:growth-energy-loss}.
		
		Finally, since $E_k(s)\to0$ as $s\to\infty$,
		we obtain from
		\eqref{eq:growth-energy-derivative} and
		\eqref{eq:growth-energy-loss} that
		\[
		\begin{aligned}
			E_k(\tau_+T_k)
			&=\frac12\int_{\tau_+T_k}^\infty
			(V_k)_s w_k^2\,\dd s\\
			&\ge\big(N_k([\tau_+T_k,\infty))-1\big)
			\frac{c_{\tau_-}}{T_k},
		\end{aligned}
		\]
		where the last inequality follows by
		summing over all pairs of consecutive
		zeros in $[\tau_+T_k,\infty)$.
		This proves \eqref{eq:growth-tail}
		and completes the proof. 
	\end{proof} 
	
	\medbreak
	
	Having estimated the number of zeros near
	the origin and at infinity in Lemma \ref{lem:growth-ends}, we now consider
	the zeros of $w_k$ in $[\tau_-T_k,\tau_+T_k]$,
	where $0<\tau_-<\tau_+<\infty$ are fixed.
	
	For this purpose, set
	\begin{equation}\label{eq:growth-slow}
		\tau:=\frac{s}{T_k},\qquad
		e_k(\tau):=E_k(T_k\tau),\qquad
		\widetilde V_k(\tau):=V_k(T_k\tau)
		=\frac{\hat a}{T_k^2\tau^2}+\tau^{2c}.
	\end{equation}
	We first establish the following compactness
	result for $\{e_k\}$.
	
	\begin{lemma}\label{lem:growth-compact}
		The sequence $\{e_k\}$ is relatively compact
		in $C_{\mathrm{loc}}(0,\infty)$.
		Moreover, if
		\begin{equation}\label{eq:growth-e-convergence}
			e_{k_j}\to e
			\qquad\text{in }C_{\mathrm{loc}}(0,\infty)
			\qquad\text{as }j\to\infty
		\end{equation}
		for some subsequence $\{e_{k_j}\}$,
		then $e$ is nonnegative, nonincreasing
		and satisfies
		\begin{equation}\label{eq:growth-initial}
			\lim_{\tau\downarrow0}e(\tau)=e_*,
		\end{equation}
		where $e_*>0$ is given by
		\eqref{eq:growth-energy-limit}.	
	\end{lemma}
	\begin{proof}
		By \eqref{eq:growth-energy-derivative} and
		\eqref{eq:growth-slow}, we have
		\[
		(e_k)_\tau(\tau)
		=-\frac12(\widetilde V_k)_\tau(\tau)
		w_k(T_k\tau)^2.
		\]
		Since $\widetilde V_k\to\tau^{2c}$
		in $C^1_{\mathrm{loc}}(0,\infty)$ as
		$k\to\infty$, it follows from
		\eqref{eq:growth-uniform} that both
		$e_k$ and $(e_k)_\tau$ are uniformly
		bounded on every compact subinterval
		of $(0,\infty)$.
		Hence, by the Arzel\`a--Ascoli theorem 
		and a diagonal argument, $\{e_k\}$ is
		relatively compact in
		$C_{\mathrm{loc}}(0,\infty)$.
		
		\medbreak
		
		Let $\{e_{k_j}\}$ be any subsequence
		satisfying \eqref{eq:growth-e-convergence}.
		For simplicity, we still denote this
		subsequence by $\{e_k\}$. 	
		As shown in the proof of
		Lemma~\ref{lem:growth-ends}\,\textup{(ii)},
		for every $\tau_->0$, $e_k$ is nonnegative
		and nonincreasing on $[\tau_-,\infty)$
		for all sufficiently large $k$.
		Passing to the limit, we conclude that
		$e$ is nonnegative and nonincreasing
		on $(0,\infty)$.
		
		It remains to prove \eqref{eq:growth-initial}.
		Fix $R\ge1$ and $0<\tau\le1$.
		For all sufficiently large $k$, we have
		$R\le T_k\tau\le T_k$.
		Thus, by \eqref{eq:growth-energy-derivative}
		and \eqref{eq:growth-uniform}, we obtain
		\[
		\begin{aligned}
			|e_k(\tau)-E_k(R)|
			&\le C\int_R^{T_k\tau}
			|(V_k)_s|\,\dd s\\
			&\le C\big(R^{-2}+\tau^{2c}\big),
		\end{aligned}
		\]
		where $C>0$ is independent of $R$,
		$\tau$ and $k$.
		Since $E_k(R)\to E_\infty(R)$ by
		\eqref{eq:growth-convergence} and
		\eqref{eq:growth-potential}, letting
		$k\to\infty$ and then $R\to\infty$,
		we deduce from \eqref{eq:growth-energy-limit}
		that
		\[
		|e(\tau)-e_*|\le C\tau^{2c}
		\qquad\text{for }0<\tau\le1.
		\]
		Since $c>0$, this proves
		\eqref{eq:growth-initial}.
	\end{proof}
	
	\vskip0.12in
	In what follows, we fix a subsequence
	satisfying \eqref{eq:growth-e-convergence}
	and still denote it by $\{e_k\}$.
	By Lemma~\ref{lem:growth-compact}, $e$ is
	continuous, nonnegative and nonincreasing,
	and satisfies
	\[
	\lim_{\tau\downarrow0}e(\tau)=e_*>0.
	\]
	Hence there exists $\tau_*\in(0,\infty]$
	such that
	\[
	\{\tau>0:e(\tau)>0\}=(0,\tau_*).
	\] 
	We next investigate the asymptotic number
	of zeros of $w_k$ in $[\tau_-T_k,\tau_+T_k]$,
	where $0<\tau_-<\tau_+<\tau_*$.

	\begin{lemma}\label{lem:growth-density}
		For any $0<\tau_-<\tau_+<\tau_*$,   along the subsequence, we have
		\begin{equation}\label{eq:growth-density}
			\lim_{k\to\infty}
			\frac{N_k([\tau_-T_k,\tau_+T_k])}{T_k}
			=\int_{\tau_-}^{\tau_+}
			\frac{\dd\tau}{\Lambda(e(\tau),\tau^{2c})},
		\end{equation}
		where, for $\bar E>0$ and $\bar V\ge0$,
		\begin{equation}\label{eq:growth-gap}
			\Lambda(\bar E,\bar V)
			:=2\int_0^{M_+}
			\frac{\dd a}{\sqrt{\Phi(a,\bar E,\bar V)}},
		\end{equation}
		and $M_+=M_+(\bar E,\bar V)$ is the
		unique positive zero of
		\begin{equation}\label{defiofPhi}
			\Phi(a,\bar E,\bar V)
			:=2\bar E+\bar V a^2
			-\frac{2}{p+1}|a|^{p+1}.
		\end{equation}
	\end{lemma}\begin{proof}
		We first show that $\Lambda(\bar E,\bar V)$
		is the distance between consecutive zeros
		of the solution of
		\begin{equation}\label{eq:growth-oscillator}
			\bar w_{ss}+|\bar w|^{p-1}\bar w
			=\bar V\bar w,
			\qquad
			\bar w(0)=0,\qquad
			\bar w_s(0)=\sqrt{2\bar E}.
		\end{equation}
		By conservation of energy, we have
		\begin{equation}\label{s12}
			\bar w_s^2=\Phi(\bar w,\bar E,\bar V).
		\end{equation} 
		Since $\Phi_a(a,\bar E,\bar V)
		=2a(\bar V-a^{p-1})$ for $a>0$, it follows that 
		$\Phi(\cdot,\bar E,\bar V)$ has a unique
		positive zero $M_+>\bar V^{1/(p-1)}$,
		which is simple.
		Moreover, since $\Phi(M_+,\bar E,\bar V)=0$,
		we have, for $0\le t\le1$,
		\begin{equation}\label{eq:growth-Phi-bound}
			\begin{aligned}
				\Phi(M_+t,\bar E,\bar V)
				&=2\bar E(1-t^{p+1})
				+\bar V M_+^2(t^2-t^{p+1})\ge2\bar E(1-t) .
			\end{aligned}
		\end{equation}
		Hence, setting $a=M_+t$ in
		\eqref{eq:growth-gap}, we obtain
		\[
		\Lambda(\bar E,\bar V)
		=2\int_0^1
		\frac{M_+\,\dd t}
		{\sqrt{\Phi(M_+t,\bar E,\bar V)}},
		\]
		where, by \eqref{eq:growth-Phi-bound},
		\[
		\frac{M_+}{\sqrt{\Phi(M_+t,\bar E,\bar V)}}
		\le\frac{M_+}{\sqrt{2\bar E}}(1-t)^{-1/2}.
		\]
		Since $M_+$ depends continuously on
		$\bar E$ and $\bar V$, it follows from
		the dominated convergence theorem that
		$\Lambda(\bar E,\bar V)$ is finite and continuous for
		$\bar E>0$ and $\bar V\ge0$. 
		
		For simplicity, write
		$\Lambda=\Lambda(\bar E,\bar V)$. Since $\bar w_s(0)>0$, it follows from \eqref{s12} 
		and \eqref{eq:growth-gap} that $\bar w$
		increases from $0$ to $M_+$ on $[0,\Lambda/2]$. Since
		\[
		\Phi(a,\bar E,\bar V)>0
		\qquad\text{for }0\le a<M_+,
		\]
		it follows from \eqref{s12} and
		$\bar w_s(0)>0$ that $\bar w_s$ remains
		positive until $\bar w$ reaches $M_+$.
		Hence
		\[
		s=\int_0^{\bar w(s)}
		\frac{\dd a}{\sqrt{\Phi(a,\bar E,\bar V)}}
		\]
		as long as $\bar w$ is increasing.
		By \eqref{eq:growth-gap}, $\bar w$ first
		reaches $M_+$ at $s=\Lambda/2$.
		In particular,
		\[
		\bar w(\Lambda/2)=M_+,\qquad
		\bar w_s(\Lambda/2)=0.
		\]
		By uniqueness for \eqref{eq:growth-oscillator},
		we have
		\[
		\bar w(\Lambda-s)=\bar w(s)
		\qquad\text{for }0\le s\le\Lambda.
		\]
		Thus $\Lambda$ is the first positive zero
		of $\bar w$ and
		\[
		\bar w_s(\Lambda)=-\bar w_s(0).
		\]
		By using uniqueness once more, we obtain
		\[
		\bar w(s+\Lambda)=-\bar w(s)
		\qquad\text{for all }s\ge0.
		\]
		Consequently, $\bar w$ is periodic with
		period $2\Lambda$, and the distance between
		consecutive zeros  of $\bar w$  is $\Lambda$.

		\medbreak
		
		We next establish uniform bounds on the
		distance between consecutive zeros of
		$w_k$ in $[\tau_-T_k,\tau_+T_k]$.
		Since $e$ is nonincreasing and
		$e(\tau_+)>0$, it follows from
		\eqref{eq:growth-e-convergence} that
		\begin{equation}\label{eq:growth-energy-positive}
			E_k(s)\ge\frac12e(\tau_+)>0
			\qquad\text{on }[\tau_-T_k,\tau_+T_k]
		\end{equation}
		for all sufficiently large $k$.  As in \eqref{eq:osc-polar}, we choose
		a continuous function $\theta_k$ such that
		\[
		(\cos\theta_k,\sin\theta_k)
		=\frac{1}
		{\sqrt{(w_k)_s^2+w_k^2}}((w_k)_s,w_k).
		\]
		By \eqref{eq:growth-w} and
		\eqref{eq:growth-energy}, we obtain
		\[
		\begin{aligned}
			(\theta_k)_s
			&=\frac{(w_k)_s^2-w_k(w_k)_{ss}}
			{(w_k)_s^2+w_k^2} =\frac{2E_k+\dfrac{p-1}{p+1}|w_k|^{p+1}}
			{(w_k)_s^2+w_k^2}.
		\end{aligned}
		\]
		Moreover, by \eqref{eq:growth-uniform}
		and \eqref{eq:growth-energy-positive},
		\[
		0<e(\tau_+)\le2E_k
		\le C\big((w_k)_s^2+w_k^2\big)\le C.
		\]
		Consequently,
		\begin{equation}\label{eq:growth-angle-bound}
			0<C_1\le(\theta_k)_s\le C_2
			\qquad\text{on }[\tau_-T_k,\tau_+T_k],
		\end{equation}
		where $C_1,C_2>0$ are independent of $k$.
		\medbreak
		Denote the zeros of $w_k$ in this interval by
		\[
		s_{k,1}<\cdots<s_{k,N},
		\qquad N:=N_k([\tau_-T_k,\tau_+T_k]),
		\]
		and set
		\[
		\Delta_i:=s_{k,i+1}-s_{k,i},
		\qquad i=1,\ldots,N-1.
		\]
		Since $\theta_k$ is strictly increasing and
		\[
		w_k(s)=0
		\quad\Longleftrightarrow\quad \sin\theta_k(s)=0\quad\Longleftrightarrow\quad
		\theta_k(s)\in\pi\mathbb Z,
		\]
		we have
		\[
		\theta_k(s_{k,i+1})-\theta_k(s_{k,i})=\pi.
		\]
		It follows from \eqref{eq:growth-angle-bound}
		that
		\begin{equation}\label{eq:growth-gap-bound}
			\frac{\pi}{C_2}\le\Delta_i
			\le\frac{\pi}{C_1},
			\qquad i=1,\ldots,N-1.
		\end{equation}    
		Moreover, since $w_k$ has no zeros in
		$(\tau_-T_k,s_{k,1})$ or
		$(s_{k,N},\tau_+T_k)$, the increase of
		$\theta_k$ on each of these intervals
		is at most $\pi$.
		Hence
		\begin{equation}\label{eq:growth-end-gaps}
			s_{k,1}-\tau_-T_k\le\frac{\pi}{C_1},
			\qquad
			\tau_+T_k-s_{k,N}\le\frac{\pi}{C_1}.
		\end{equation}
		Furthermore, summing the lower bound in
		\eqref{eq:growth-gap-bound}, we obtain
		\[
		(N-1)\frac{\pi}{C_2}
		\le s_{k,N}-s_{k,1}
		\le(\tau_+-\tau_-)T_k,
		\]
		and hence $N=O(T_k)$.
		\medbreak
		
		We now derive a more precise estimate
		for $\Delta_i$.
		Set
		\[
		E_i^*:=E_k(s_{k,i}),\qquad
		V_i^*:=V_k(s_{k,i}),
		\qquad i=1,\ldots,N.
		\]
		We claim that
		\begin{equation}\label{eq:growth-one-gap}
			\Delta_i=\Lambda(E_i^*,V_i^*)+o(1) \quad \text{ uniformly for }1\le i<N \text{ as }k\to\infty.
		\end{equation}
		Suppose, to the contrary, that there exist
		$\varepsilon_0>0$ and a sequence of indices
		$i=i(k)$ such that, passing to a subsequence,
		\begin{equation}\label{eq:growth-gap-contradiction}
			|\Delta_i-\Lambda(E_i^*,V_i^*)|
			\ge\varepsilon_0.
		\end{equation}
		Since $s_{k,i}/T_k\in[\tau_-,\tau_+]$,
		passing to a further subsequence, we may
		assume that
		\[
		\frac{s_{k,i}}{T_k}\to\bar\tau
		\in[\tau_-,\tau_+], \quad \text{ as } k \to\infty.
		\]
		It follows from \eqref{eq:growth-slow} and
		\eqref{eq:growth-e-convergence} that
		\[
		E_i^*\to\bar E:=e(\bar\tau)>0,\qquad
		V_i^*\to\bar V:=\bar\tau^{2c}>0, \quad \text{ as } k \to\infty.
		\]
		Moreover, by \eqref{eq:growth-gap-bound},
		we may also assume that
		\[
		\Delta_i\to\Delta>0, \quad \text{ as } k \to\infty.
		\]
		Set
		\[
		\widetilde w_k(s):=\pm w_k(s_{k,i}+s),
		\]
		where the sign is chosen so that
		$\widetilde w_k>0$ on $(0,\Delta_i)$.
		By \eqref{eq:growth-w} and
		\eqref{eq:growth-energy}, we have
		\[
		(\widetilde w_k)_{ss}
		+|\widetilde w_k|^{p-1}\widetilde w_k
		=V_k(s_{k,i}+s)\widetilde w_k,
		\]
		with
		\[
		\widetilde w_k(0)=0,\qquad
		(\widetilde w_k)_s(0)
		=\sqrt{2E_i^*}\to\sqrt{2\bar E}.
		\]
		Moreover, by \eqref{eq:growth-slow},
		\[
		V_k(s_{k,i}+s)
		=\widetilde V_k\left(
		\frac{s_{k,i}}{T_k}+\frac{s}{T_k}
		\right)
		\to\bar\tau^{2c}=\bar V
		\]
		uniformly on every bounded interval
		of $s\ge0$.
		Thus, by continuous dependence on the
		initial data and the coefficients,
		\begin{equation}\label{eq:growth-translation}
			\widetilde w_k\to\bar w
			\qquad\text{in }C^1_{\mathrm{loc}}([0,\infty)),
		\end{equation}
		where $\bar w$ is the solution of
		\eqref{eq:growth-oscillator}.
		
		Since $\widetilde w_k(\Delta_i)=w_k(s_{k,i+1})=0$ and
		$\widetilde w_k>0$ on $(0,\Delta_i)$,
		it follows from \eqref{eq:growth-translation}
		and $\Delta_i\to\Delta$ that
		\[
		\bar w(\Delta)=0,\qquad
		\bar w(s)\ge0
		\qquad\text{for }0<s<\Delta.
		\] 
		Since all zeros of $\bar w$ are simple,
		we have $\bar w>0$ on $(0,\Delta)$.
		Thus $\Delta$ is the first positive zero
		of $\bar w$, and hence
		\[
		\Delta=\Lambda(\bar E,\bar V).
		\]
		By the continuity of $\Lambda$, we obtain
		\[
		\Delta_i-\Lambda(E_i^*,V_i^*)
		\to\Delta-\Lambda(\bar E,\bar V)=0,
		\]
		contradicting \eqref{eq:growth-gap-contradiction}.
		This proves \eqref{eq:growth-one-gap}.

		\medbreak
		
		Finally, by \eqref{eq:growth-gap-bound}
		and \eqref{eq:growth-one-gap},
		\[
		\frac{\Delta_i}{\Lambda(E_i^*,V_i^*)}
		=1+o(1)
		\]
		uniformly for $1\le i<N$.
		Since $N=O(T_k)$, summing over
		$i=1,\ldots,N-1$ gives
		\[
		\frac{N}{T_k}
		=\sum_{i=1}^{N-1}
		\frac{\Delta_i}{T_k}
		\frac{1}{\Lambda(E_i^*,V_i^*)}+o(1).
		\]
		Set $\tau_{k,i}:=s_{k,i}/T_k$.
		By \eqref{eq:growth-slow}, we have
		\[
		E_i^*=e_k(\tau_{k,i}),\qquad
		V_i^*=\widetilde V_k(\tau_{k,i}).
		\]
		Since $e_k\to e$ and
		$\widetilde V_k\to\tau^{2c}$ uniformly
		on $[\tau_-,\tau_+]$, we deduce from the continuity
		of $\Lambda$  that 
		\begin{equation}\label{op23}
			\frac{N}{T_k}
			=\sum_{i=1}^{N-1}
			\frac{\tau_{k,i+1}-\tau_{k,i}}
			{\Lambda(e(\tau_{k,i}),\tau_{k,i}^{2c})}
			+o(1).
		\end{equation} 
		Moreover, by \eqref{eq:growth-gap-bound}
		and \eqref{eq:growth-end-gaps},
		\[
		\max_{1\le i<N}
		(\tau_{k,i+1}-\tau_{k,i})\to0,
		\qquad
		\tau_{k,1}\to\tau_-,
		\qquad
		\tau_{k,N}\to\tau_+.
		\]
		Passing to the limit in \eqref{op23}, we obtain
		\[
		\lim_{k\to\infty}\frac{N}{T_k}
		=\int_{\tau_-}^{\tau_+}
		\frac{\dd\tau}{\Lambda(e(\tau),\tau^{2c})}.
		\]
		This proves \eqref{eq:growth-density}.
	\end{proof}
	\vskip0.12in
	To show that \eqref{eq:growth-density} holds
	for the full sequence, it suffices to prove
	that the limiting energy $e$ is independent
	of the chosen subsequence. For $\bar E>0$ and $\bar V\ge0$, we define the
	action $\mathcal J(\bar E,\bar V)$ as half the
	area enclosed by the periodic orbit of
	\eqref{eq:growth-oscillator} in the phase plane
	(cf.~\cite[Section~2]{FMT2006}), namely,
	\[
	\mathcal J(\bar E,\bar V)
	:=2\int_0^{M_+}
	\sqrt{\Phi(a,\bar E,\bar V)}\,\dd a.
	\]
	We shall prove that $\mathcal J(e(\tau),\tau^{2c})$
	is constant on $(0,\tau_*)$ by estimating the
	variation of the action over successive nodal
	intervals.
	
	To this end, we first compute the partial
	derivatives of $\mathcal J$.  Since $M_+$ is a simple zero of
	$\Phi(\cdot,\bar E,\bar V)$, it depends smoothly
	on $\bar E$ and $\bar V$.
	As in the proof of Lemma~\ref{lem:growth-density},
	we make the change of variables $a=M_+t$.
	By \eqref{eq:growth-Phi-bound}, the parameter derivatives
	of the transformed integrand are bounded by $C(1-t)^{-1/2}$
	locally uniformly in $(\bar E,\bar V)\in(0,\infty)^2$.
	Hence $\mathcal J\in C^1((0,\infty)^2)$.
	Writing $\Lambda=\Lambda(\bar E,\bar V)$ and using
	$\Phi(M_+,\bar E,\bar V)=0$, we obtain
	\begin{equation}\label{eq:growth-action-derivatives}
		\begin{aligned}
			\mathcal J_{\bar E}(\bar E,\bar V)
			&=2\int_0^{M_+}
			\frac{\dd a}{\sqrt{\Phi(a,\bar E,\bar V)}}
			=\Lambda,\\
			\mathcal J_{\bar V}(\bar E,\bar V)
			&=\int_0^{M_+}
			\frac{a^2\,\dd a}{\sqrt{\Phi(a,\bar E,\bar V)}}
			=\frac12\int_0^\Lambda \bar w(s)^2\,\dd s.
		\end{aligned}
	\end{equation}
	The last equality follows by setting $a=\bar w(s)$
	on $[0,\Lambda/2]$ and using \eqref{s12} and the
	symmetry of $\bar w$ about $s=\Lambda/2$.
	
	\begin{lemma}\label{lem:growth-invariant}
		For any $0<\tau_-<\tau_+<\tau_*$, we have
		\begin{equation}\label{eq:growth-invariant}
			\mathcal J(e(\tau_-),\tau_-^{2c})
			=\mathcal J(e(\tau_+),\tau_+^{2c}).
		\end{equation}
		
	\end{lemma}
	\begin{proof}
		We use the notation introduced in the
		proof of Lemma~\ref{lem:growth-density}. 	In view of \eqref{eq:growth-energy-derivative},
		we first estimate the integral of $w_k^2$
		between consecutive zeros of $w_k$.
		We claim that
		\begin{equation}\label{eq:growth-square-integral}
			\int_{s_{k,i}}^{s_{k,i+1}}w_k^2\,\dd s
			=2\mathcal J_{\bar V}(E_i^*,V_i^*)+o(1) \quad \text{ uniformly for }1\le i<N \text{ as }k\to\infty.
		\end{equation}
		Indeed, for any sequence of indices
		$i=i(k)$ with $1\le i<N$, passing to
		a subsequence, we may assume that
		\[
		\tau_{k,i}\to\bar\tau\in[\tau_-,\tau_+].
		\]
		As in the proof of \eqref{eq:growth-one-gap},
		we have
		\[
		E_i^*\to\bar E:=e(\bar\tau)>0,\qquad
		V_i^*\to\bar V:=\bar\tau^{2c}>0,	\qquad\Delta_i\to\Lambda(\bar E,\bar V).
		\] 
		It follows from \eqref{eq:growth-translation}
		and \eqref{eq:growth-action-derivatives} that
		\[
		\begin{aligned}
			\int_{s_{k,i}}^{s_{k,i+1}}w_k^2\,\dd s
			&=\int_0^{\Delta_i}
			\widetilde w_k(s)^2\,\dd s \to\int_0^{\Lambda(\bar E,\bar V)}
			\bar w(s)^2\,\dd s =2\mathcal J_{\bar V}(\bar E,\bar V).
		\end{aligned}
		\]
		Since $\mathcal J_{\bar V}$ is continuous
		and the sequence of indices was arbitrary,
		this proves \eqref{eq:growth-square-integral}.
		
		\medbreak
		
		We next estimate the changes in $E_k$
		and $V_k$ between consecutive zeros of $w_k$.
		By \eqref{eq:growth-potential}, we have
		\[
		(V_k)_s=O(T_k^{-1}),\qquad
		(V_k)_{ss}=O(T_k^{-2})  \quad \text{ uniformly  on }[\tau_-T_k,\tau_+T_k].
		\]
		Since $\Delta_i$ is uniformly bounded
		by \eqref{eq:growth-gap-bound},   using the  mean
		value theorem, we obtain
		\[
		(V_k)_s(s)
		=(V_k)_s(s_{k,i})+O(T_k^{-2})
		\qquad\text{for }s_{k,i}\le s\le s_{k,i+1}.
		\]
		Integrating \eqref{eq:growth-energy-derivative}
		from $s_{k,i}$ to $s_{k,i+1}$ and using
		\eqref{eq:growth-uniform} and
		\eqref{eq:growth-square-integral}, we obtain
		\begin{equation}\label{eq:growth-energy-change}
			\begin{aligned}
				E_{i+1}^*-E_i^*
				&=-\frac12
				\int_{s_{k,i}}^{s_{k,i+1}}
				(V_k)_s w_k^2\,\dd s\\
				&=-\frac12(V_k)_s(s_{k,i})
				\int_{s_{k,i}}^{s_{k,i+1}}
				w_k^2\,\dd s+O(T_k^{-2})\\
				&=-(V_k)_s(s_{k,i})
				\mathcal J_{\bar V}(E_i^*,V_i^*)
				+o(T_k^{-1}) \quad \text{ uniformly for }1\le i<N .
			\end{aligned}
		\end{equation}
		Similarly, by \eqref{eq:growth-one-gap}
		and \eqref{eq:growth-action-derivatives},
		we have
		\begin{equation}\label{eq:growth-potential-change}
			\begin{aligned}
				V_{i+1}^*-V_i^*
				&=(V_k)_s(s_{k,i})\Delta_i
				+O(T_k^{-2})\\
				&=(V_k)_s(s_{k,i})
				\mathcal J_{\bar E}(E_i^*,V_i^*)
				+o(T_k^{-1}) \quad \text{ uniformly for }1\le i<N .
			\end{aligned}
		\end{equation} 
		Since $e(\tau_+)>0$ and $\tau_->0$,
		it follows from \eqref{eq:growth-slow}
		and \eqref{eq:growth-e-convergence} that
		the pairs $(E_i^*,V_i^*)$ lie in a fixed
		compact subset of $(0,\infty)^2$ for all
		sufficiently large $k$.
		Thus, by Taylor's formula,
		\eqref{eq:growth-energy-change} and
		\eqref{eq:growth-potential-change},
		we obtain
		\[
		\begin{aligned}
			& \mathcal J(E_{i+1}^*,V_{i+1}^*)
			-\mathcal J(E_i^*,V_i^*) \\
			& =
			\mathcal J_{\bar E}(E_i^*,V_i^*)
			(E_{i+1}^*-E_i^*) +
			\mathcal J_{\bar V}(E_i^*,V_i^*)
			(V_{i+1}^*-V_i^*)+o(T_k^{-1})\\
			& =o(T_k^{-1})\quad \text{ uniformly for }1\le i<N .
		\end{aligned}
		\]  
		Since $N=O(T_k)$, summing over
		$i=1,\ldots,N-1$, we have 
		\begin{equation}\label{eq:growth-action-change}
			\mathcal J(E_N^*,V_N^*)
			-\mathcal J(E_1^*,V_1^*)=o(1).
		\end{equation} 	
		Finally, by \eqref{eq:growth-end-gaps},
		we have
		\[
		\tau_{k,1}\to\tau_-,
		\qquad
		\tau_{k,N}\to\tau_+.
		\]
		Recalling that $	E_i^*=e_k(\tau_{k,i})$ and $	V_i^*=\widetilde V_k(\tau_{k,i})$, 
		we deduce from \eqref{eq:growth-slow}
		and \eqref{eq:growth-e-convergence} that
		\[
		\begin{aligned}
			(E_1^*,V_1^*)
			&\to(e(\tau_-),\tau_-^{2c}), 
			(E_N^*,V_N^*)
			\to(e(\tau_+),\tau_+^{2c}).
		\end{aligned}
		\]
		Passing to the limit in
		\eqref{eq:growth-action-change}, we obtain
		\eqref{eq:growth-invariant}.  
		This completes the proof.
	\end{proof}
	
	We are now ready to prove
	Theorem~\ref{thm:shoot-asymptotic}.

	\begin{proof}[\bf Proof of
		Theorem~\ref{thm:shoot-asymptotic}]
		
		We first show that $e$ and $\tau_*$
		are independent of the chosen subsequence. By Lemma~\ref{lem:growth-invariant},
		$\mathcal J(e(\tau),\tau^{2c})$ is constant
		on $(0,\tau_*)$.
		To determine this constant, we extend
		$\mathcal J$ to $\bar E\ge0$ and
		$\bar V\ge0$ by setting
		\begin{equation}\label{eq:growth-action}
			\mathcal J(\bar E,\bar V)
			:=2\int_0^\infty
			\big(\Phi(a,\bar E,\bar V)\big)_+^{1/2}
			\,\dd a,
			\qquad\text{for } \bar E\ge0,~\bar V\ge0.
		\end{equation} 
		Since $p>1$, the integrand in
		\eqref{eq:growth-action} is uniformly bounded
		and vanishes for all sufficiently large $a$
		whenever $\bar E$ and $\bar V$ are bounded.
		Thus, by the dominated convergence theorem,
		$\mathcal J$ is continuous on $[0,\infty)^2$.
		Moreover, it follows directly from
		\eqref{eq:growth-action} that $\mathcal J$
		is strictly increasing in $\bar E$ for
		each fixed $\bar V\ge0$.      
		
		Letting $\tau\downarrow0$ and using
		\eqref{eq:growth-initial}, we obtain
		\begin{equation}\label{eq:growth-action-limit}
			\mathcal J(e(\tau),\tau^{2c})
			=\mathcal J(e_*,0)
			\qquad\text{for }0<\tau<\tau_*.
		\end{equation}
		On the other hand,    taking
		$a=\bar V^{1/(p-1)}t$, we obtain
		\[
		\mathcal J(0,\bar V)
		=\bar V^{\frac{p+3}{2(p-1)}}
		\mathcal J(0,1).
		\]
		In particular,
		\begin{equation}\label{ty12}
			\mathcal J(0,\tau^{2c})
			=\tau^{\frac{c(p+3)}{p-1}}
			\mathcal J(0,1)\to\infty
			\qquad\text{as }\tau\to\infty.
		\end{equation}
		Since $e(\tau)>0$ on $(0,\tau_*)$,
		it follows from \eqref{eq:growth-action-limit}
		that
		\[
		\mathcal J(0,\tau^{2c})
		<\mathcal J(e(\tau),\tau^{2c})
		=\mathcal J(e_*,0).
		\]
		Consequently, $\tau_*<\infty$. 
		By continuity, $e(\tau_*)=0$.
		Letting $\tau\uparrow\tau_*$ in
		\eqref{eq:growth-action-limit}, we obtain
		\[
		\mathcal J(0,\tau_*^{2c})
		=\mathcal J(e_*,0).
		\]
		Hence, from \eqref{ty12}
		\begin{equation}\label{eq:growth-tau-star}
			\tau_*=
			\left(
			\frac{\mathcal J(e_*,0)}
			{\mathcal J(0,1)}
			\right)^{\frac{p-1}{c(p+3)}}.
		\end{equation}
		By \eqref{eq:growth-tau-star}, $\tau_*$
		is independent of the chosen subsequence.
		Moreover, since $\mathcal J$ is strictly
		increasing in its first variable,
		\eqref{eq:growth-action-limit} uniquely determines $e(\tau)$
		for every $0<\tau<\tau_*$.
		Since $e(\tau)=0$ for $\tau\ge\tau_*$,
		all subsequential limits of $\{e_k\}$ coincide.
		Thus, by the relative compactness of
		$\{e_k\}$ established in
		Lemma~\ref{lem:growth-compact}, we obtain
		\[
		e_k\to e
		\qquad\text{in }C_{\mathrm{loc}}(0,\infty)
		\qquad\text{as }k\to\infty.
		\]
		Consequently, \eqref{eq:growth-density}
		holds for the full sequence.    
		\medbreak
		
		It remains to prove \eqref{eq:growth-goal}.
		Fix
		\[
		0<\tau_-<\min\{1,\tau_*/2\},
		\qquad
		\tau_*/2<\tau_+<\tau_*.
		\]
		Since $w_k$ has exactly $k$ positive
		zeros, we have
		\[
		\begin{aligned}
			0&\le k-N_k([\tau_-T_k,\tau_+T_k]) \le N_k((0,\tau_-T_k])
			+N_k([\tau_+T_k,\infty)).
		\end{aligned}
		\]
		Since $\tau_-<1$ and $\tau_+>\tau_*/2$,
		it follows from \eqref{eq:growth-head}
		and \eqref{eq:growth-tail} that
		\[
		0\le\frac{k}{T_k}
		-\frac{N_k([\tau_-T_k,\tau_+T_k])}{T_k}
		\le C\left(
		\frac1{T_k}+\tau_-+e_k(\tau_+)
		\right),
		\]
		where $C>0$ is independent of
		$\tau_-$, $\tau_+$ and $k$.  Letting $k\to\infty$ and using
		\eqref{eq:growth-density}, we obtain
		\[
		\begin{aligned}
			\int_{\tau_-}^{\tau_+}
			\frac{\dd\tau}{\Lambda(e(\tau),\tau^{2c})}
			&\le\liminf_{k\to\infty}\frac{k}{T_k} \le\limsup_{k\to\infty}\frac{k}{T_k}\\
			&\le\int_{\tau_-}^{\tau_+}
			\frac{\dd\tau}{\Lambda(e(\tau),\tau^{2c})}
			+C\big(\tau_-+e(\tau_+)\big).
		\end{aligned}
		\]
		In particular,
		\[
		0<\liminf_{k\to\infty}\frac{k}{T_k}
		\le\limsup_{k\to\infty}\frac{k}{T_k}
		<\infty.
		\]
		Letting $\tau_-\downarrow0$ and
		$\tau_+\uparrow\tau_*$, and recalling
		that $e(\tau_*)=0$, we conclude that
		\begin{equation}\label{eq:growth-total}
			\lim_{k\to\infty}\frac{k}{T_k}
			=D_*:=
			\int_0^{\tau_*}
			\frac{\dd\tau}{\Lambda(e(\tau),\tau^{2c})}
			\in(0,\infty).
		\end{equation}
		This proves \eqref{eq:growth-goal}.
		
		Finally, by \eqref{eq:growth-scale},
		we have
		\[
		\begin{aligned}
			\alpha_k(\lambda)
			&=\hat\beta^{-\kappa}
			(\hat\beta T_k)^{\gamma_\lambda}  \sim\hat\beta^{-\kappa}
			\left(\frac{\hat\beta}{D_*}\right)^{
				\gamma_\lambda}k^{\gamma_\lambda}
		\end{aligned}
		\]
		as $k\to\infty$.
		Thus \eqref{eq:shoot-law} holds with
		\begin{equation}\label{defiCnp}
			C_{n,p,\lambda}
			:=\hat\beta^{-\kappa}
			\left(\frac{\hat\beta}{D_*}\right)^{
				\gamma_\lambda}>0.
		\end{equation}
		This completes the proof.
	\end{proof}
	
	\begin{proof}[\bf Proof of Corollary~\ref{cor:free-growth}]
		For $n\ge3$, the conclusion follows immediately
		from Theorem~\ref{thm:shoot-asymptotic} with
		$\lambda=0$ and the identity \eqref{id1}. 
		It remains to consider the case $n=2$.
		We follow the proof of
		Theorem~\ref{thm:shoot-asymptotic},
		indicating only the modifications needed
		in this case. 
		
		Set $\alpha_k=u_k(0)$.   The proof of
		Lemma~\ref{lem:infinity} applies equally well
		in dimension two with $\lambda=0$ and
		$\mu_1=-1/4$. Thus $u_k$ and $u_k'$ decay
		exponentially at infinity.
		By \eqref{eq:radial-energy-derivative}, the
		radial energy decreases to zero. Consequently,
		$F(\alpha_k)>0$ and
		$F(u_k(r))\le F(\alpha_k)$ for all $r\ge0$.
		Since $F$ is strictly increasing on $[1,\infty)$,
		we obtain
		\begin{equation}\label{id2}
			\alpha_k>1,\qquad
			\|u_k\|_{L^\infty(\R^2)}=\alpha_k.
		\end{equation}    
		In this case, the parameters in
		\eqref{eq:growth-rescaling}--\eqref{eq:growth-T}
		reduce to   
		\[
		\kappa=\frac12,\qquad
		\hat a=-\frac14,\qquad
		c=\frac{p-1}{4},\qquad
		T_k=\alpha_k^2.
		\]
		and  the rescaling takes the form
		\[ 
		r=\frac{s}{1+c}\left(\frac{s}{T_k}\right)^c,
		\qquad
		f_k(s)=\frac{u_k(r)}{\alpha_k},
		\qquad
		w_k(s)=\sqrt{s}\,f_k(s).
		\]
		By \eqref{id2},
		we have $|f_k|\le1$. Integrating
		\eqref{eq:growth-f} yields
		\[
		|f_k'(s)|\le Cs^{1+2c},\qquad 0<s\le1,
		\]
		uniformly in $k$. In particular, $w_k>0$
		on $(0,\varepsilon]$ and $E_k(\varepsilon)\le C$
		for some $\varepsilon>0$ independent of $k$.
		Since  $u_k,u_k'$ decay exponentially
		as in Lemma~\ref{lem:infinity},  we have  $E_k(s)\to0$ as $s\to\infty$. Then 
		it follows from \eqref{eq:growth-energy-derivative} and  $V_k'>0$ that 
		$E_k$ decreases to zero. Thus
		\eqref{eq:growth-uniform} and \eqref{eq:growth-head}
		follow as before for all $T_k>1$.
		\medbreak
		We next verify \eqref{eq:growth-tail}.
		The only modification needed in the proof of
		Lemma~\ref{lem:growth-ends}\,\textup{(ii)}
		is that an upper bound for $M$ is also required
		when $p>5$. We first take $\tau_-=\tau_+=1$,
		so that \eqref{eq:growth-tail-potential} holds
		for every $T_k>1$.  With the notation of that
		proof, set $x=s_0/T_k\ge1$. Since
		$0\le E_k(s_0)\le C$, we have
		\[
		\frac{x^{2c}}4
		\le\frac{M^{p-1}}{p+1}
		=\frac{V_k(s_0)}2+\frac{E_k(s_0)}{M^2}
		\le\frac{x^{2c}}2+\frac{C}{M^2}.
		\]
		Consequently, there exists a constant $C>1$,
		independent of $k$ and $x$, such that
		\[
		C^{-1}x^{1/2}\le M\le Cx^{1/2},
		\qquad
		C^{-1}x^{-c}\le h_0\le Cx^{-c}.
		\]Since $s_0\ge T_k>1$ and $h_0\le Cx^{-c}\le C$,
		we have
		\[
		s_0+h_0\le (1+C)s_0.
		\]
		Thus, arguing as in the proof of
		\eqref{eq:growth-energy-loss}, we obtain
		\[
		E_k(s')-E_k(s'')
		\ge\frac{C}{T_k}x^{2c-1}M^{(5-p)/2}
		\ge\frac{C'}{T_k}x^c
		\ge\frac{C'}{T_k}.
		\]  
		Summing over consecutive nodal intervals and
		using \eqref{eq:growth-head}, we obtain
		$k\le C(1+T_k)$. In particular,
		$T_k\to\infty$ as $k\to\infty$.   Then  for each fixed $\tau_->0$,
		\eqref{eq:growth-tail-potential} holds on
		$[\tau_-T_k,\infty)$ for all sufficiently large $k$.
		Repeating the above argument with $x\ge\tau_-$,
		we obtain \eqref{eq:growth-tail} uniformly for
		$\tau_+\ge\tau_-$. 
		\medbreak
		It remains to verify Lemma~\ref{lem:growth-energy}
		for $\kappa=1/2$.
		For $k=\infty$, the right-hand side of
		\eqref{eq:growth-f} is integrable near the origin
		whenever $f_\infty$ is bounded.
		Hence $sf_\infty'(s)$ has a finite limit as
		$s\downarrow0$. This limit must be zero, since
		otherwise $f_\infty$ would diverge logarithmically.
		Thus \eqref{eq:growth-f-derivative} remains valid,
		and the same contraction argument gives
		\eqref{eq:growth-f-convergence}.
		
		Since $2\kappa=1$, the estimate
		$O(s^{2\kappa-1})$ used in the proof of
		Lemma~\ref{lem:growth-energy} no longer suffices.
		However, substituting $w_\infty=\sqrt{s}\,f_\infty$,
		we obtain
		\[
		sE_\infty-\frac12w_\infty w_\infty'
		=\frac12(sf_\infty')^2
		+\frac{s}{p+1}|w_\infty|^{p+1}
		\to0
		\qquad\text{as }s\downarrow0.
		\]
		Hence \eqref{eq:growth-pohozaev-integral}
		continues to hold.
		The remainder of the proof of
		Lemma~\ref{lem:growth-energy} and the subsequent
		arguments leading to \eqref{eq:growth-total}
		apply without further changes.
		Therefore,
		\[
		\lim_{k\to\infty}\frac{k}{\alpha_k^2}
		=\lim_{k\to\infty}\frac{k}{T_k}
		=D_*\in(0,\infty).
		\]
		Together with \eqref{id2}, this proves
		\eqref{eq:free-growth} with $C_{2,p}=D_*^{-1/2}$.

	\end{proof}
	
	\section{Nondegeneracy and variational properties of bound states}
	\label{sec:spectral}
	Throughout this section, we assume that
	\eqref{eq:range} holds.
	In Subsection~\ref{sec:index}, we prove
	Theorem~\ref{thm:lin}, which establishes
	the radial nondegeneracy of bound states
	and determines their radial Morse indices
	in terms of the number of nodes.
	In Subsection~\ref{sec:action}, we compare
	the action levels of bound states with
	different numbers of nodes and prove
	Theorem~\ref{cor:action}.
	Finally, in Subsection~\ref{sec:branch},
	we prove Theorem~\ref{thm:branch}.
	
	\subsection{Radial nondegeneracy and the Morse index}
	\label{sec:index}
	We use two properties of the shooting variation
	$\eta$ established in Lemmas~\ref{lem:variation-infinity}
	and~\ref{cor:interlacing}.
	\begin{proof}[\bf Proof of Theorem~\ref{thm:lin}]
		Let $u=u(\cdot,\alpha)$ be a bound state of \eqref{eq:main}
		with exactly $k$ nodes and  $\alpha =\alpha_\lambda(u)>0$.  
		By Lemma~\ref{lem:linearized-origin}, every element of
		$\ker\mathcal L_{\lambda,u}$ is a constant multiple
		of $\eta$. Since $\eta\notin H$ by
		Lemma~\ref{lem:variation-infinity}, we obtain
		\begin{equation}\label{eq:radial-nondegeneracy}
			\ker\mathcal L_{\lambda,u}=\{0\}.
		\end{equation}	
		By Hardy's inequality  \eqref{eq:hardy} and the Lax--Milgram theorem,
		the operator $-\Delta-\lambda|x|^{-2}+1$
		is an isomorphism from $H$ onto $H^*$.
		Moreover, the map
		\[
		H\longrightarrow H^*,\qquad
		\varphi\longmapsto p|u|^{p-1}\varphi
		\]
		is compact by the compact embedding
		$H\hookrightarrow L^{p+1}(\R^n)$ and
		H\"older's inequality.
		Thus the Fredholm alternative and
		\eqref{eq:radial-nondegeneracy} imply that
		$\mathcal L_{\lambda,u}\colon H\to H^*$
		is an isomorphism.
		
		\medbreak
		
		We next prove \eqref{eq:morse}.
		Let $\mathfrak q_u$ denote the quadratic form
		associated with \eqref{eq:lin}, namely
		\[
		\mathfrak q_u[\varphi]
		:=\mathfrak a_\lambda[\varphi]
		-p\int_{\R^n}|u|^{p-1}\varphi^2\,\dd x,
		\qquad \varphi\in H, 
		\]
		where  $\mathfrak a_\lambda$ is defined in \eqref{defiofquaratic}. For the lower bound we test on each nodal domain separately,
		as in the Dirichlet case \cite[Section~2]{DMP}. Let $\Omega_0,\ldots,\Omega_k$ be the nodal
		domains of $u$ and set
		$\varphi_i:=u\mathbf 1_{\Omega_i} \in H$ for $i=0,\ldots,k$. 
		Testing \eqref{eq:main} with $\varphi_i$, we obtain
		\[
		\mathfrak q_u[\varphi_i]
		=(1-p)\int_{\Omega_i}|u|^{p+1}\,\dd x<0.
		\]
		Hence $\mathfrak q_u$ is negative
		definite on  $\operatorname{span} \left\lbrace \varphi_0,\ldots,\varphi_k\right\rbrace $, and
		\begin{equation}\label{eq:index-lower}
			\operatorname{ind}_{\mathrm{rad}}(u)
			\ge k+1.
		\end{equation}
		
		To prove the reverse inequality, let
		$R_1<\cdots<R_{k+1}$ be the positive zeros
		of $\eta$ given by Lemma~\ref{cor:interlacing}.
		We claim that
		\begin{equation}\label{eq:index-constraints}
			\mathfrak q_u[\varphi]\ge0
			\qquad\text{if }\varphi\in\mathcal C
			\text{ and }\varphi(R_i)=0
			\text{ for }i=1,\ldots,k+1.
		\end{equation}
		Indeed, on each nodal interval of $\eta$, we deduce from   \eqref{eq:variation} that 
		\[
		\begin{aligned}
			&r^{n-1}\left[
			\varphi_r^2+
			\left(1-\frac{\lambda}{r^2}-p|u|^{p-1}\right)
			\varphi^2\right]\\
			&\qquad
			=r^{n-1}\eta^2
			\left(\frac{\varphi}{\eta}\right)_r^2
			+\left(r^{n-1}\frac{\eta_r}{\eta}\varphi^2\right)_r.
		\end{aligned}
		\]
		Since $p>1$, by uniqueness for \eqref{eq:variation}, each $R_i$
		is a simple zero of $\eta$. Then we see from   $\varphi(R_i)=0$ that 
		\[
		\frac{\eta_r}{\eta}\varphi^2
		=O(|r-R_i|)\qquad\text{as }r\to R_i.
		\]
		Also, $\varphi$ vanishes near zero and infinity.
		Integrating over the nodal intervals,
		we obtain
		\[
		\mathfrak q_u[\varphi]
		=|\mathbb S^{n-1}|
		\int_0^\infty r^{n-1}\eta^2
		\left(\frac{\varphi}{\eta}\right)_r^2\,\dd r
		\ge0.
		\]
		This proves \eqref{eq:index-constraints}.
		\medbreak
		
		Suppose, to the contrary, that
		$\operatorname{ind}_{\mathrm{rad}}(u)\ge k+2$.
		By the density of $\mathcal C$ in $H$
		and the continuity of $\mathfrak q_u$,
		approximating a basis of a $(k+2)$-dimensional
		negative subspace of $H$, we obtain a
		$(k+2)$-dimensional subspace
		$X\subset\mathcal C$ on which
		$\mathfrak q_u$ is negative definite. 	Since $\dim X=k+2$, the linear map
		\[
		X\longrightarrow\R^{k+1},\qquad
		\varphi\longmapsto
		\big(\varphi(R_1),\ldots,\varphi(R_{k+1})\big)
		\]
		has a nontrivial kernel.
		Thus there exists $\varphi\in X\setminus\{0\}$
		such that
		\[
		\varphi(R_i)=0,\qquad i=1,\ldots,k+1.
		\]
		By \eqref{eq:index-constraints}, we have
		$\mathfrak q_u[\varphi]\ge0$, contradicting
		the negative definiteness of
		$\mathfrak q_u$ on $X$.
		Hence
		\[
		\operatorname{ind}_{\mathrm{rad}}(u)
		\le k+1.
		\]
		Together with \eqref{eq:index-lower},
		this proves \eqref{eq:morse}. 
	\end{proof}
	
	\subsection{Variational characterization of bound states}
	\label{sec:action}
	In this subsection, we prove  Theorem~\ref{cor:action}, which  compares the action levels of bound
	states with different numbers of nodes.
	By the uniqueness established in
	Theorem~\ref{thm:main}, we may use the
	variational characterization obtained in
	Subsection~\ref{sec:exitencenode}. For the corresponding minimization on nodal Nehari sets
	in the free case and its relation to the annular construction
	of Bartsch and Willem \cite{BW}, see
	\cite[Theorem~2.8 and Remark~2.9]{BDL}.
	
	\begin{proof}[\bf Proof of Theorem~\ref{cor:action}]
		Recall that $c_0=c(\R)$ and that $c_k$
		is defined by \eqref{eq:partition-minimum}
		for $k\ge1$.
		By Theorem~\ref{thm:main}, the bound state
		with exactly $k$ nodes constructed in the
		proof of Theorem~\ref{thm:ranges} coincides
		with $u_{k,\lambda}$ up to a change of sign.
		Thus, by \eqref{eq:action},
		\eqref{eq:formlog}, \eqref{eq:nonlinearlog}
		and \eqref{eq:nodal-action-minimum}, we have
		\begin{equation}\label{eq:action-level}
			S_\lambda(u_{k,\lambda})
			=|\mathbb S^{n-1}|c_k,
			\qquad k\ge0.
		\end{equation} 
		We first show that
		\begin{equation}\label{eq:partition-gap}
			c_{k+1}\ge c_k+c_0
			\qquad\text{for every }k\ge0.
		\end{equation}
		Since $X_\nu(I)\subseteq X_\nu(J)$
		whenever $I\subseteq J$, it follows
		from \eqref{eq:interval-nehari} that
		\begin{equation}\label{eq:interval-monotonicity}
			c(I)\ge c(J)\ge c_0>0
			\qquad\text{whenever }
			I\subseteq J\subseteq\R.
		\end{equation}
		Fix an integer $k\ge0$ and let
		\[
		-\infty=t_0<t_1<\cdots<t_{k+1}<t_{k+2}=\infty
		\]
		be a minimizing partition for $c_{k+1}$.
		Setting $I_i=(t_i,t_{i+1})$, we have
		\[
		c_{k+1}=\sum_{i=0}^{k+1}c(I_i).
		\]
		Now set
		\[
		\widetilde I_i:=
		\begin{cases}
			I_i,&0\le i<k,\\
			(t_k,\infty),&i=k.
		\end{cases}
		\]
		Since $\{\widetilde I_i\}_{i=0}^k$ is an
		admissible partition for $c_k$ and
		$I_i\subseteq\widetilde I_i$ for $0\le i\le k$,
		we obtain from \eqref{eq:interval-monotonicity}
		that
		\[
		c_k
		\le\sum_{i=0}^k c(\widetilde I_i)
		\le\sum_{i=0}^k c(I_i)
		=c_{k+1}-c(I_{k+1})
		\le c_{k+1}-c_0.
		\]
		This proves \eqref{eq:partition-gap}.
		
		\medbreak
		
		Combining \eqref{eq:action-level} and
		\eqref{eq:partition-gap}, we obtain
		\[
		\begin{aligned}
			S_\lambda(u_{k+1,\lambda})
			-S_\lambda(u_{k,\lambda})
			&=|\mathbb S^{n-1}|(c_{k+1}-c_k) \ge|\mathbb S^{n-1}|c_0 =S_\lambda(u_{0,\lambda})>0.
		\end{aligned}
		\]
		This proves \eqref{eq:actiongap}. Consequently, we obtain 
		\[
		S_\lambda(u_{k,\lambda})
		\ge(k+1)S_\lambda(u_{0,\lambda}),
		\qquad k\ge0,
		\]
		which proves \eqref{eq:actionlower}. 
		Finally, by Theorem~\ref{thm:main},
		every bound state of \eqref{eq:main}
		is of the form $\pm u_{k,\lambda}$
		for some integer $k\ge0$.
		Since
		\[
		S_\lambda(u_{k,\lambda})
		>S_\lambda(u_{0,\lambda})
		\qquad\text{for every }k\ge1,
		\]
		we conclude that $\pm u_{0,\lambda}$
		are the only radial ground states.
		This completes the proof.
	\end{proof}  
	
	\subsection{Dependence on the coupling parameter}
	\label{sec:branch}

	In the preceding subsection, we compared the
	action levels of bound states with different
	numbers of nodes for fixed $\lambda$.
	We now fix the number of nodes $k$ and study
	the dependence of $u_{k,\lambda}$ and
	$S_\lambda(u_{k,\lambda})$ on $\lambda$.
	
	\begin{proof}[\bf Proof of Theorem~\ref{thm:branch}]
		Fix an integer $k\ge0$ and $\lambda_0<\lambda_H$.
		Consider the map
		\[
		\mathcal F\colon(-\infty,\lambda_H)\times H\to H^*,
		\qquad
		\mathcal F(\lambda,v):=S_\lambda'(v).
		\]
		By Hardy's inequality \eqref{eq:hardy}, the map
		\[
		H\longrightarrow H^*,\qquad
		v\longmapsto\frac{v}{|x|^2}
		\]
		is bounded and linear.
		Moreover, since $1<p<p_S$, the Sobolev
		embedding $H\hookrightarrow L^{p+1}(\R^n)$
		and the $C^1$ regularity of the map
		\[
		L^{p+1}(\R^n)\longrightarrow
		L^{(p+1)/p}(\R^n),\qquad
		v\longmapsto |v|^{p-1}v,
		\]
		imply that $\mathcal F$ is of class $C^1$. Since $u_{k,\lambda_0}$ is a bound state of
		\eqref{eq:main}, we have
		\[
		\mathcal F(\lambda_0,u_{k,\lambda_0})=0,
		\qquad
		D_v\mathcal F(\lambda_0,u_{k,\lambda_0})
		=\mathcal L_{\lambda_0,u_{k,\lambda_0}}.
		\]
		By Theorem~\ref{thm:lin},
		$\mathcal L_{\lambda_0,u_{k,\lambda_0}}$
		is an isomorphism from $H$ onto $H^*$.
		Thus, by the implicit function theorem,
		there exist an open interval
		$I\subset(-\infty,\lambda_H)$ containing
		$\lambda_0$ and a $C^1$ map
		\[
		I\longrightarrow H,\qquad
		\lambda\longmapsto\widetilde u_\lambda,
		\]
		such that
		\begin{equation}\label{eq:local-branch}
			\widetilde u_{\lambda_0}=u_{k,\lambda_0},
			\qquad
			\mathcal F(\lambda,\widetilde u_\lambda)=0
			\qquad\text{for all }\lambda\in I.
		\end{equation}
		By continuity, shrinking $I$ if necessary,
		we may assume that $\widetilde u_\lambda\ne0$
		for all $\lambda\in I$.
		
		We claim that
		\begin{equation}\label{eq:branch-identification}
			\widetilde u_\lambda=u_{k,\lambda}
		\end{equation}
		for all $\lambda$ sufficiently close to
		$\lambda_0$.
		By Theorem~\ref{thm:main}, it suffices to
		show that $\widetilde u_\lambda$ has exactly
		$k$ nodes and is positive near the origin.
		For this purpose, we use the logarithmic
		change of variables \eqref{eq:logchange}
		and set
		\[
		t=\log r,\qquad
		y_\lambda(t):=r^h\widetilde u_\lambda(r).
		\]
		Since $\widetilde u_\lambda\to u_{k,\lambda_0}$
		in $H$ as $\lambda\to\lambda_0$, applying
		\eqref{eq:formlog} with $\lambda=\lambda_0$,
		we obtain
		\[
		\|y_\lambda-y_{\lambda_0}\|_{H^1(\R)}^2
		\le C\mathfrak a_{\lambda_0}
		[\widetilde u_\lambda-u_{k,\lambda_0}]
		\to0
		\qquad\text{as }\lambda\to\lambda_0.
		\]
		In particular, by the Sobolev embedding
		$H^1(\R)\hookrightarrow C_0(\R)$, we have
		\begin{equation}\label{eq:branch-uniform}
			y_\lambda\to y_{\lambda_0}
			\qquad\text{uniformly on }\R
			\qquad\text{as }\lambda\to\lambda_0.
		\end{equation}
		Moreover,
		\begin{equation}\label{eq:branch-ends}
			\lim_{t\to\pm\infty}y_\lambda(t)=0
			\qquad\text{for every }\lambda\in I.
		\end{equation}
		
		We first show that there exists $T>0$
		such that
		\begin{equation}\label{eq:branch-no-zeros}
			y_\lambda(t)\ne0
			\qquad\text{for all }|t|\ge T
		\end{equation}
		whenever $\lambda$ is sufficiently close
		to $\lambda_0$.	 
		Indeed, by \eqref{eq:allEF}, we have
		\begin{equation}\label{eq:branch-ode}
			(y_\lambda)_{tt}=q_\lambda(t)y_\lambda,
		\end{equation}
		where
		\[
		q_\lambda(t):=\lambda_H-\lambda+e^{2t}
		-e^{\delta t}|y_\lambda|^{p-1},
		\qquad
		\delta=2-h(p-1)\in(0,2).
		\]
		By \eqref{eq:branch-uniform}, we have
		\[
		q_\lambda(t)
		\ge\frac{\lambda_H-\lambda_0}{2}
		+e^{2t}-Ce^{\delta t}
		\]
		for all $t\in\R$ and $\lambda$ sufficiently
		close to $\lambda_0$.
		Since $0<\delta<2$ and $\lambda_0<\lambda_H$,
		we may choose $T>0$ sufficiently large
		such that
		\begin{equation}\label{eq:branch-q-positive}
			q_\lambda(t)>0
			\qquad\text{for all }|t|\ge T.
		\end{equation}
		
		Suppose, to the contrary, that
		$y_\lambda(t_0)=0$ for some $t_0\ge T$.
		Since $y_\lambda$ is nontrivial, it follows
		from \eqref{eq:branch-ends} that
		$y_\lambda^2$ attains a positive maximum
		at some $t_1\in(t_0,\infty)$.
		However, by \eqref{eq:branch-ode} and
		\eqref{eq:branch-q-positive}, we have
		\[
		(y_\lambda^2)_{tt}
		=2(y_\lambda)_t^2+2q_\lambda y_\lambda^2>0
		\qquad\text{at }t=t_1,
		\]
		a contradiction.
		Similarly, $y_\lambda$ has no zeros in
		$(-\infty,-T]$.
		This proves \eqref{eq:branch-no-zeros}.
		
		\medbreak
		
		On the other hand, by \eqref{eq:branch-uniform}
		and \eqref{eq:branch-ode}, we have
		\[
		(y_\lambda)_{tt}\to(y_{\lambda_0})_{tt}
		\qquad\text{uniformly on }[-T,T]
		\qquad\text{as }\lambda\to\lambda_0.
		\]
		Together with the convergence in $H^1(\R)$,
		this implies that
		\begin{equation}\label{eq:branch-C1}
			y_\lambda\to y_{\lambda_0}
			\qquad\text{in }C^1([-T,T])
			\qquad\text{as }\lambda\to\lambda_0.
		\end{equation}	 
		Since $u_{k,\lambda_0}$ is positive near
		the origin and has exactly $k$ nodes,
		it follows from \eqref{eq:branch-no-zeros}
		that $y_{\lambda_0}(-T)>0$ and
		$y_{\lambda_0}$ has exactly $k$ zeros
		in $(-T,T)$.
		Since all these zeros are simple, we deduce
		from \eqref{eq:branch-C1} that
		$y_\lambda(-T)>0$ and $y_\lambda$ has
		exactly $k$ zeros in $(-T,T)$ for all
		$\lambda$ sufficiently close to $\lambda_0$. 
		Combining this with \eqref{eq:branch-no-zeros},
		we conclude that $\widetilde u_\lambda$
		is positive near the origin and has exactly
		$k$ nodes.
		In particular, by Lemma~\ref{lem:origin},
		\[
		\alpha_\lambda(\widetilde u_\lambda)>0.
		\]
		Thus \eqref{eq:branch-identification}
		follows from Theorem~\ref{thm:main}. 
		Since $\lambda_0<\lambda_H$ was arbitrary,
		we conclude that the map
		\[
		(-\infty,\lambda_H)\longrightarrow H,
		\qquad
		\lambda\longmapsto u_{k,\lambda},
		\]
		is of class $C^1$.
		
		\medbreak
		
		Finally, since $S_\lambda'(u_{k,\lambda})=0$,
		we deduce from \eqref{eq:action}   that
		\[
		\begin{aligned}
			\frac{\dd}{\dd\lambda}
			S_\lambda(u_{k,\lambda})
			&=-\frac12\int_{\R^n}
			\frac{u_{k,\lambda}^2}{|x|^2}\,\dd x
			+\left\langle S_\lambda'(u_{k,\lambda}),
			\partial_\lambda u_{k,\lambda}\right\rangle\\
			&=-\frac12\int_{\R^n}
			\frac{u_{k,\lambda}^2}{|x|^2}\,\dd x<0.
		\end{aligned}
		\]
		Hence $S_\lambda(u_{k,\lambda})$ is strictly
		decreasing in $\lambda$.
		This proves \eqref{eq:actiond} and completes
		the proof. 
	\end{proof}

	\appendix
	\section{Identities for the Wronskian comparison}
	\label{app:identities}
	
	In this appendix, we provide the details of
	the calculations omitted in
	Section~\ref{sec:comparison}.
	
	\subsection{The transformed equations and the Wronskian identities}
	\label{app:transform}
	
	Let $y$ and $\phi$ be given by \eqref{eq:comparison-transform}.
	We regard $a=a(r(s))$ as a function of $s$.
	By \eqref{eq:invariance}, we have
	\[
	r^{n-1}u_r
	=a^2\left(\frac{y}{a}\right)_s
	=ay_s-a_s y.
	\]
	Differentiating with respect to $r$, we obtain
	\[
	u_{rr}+\frac{n-1}{r}u_r
	=\frac{s_r}{r^{n-1}}(ay_{ss}-a_{ss}y)
	=\frac{s_r^2}{a}
	\left(y_{ss}-\frac{a_{ss}}a y\right).
	\]
	The same identity holds with $u$ and $y$ replaced
	by $\eta$ and $\phi$, respectively.
	Since
	\[
	\frac{|u|^{p-1}}{s_r^2}
	=\frac{a^{1-p}}{s_r^2}|y|^{p-1}=P,
	\]
	substitution into \eqref{eq:radial} and
	\eqref{eq:variation} gives
	\[
	y_{ss}=(V-P)y,\qquad
	\phi_{ss}=(V-pP)\phi,
	\]
	where $V$ and $P$ are given by
	\eqref{eq:comparison-coefficients}.
	This proves \eqref{eq:pair}.
	
	The same change of variables preserves the Wronskian.
	Indeed, by \eqref{eq:invariance} and \eqref{eq:wronskian},
	\[
	W=y_s\phi-y\phi_s
	=\frac{a^2}{s_r}(u_r\eta-u\eta_r)
	=\mathcal W(r).
	\]
	Differentiating $W$ and using \eqref{eq:pair}, we obtain
	\[
	W_s=y_{ss}\phi-y\phi_{ss}=(p-1)Py\phi.
	\]
	To compute $J_s$, we differentiate $Py=b_0|y|^{p-1}y$
	as a single function. Since $p>1$, we have
	$(|y|^{p-1}y)_s=p|y|^{p-1}y_s$ even at the zeros of $y$.
	Using $(b_0)_s=(p-1)k_0b_0$, we obtain
	\[
	(Py)_s=(p-1)k_0Py+pPy_s.
	\]
	The first equation in \eqref{eq:pair} then gives
	\[
	y_{sss}=(V-pP)y_s+\big(V_s-(p-1)k_0P\big)y.
	\]
	Using the second equation in \eqref{eq:pair},
	we conclude that
	\[
	J_s=y_s\phi_{ss}-y_{sss}\phi
	=\big((p-1)k_0P-V_s\big)y\phi.
	\]
	This proves \eqref{eq:WJprime}.
	
	Finally, on each nodal interval where $A>0$,
	\eqref{eq:JZW} and \eqref{eq:auxiliaryQ} give
	\[
	Ay\phi=J+ZW=Q+(Z+T)W.
	\]
	For locally Lipschitz $T$, it follows from
	\eqref{eq:WJprime} and \eqref{eq:abstractB} that
	\[
	\begin{aligned}
		W_s&=B\big[Q+(Z+T)W\big],\\
		Q_s&=J_s-TW_s-T_sW\\
		&=\big[B(k_0-T)-2\rho\big]\big[Q+(Z+T)W\big]-T_sW
	\end{aligned}
	\]
	almost everywhere. In particular, the coefficient of $W$
	in the second equation is precisely $\mathcal P(T)$
	defined in \eqref{eq:residual}.
	
	\subsection{The attractive case}
	\label{app:att}
	\emph{Derivation of  \eqref{eq:basic-residual}.}  Since $s=t$ and $k_0=K$, it follows from
	\eqref{eq:residual} that
	\[
	\mathcal P(T)
	=\big(B(K-T)-2\rho\big)(Z+T)-T_t.
	\]
	Taking $T=K-\rho$ and using \eqref{eq:atdiff},
	we obtain
	\[
	\begin{aligned}
		\mathcal P(K-\rho)
		&=(B-2)\rho(Z+K-\rho)+\rho_t\\
		&=(B-2)\rho(Z+K-\rho)\\
		&\quad+\rho\big[2(1-K)+(2-B)(Z+K)+2\rho\big]\\
		&=2(1-K)\rho+(4-B)\rho^2.
	\end{aligned}
	\]
	This proves \eqref{eq:basic-residual}. 
	
	\medskip
	\noindent
	\emph{Derivation of \eqref{eq:alowres}.}
	For $T=K-\rho-\gamma D$ as in \eqref{eq:alow},
	we have $T_t=-\rho_t+\gamma B_t$, since $D=p+1-B$.
	Hence
	\[
	\begin{aligned}
		\mathcal P(T)-\mathcal P(K-\rho)
		&=\gamma BD(Z+K-\rho)-\gamma D(B-2)\rho
		-\gamma^2BD^2-\gamma B_t\\
		&=\gamma B(2K-\gamma D^2)
		-2\gamma\big((B-1)D+B\big)\rho,
	\end{aligned}
	\]
	where we used $B_t=B[D(Z+K)-2K+2\rho]$
	in the last equality.
	Using $(B-1)D+B=B(D+2)-(p+1)$ and
	\eqref{eq:basic-residual}, we obtain
	\[
	\begin{aligned}
		\mathcal P(T)
		={}&2\big(1-K+(p+1)\gamma\big)\rho+(4-B)\rho^2\\
		&+\gamma B\big[2K-2(D+2)\rho-\gamma D^2\big].
	\end{aligned}
	\]
	
	\medskip
	\noindent
	\emph{Derivation of \eqref{eq:ahighres}.}
	We now consider an interval on which $\rho>d_*$.
	By \eqref{eq:rho-at-zero}, $Z$ does not vanish there.
	Hence $d_*$ is constant.
	Wherever $Z+K\ne0$ and $1+Y\ne0$,
	\eqref{eq:ahigh} and \eqref{eq:ahigh-T} give
	\[
	Y=\frac{\rho-d_*}{Z+K},\qquad
	T=K-\frac{\rho}{1+Y},\qquad
	(1+Y)(Z+T)=Z+K-d_*.
	\]
	Since $Z_t=-A$, we have
	\[
	Y_t=\frac{\rho_t}{Z+K}
	+\frac{A(\rho-d_*)}{(Z+K)^2},
	\qquad
	T_t=-\frac{\rho_t}{1+Y}+\frac{\rho Y_t}{(1+Y)^2}.
	\]
	Substituting into \eqref{eq:residual} and using
	$1+Y-\rho/(Z+K)=1-d_*/(Z+K)$, we obtain
	\[
	\begin{aligned}
		\frac{(1+Y)^2}{\rho}\mathcal P(T)
		={}&\big[B-2(1+Y)\big](Z+K-d_*)
		+(1+Y)\frac{\rho_t}{\rho}-Y_t\\
		={}&\left(1-\frac{d_*}{Z+K}\right)
		\left[\frac{\rho_t}{\rho}
		+\big(B-2(1+Y)\big)(Z+K)\right]
		-\frac{A(\rho-d_*)}{(Z+K)^2}.
	\end{aligned}
	\]
	By \eqref{eq:atdiff} and $Y(Z+K)=\rho-d_*$, 
	\[ \begin{aligned}
		\frac{\rho_t}{\rho}
		+\big(B-2(1+Y)\big)(Z+K)&= 2(1-K)+2\rho-2Y(Z+K)\\&=2(1-K+d_*). \end{aligned}
	\]
	Consequently,
	\[
	\frac{(1+Y)^2}{\rho}\mathcal P(T)
	=2(1-K+d_*)\left(1-\frac{d_*}{Z+K}\right)
	-\frac{A(\rho-d_*)}{(Z+K)^2},
	\]
	which proves \eqref{eq:ahighres}.

	\subsection{The repulsive and free cases}
	\label{app:rep}
	
	Taking $T=-\rho$ in \eqref{eq:rep-residual}
	and using \eqref{eq:repdiff}, we obtain
	\[
	\mathcal P(-\rho)
	=(B-2)\rho(Z-\rho)+\rho_\xi
	=\frac{V_{\xi\xi}}{2A}+(4-B)\rho^2,
	\]
	which proves \eqref{eq:basic-residual-rep}.
	
	\medskip
	\noindent
	\emph{Derivation of \eqref{eq:rlowres}.}
	For $T=-\rho+\delta_0D/\xi$ as in \eqref{eq:rlow},
	we have
	\[
	T_\xi=-\rho_\xi-\frac{\delta_0B_\xi}{\xi}
	-\frac{\delta_0D}{\xi^2}.
	\]
	Substituting into \eqref{eq:rep-residual}, we obtain
	\[
	\begin{aligned}
		\xi^2\big(\mathcal P(T)-\mathcal P(-\rho)\big)
		={}&\delta_0\xi\big[(B-2)D\rho-BD(Z-\rho)+B_\xi\big]\\
		&+\delta_0D(1-\delta_0BD).
	\end{aligned}
	\]
	Since $B_\xi=B(DZ+2\rho)$ by \eqref{eq:repdiff},
	the terms involving $Z$ cancel.
	It follows from \eqref{eq:basic-residual-rep} that
	\[
	\begin{aligned}
		\xi^2\mathcal P(T)
		={}&\frac{\xi^2V_{\xi\xi}}{2A}+(4-B)\xi^2\rho^2\\
		&+2\delta_0\big(D(B-1)+B\big)\xi\rho
		+\delta_0D(1-\delta_0BD).
	\end{aligned}
	\]
	
	\medskip
	\noindent
	\emph{Derivation of \eqref{eq:rhighres}.}
	We use the notation of \eqref{eq:repvariables}
	and set $\tau=\log\xi$.
	Let $d_*=d_-$ when $\hat\rho<d_-$ and
	$d_*=d_+$ when $\hat\rho>d_+$.
	In either case, $\hat\rho\ne0$,
	and \eqref{eq:rep-Z-zero} gives $\hat Z\ne0$.
	Wherever $1+Y\ne0$, \eqref{eq:rhigh} and
	\eqref{eq:rhigh-T} give
	\[
	Y=\frac{\hat\rho-d_*}{\hat Z},\qquad
	T=-\frac{\hat\rho}{\xi(1+Y)},\qquad
	\xi(1+Y)(Z+T)=\hat Z-d_*.
	\]
	Since $\hat Z_\tau=\hat Z-\hat A$ and
	$\partial_\tau=\xi\partial_\xi$, we have
	\[
	Y_\tau=\frac{\hat\rho_\tau}{\hat Z}
	-Y+\frac{\hat A Y}{\hat Z},
	\qquad
	\xi^2T_\xi
	=-\frac{\hat\rho_\tau-\hat\rho}{1+Y}
	+\frac{\hat\rho Y_\tau}{(1+Y)^2}.
	\]
	Substituting into \eqref{eq:rep-residual}, we find that
	\[
	\begin{aligned}
		\frac{\xi^2(1+Y)^2}{\hat\rho}\mathcal P(T)
		={}&\big[B-2(1+Y)\big](\hat Z-d_*)
		+(1+Y)\left(\frac{\hat\rho_\tau}{\hat\rho}-1\right)-Y_\tau\\
		={}&\left(1-\frac{d_*}{\hat Z}\right)
		\left[\frac{\hat\rho_\tau}{\hat\rho}
		+\big(B-2(1+Y)\big)\hat Z\right]
		-1-\frac{\hat A(\hat\rho-d_*)}{\hat Z^2}.
	\end{aligned}
	\]
	Moreover, by \eqref{eq:repsystem} and
	$Y\hat Z=\hat\rho-d_*$, we have
	\[
	\begin{aligned}
		\frac{\hat\rho_\tau}{\hat\rho}
		+\big(B-2(1+Y)\big)\hat Z
		&=2c+2\hat\rho-2Y\hat Z
		+\frac{2(c+1)\hat a}{\hat A\hat\rho}\\
		&=2c+2d_*+\frac{2(c+1)\hat a}{\hat A\hat\rho}.
	\end{aligned}
	\]
	Consequently,
	\[
	\begin{aligned}
		\frac{\xi^2(1+Y)^2}{\hat\rho}\mathcal P(T)
		={}&
		\left(
		2c+2d_*+\frac{2(c+1)\hat a}{\hat A\hat\rho}
		\right)
		\left(1-\frac{d_*}{\hat Z}\right)\\
		&-1-\frac{\hat A(\hat\rho-d_*)}{\hat Z^2}.
	\end{aligned}
	\]
	This proves \eqref{eq:rhighres}.

	\medskip

	{\small \noindent \textbf{Acknowledgements:} W. Zou is supported by the National Key R\&D Program of China (Grant 2023YFA1010001) and NSFC (12171265).
	}
	
	\medskip
	
	{\small \noindent \textbf{Competing interests.} The authors have no relevant financial or non-financial interests to disclose.}
	
	\medskip
	
	{\small \noindent \textbf{Data availability.} Data sharing is not applicable to this article as no datasets were generated or analysed during the current study.}

	\medskip
	{\small
		\noindent \textbf{Declaration of AI use.}
		During the preparation of this manuscript, the authors
		used ChatGPT (OpenAI) to assist with mathematical
		exposition, language editing, literature searches and
		the verification of selected calculations and arguments.
		The authors have reviewed and revised the AI-assisted
		content and take full responsibility for the final
		version of the manuscript.}

\end{document}